\documentclass[11pt]{article}
\usepackage{amsfonts}
\usepackage{graphics}
\usepackage{indentfirst}
\usepackage{color}
\usepackage{cite}
\usepackage{latexsym}
\usepackage[paper=a4paper, left=1.6cm, right=1.6cm, top=1.8cm, bottom=1.6cm, headheight=5.5pt, footskip=0.8cm, footnotesep=0.8cm, centering, includefoot]{geometry}
\usepackage{amsmath}
\allowdisplaybreaks
\usepackage{amssymb}
\usepackage[colorlinks, linkcolor=red]{hyperref}
\hypersetup{urlcolor=red, citecolor=red}
\usepackage[dvips]{epsfig}
\usepackage{amscd}

\usepackage{amsthm}
\usepackage{mathrsfs}
\usepackage{verbatim}
\usepackage{color}

\DeclareMathOperator{\curl}{curl}
\DeclareMathOperator{\loc}{loc}
\DeclareMathOperator{\divv}{div}

\providecommand{\norm}[1]{\left\Vert#1\right\Vert}

\newcounter{RomanNumber}

\def\f{\frac}

\def\be{\begin{equation}}
\def\en{\end{equation}}
\def\bs{\begin{split}}
\def\es{\end{split}}

\renewcommand{\theequation}{\thesection.\arabic{equation}}
\makeatletter
\@addtoreset{equation}{section}
\makeatother
\makeatletter
\@addtoreset{equation}{section}
\makeatother

\title{Global well-posedness and incompressible limit for three-dimensional full compressible Navier--Stokes equations with striated density
\thanks{This research was partially supported by National Natural Science Foundation of China (No. 12371227) and Fundamental Research Funds for the Central Universities (No. SWU--KU24001).}
}
\author{Geyuan Chen,\ Xin Zhong {\thanks{Corresponding author. E-mail addresses: gychen17@outlook.com (G. Chen),
 xzhong1014@amss.ac.cn (X. Zhong).}}\date{}\\
\footnotesize
School of Mathematics and Statistics, Southwest University, Chongqing 400715, P. R. China}
\begin{document}
\maketitle
\newtheorem{Theorem}{Theorem}[section]
\newtheorem{Lemma}{Lemma}[section]
\newtheorem{Corollary}{Corollary}[section]
\newtheorem{Definition}{Definition}[section]
\newtheorem{Remark}{Remark}[section]
\newtheorem{proposition}{Proposition}[section]
\newtheorem{Example}{Example}[section]
\renewcommand{\theequation}{\thesection.\arabic{equation}}
\catcode`@=11 \@addtoreset{equation}{section} \catcode`@=12
\maketitle{}

\begin{abstract}
In 1996, P-L. Lions proposed the so-called density patch problem for the inhomogeneous incompressible fluids: given the density patch data $\rho_0=1_{D}$ with a smooth bounded domain $D\subset \mathbb{R}^2$, whether the regularity of $D$ is preserved by the time evolution of the solution? This paper aims to solve the compressible counterpart of this problem, establishing the global well-posedness and striated regularity to the full compressible Navier--Stokes equations with initial density $\rho_0=\alpha{\bf 1}_{\Omega_0}+{\bf 1}_{\Omega_0^c}$ for any simply connected $W^{2,p}(\mathbb{R}^3)$ $(3<p<6)$ bounded domain $\Omega_0$, thereby enriching the aspect of this classical open problem. Inspired by the work of Danchin--Fanelli--Paicu (Anal. PDE 13 (2020), pp. 215--316), we employ the geometric tools developed by Chemin (Invent. Math. 103 (1991), pp. 599--629), starting from the striated regularity of the density, to rigorously prove the uniqueness of solutions. Furthermore, we extend the incompressible limit results in the isentropic setting established by Danchin--Mucha (Comm. Pure Appl. Math. 76 (2023), pp. 3437--3492) and Liao--Zodji (Rev. Mat. Iberoam. 41 (2025), pp. 2167--2214) to the non-isentropic case. To obtain the uniform {\it a priori} estimates, we mainly rely on the {\it effective viscous flux} and refined energy estimates.
\end{abstract}



\tableofcontents

\section{Introduction}

\subsection{Background and motivation}

We are concerned with the following non-isentropic compressible Navier--Stokes equations for the ideal polytropic fluids in $\mathbb{R}^{3}\times(0,+\infty)$:
\begin{align}\label{1.1}
\begin{cases}
 \rho_t+\divv(\rho {\bf u})=0,\\
(\rho {\bf u})_t+\divv(\rho {\bf u}\otimes{\bf u})+\nabla P(\rho)=\mu\Delta {\bf u}+(\mu+\lambda) \nabla\divv{\bf u},\\
(\rho E)_t+\divv(\rho E{\bf u}+P{\bf u})=\Delta\left(\kappa\theta+\f12\mu|{\bf u}|^2\right)+\divv\left(\mu{\bf u}\cdot\nabla{\bf u}+\lambda{\bf u}\divv{\bf u}\right),
\end{cases}
\end{align}
where $E$ is the total energy given by
\begin{equation*}
 E=e+\frac{1}{2}|{\bf u}|^2.
\end{equation*}
The unknowns $\rho$, ${\bf u}=(u^1,u^2,u^3)$, and $\theta$ stand for the density, velocity, and absolute temperature, respectively. $e$ and $\kappa$ denote specific internal energy and heat conductive coefficient, respectively.
The shear viscosity coefficient $\mu$ and the bulk viscosity coefficient $\lambda$ are constants satisfying the physical restrictions
$$\mu>0,\ \ \ 2\mu+3\lambda\geq 0.$$
The function $P$ is the pressure satisfying the state equations
\begin{equation}\label{P}
P(\rho,e)=(\gamma-1)\rho e=R\rho\theta, \ \ e=\frac{R\theta}{\gamma-1},
\end{equation}
where $\gamma>1$ is the adiabatic constant and $R$ is a positive constant.

 The system \eqref{1.1} is supplemented with the initial data
\begin{equation}\label{1.2}(\rho,\rho{\bf u},\rho{\bf \theta})\big|_{t=0}=(\rho_0({\bf x}),\rho_0{\bf u}_0({\bf x}), \rho_0{\bf \theta}_0({\bf x})),\ \ {\bf x}\in\mathbb R^3,
\end{equation}
which satisfies the far-field behavior
\begin{equation}\label{far}
(\rho_0({\bf x}),{\bf u}_0({\bf x}),{\bf \theta}_0({\bf x}))\rightarrow (\tilde\rho,{\bf 0}, \tilde\theta)~\text{as}~|{\bf x}|\rightarrow \infty,
\end{equation}
where $\tilde\rho, \tilde\theta>0$ are fixed positive constants.

Over the past few decades, numerous studies have been devoted to the well-posedness of (classical, strong or weak) solutions to the full compressible Navier--Stokes equations. Kazhikhov \cite{kav} proved the local well-posedness of the one-dimensional Cauchy problem with strictly positive initial density and temperature, where strict positivity and density bound play an important role. For the three-dimensional case, Nash \cite{Nash} established the local well-posedness of classical solutions under high regularity conditions on the initial data. The global classical solutions were first proved by Matsumura and Nishida \cite{MN} for initial data sufficiently close to a non-vacuum equilibrium state in $H^3$. Subsequently, Hoff \cite{hoff} established the existence of global weak solutions with strictly positive initial density and temperature for discontinuous initial data in  $\mathbb{R}^N$. The result holds when the initial density and temperature are close to constants in $L^2\cap L^{\infty}$ and $L^2$ respectively, and the initial velocity is small in $H^s\cap L^4$ (with $s=0$ for $N=2$ and $s\in(\f13,\f12)$ for $N=3$).

It is well known that singularities arise near the vacuum region for the compressible Navier--Stokes equations when vacuum appears (see, e.g., \cite{Dan23,HLX12,MPRS}). A fundamental breakthrough in this direction was achieved by Lions \cite{Lions}, who  obtained global weak solutions for the isentropic case with large, discontinuous initial data, under the repeated assumption that $ P(\rho) \sim \rho^\gamma $, where the exponent $\gamma\geq \frac{3n}{n+2}$ $(n=2,3)$. Later on, Feireisl \cite{Feireisl1} generalized such result to the case of non-isentropic viscous compressible flows satisfying some specific pressure laws. Recently, Huang and Li \cite{HL} established the global existence of classical and weak solutions to the Cauchy problem for the full compressible Navier--Stokes equations in $\mathbb{R}^3$ under the condition of sufficiently small initial energy, where vacuum may occur in the interior of the domain but is not allowed at infinity. For the problem with vacuum at infinity, Wen and Zhu \cite{WZ} established the existence and uniqueness of global strong solutions for sufficiently small initial mass with fixed viscosity and heat conductivity, and for large initial mass when these coefficients are sufficiently large.

The propagation of sharp density interfaces is a fundamental challenge in both compressible and incompressible fluid mechanics. For incompressible models, Lions \cite{Lions1} raised the problem on density patches: {\it given initial density $\rho_0 = {\bf 1}_{D_0}$, the characteristic function of a regular domain $D_0 \subset \mathbb{R}^2$, does the density remain a characteristic function ${\bf 1}_{D(t)}$ for all $t>0$, and does the boundary of $D(t)$ preserve the initial regularity of $D_0$}? Chemin  \cite{C1,C2} established the fundamental framework for this field in his seminal work, where he introduced striated distribution spaces and developed the tangential regularity theory to prove the global persistence of regularity for two-dimensional vortex patches in the incompressible Euler equations. Significant progress has been made on this problem: Danchin and Mucha \cite{Dan1} established the propagation of $C^{1,\alpha}$ boundary regularity, with lower-order H{\"o}lder regularity results given in \cite{DZ,GG}. For the two-dimensional case, Liao and Zhang \cite{LXZP1} proved the global preservation of $W^{k+2,p}$ boundary regularity for initial density satisfy
\begin{align*}
\rho_0=(1-\eta)1_{\Omega_0}+1_{\Omega_0^c},\ \ 1-\eta\geq0,
\end{align*}
where $|\eta|$ is enough small, and $\Omega$ is a simply connected $W^{k+2,p}(\mathbb{R}^2)$ $(k\geq1, p\in [2,4])$ bounded domain. Subsequently, their work \cite{LXZP2} removed this smallness assumption completely. Several other related results can be found in \cite{DanMu,DanMu2,Dan1,DZ}, all of which pertain to inhomogeneous incompressible models. For compressible fluid models, Liao and Zodji \cite{LZ} have obtained the global well-posedness and incompressible limit for the two- and three-dimensional isentropic compressible Navier--Stokes equations in the context of the density patch problem. For physically realistic fluids, the temperature variable is indispensable. The inclusion of this variable significantly complicates the system, such that dissipation estimates for the velocity field cannot be derived straightforwardly. Furthermore, as the temperature tends to zero, system \eqref{1.1} does not reduce to the isentropic compressible Navier--Stokes equations. In this paper, we extend their isentropic framework to the non-isentropic regime, closing the longstanding gap in density patch theory for real compressible fluids, where temperature evolves independently and generates entropy production.

A particularly interesting phenomenon is that when the bulk viscosity is sufficiently large and tends to infinity, the velocity field becomes divergence-free, and solutions to the compressible system converge to those of the inhomogeneous incompressible system. This enables us to investigate the density patch problem for non-isentropic inhomogeneous incompressible fluids by addressing the corresponding density patch problem for non-isentropic compressible Navier--Stokes equations. Recently, Danchin and Mucha \cite{Dan2, Dan23} showed that sufficiently large bulk viscosity ensures global regular solutions. They also rigorously justified convergence to the incompressible Navier--Stokes system as bulk viscosity tends to infinity. These results were first proven in $\mathbb{R}^3$ for densities close to a constant, then extended to the periodic domain $\mathbb{T}^3$ where vacuum is allowed under mild assumptions. More recently, Hu--Wu--Zhong \cite{hwz} demonstrated the large bulk viscosity limit of the compressible Navier--Stokes equations within the Hoff-type weak solution framework in $\mathbb{R}^3$. Meanwhile, Liao and Zodji \cite{LZ} studied the compressible Navier--Stokes equations with striated density and large bulk viscosity. They established the propagation of density-patch interfaces, and derived the singular incompressible limit toward the inhomogeneous incompressible Navier--Stokes system as the bulk viscosity tends to infinity. A significant question is whether these results extend to the non-isentropic regime. This extension is far from trivial and introduces substantial new challenges. On the one hand, the temperature-dependent pressure law prevents the derivation of direct velocity dissipation estimates and complicates the derivation of striated regularity for the pressure difference $P(\rho,\theta)-R$. On the other hand, establishing uniform estimates independent of both time and $\lambda$ is highly non-trivial; most notably, the coupling between the term $\lambda(\divv{\bf u})^2$ and other terms poses a technical challenge. Motivated by \cite{LZ}, this paper aims at establishing the global well-posedness of solutions to \eqref{1.1}--\eqref{far} with striated density. More precisely, based on the well-posedness result established in this paper, we further prove that, as $\lambda\rightarrow\infty$, the solution converges globally in time to a solution of the inhomogeneous incompressible heat-conducting viscous fluids on $\mathbb{R}^3\times(0,\infty)$:
\begin{align}\label{1.4}
\begin{cases}
\varrho_t+{\bf v}\cdot\nabla\varrho=0,\\
\varrho{\bf v}_t+\varrho{\bf v}\cdot\nabla {\bf v}+\nabla \Pi-\mu\Delta {\bf v}=0,\\
(\frac{R}{\gamma-1}\varrho\vartheta+\f12\varrho|{\bf v}|^2)_t+\divv\left(\frac{R}{\gamma-1}\varrho\vartheta{\bf v}+\f12\varrho|{\bf v}|^2{\bf v}+\Pi{\bf v}\right)=\Delta\left(\kappa\vartheta+\f12\mu|{\bf v}|^2\right)+\divv(\mu{\bf v}\cdot\nabla{\bf v}),\\
\divv{\bf v}=0,\\
(\varrho,\varrho{\bf v},\varrho\vartheta)\big |_{t=0}=(\rho_0,\rho_0{\bf v}_0,\rho_0\vartheta_0),
\end{cases}
\end{align}
for $({\bf x},t)\in\mathbb{R}^3\times(0,+\infty)$. Here ${\bf v}_0$ is the Leray-Helmholtz projection of ${\bf u}_0$ on divergence-free vector fields.
\subsection{Main results}

Before stating our main results, we first explain notations that will be used throughout this paper. We denote by $C$ a positive generic constant which may vary at different places. Let
\begin{equation}\nonumber\int_{\mathbb R^3} f \mathrm{d}{\bf x}=\int f \mathrm{d}{\bf x}\ \ \text{and}\ \ f_i=\partial_if=\frac{\partial f}{\partial x_i}.
\end{equation}
 The norms in Sobolev spaces
$H^\ell(\mathbb{R}^3)$ and $W^{\ell, r}(\mathbb{R}^3)$ are denoted
respectively by $\norm{\cdot}_{H^\ell}$ and $\norm{\cdot}_{W^{\ell, r}}$ for $\ell\geq0$
and $r\geq1$. Particularly, for $\ell=0$, we will simply use
 $\norm{\cdot}_{L^r}$.  For any $f\in L^1_{\loc}(\mathbb R^3)$, we write $[f]_\epsilon=f*j_\epsilon$, where  $j_\epsilon=j_\epsilon({\bf x})$ is the standard mollifier with width $\epsilon$.

Without loss of generality, we normalize the far-field equilibrium state by setting $\tilde\rho=\tilde\theta=1$.  The initial energy $C_0$ is then defined as:
\begin{align}\label{1.6}
C_0\triangleq \f12\int\rho_0|{\bf u}_0|^2\mathrm{d}{\bf x}+R\int(\rho_0\log\rho_0-\rho_0+1)\mathrm{d}{\bf x}+\frac{R}{\gamma-1}\int\rho_0(\theta_0-\log\theta_0-1)\mathrm{d}{\bf x}.
\end{align}
Correspondingly, the total energy $E(t)$ is given by:
\begin{align*}
E(t)\triangleq\int\left(\f12\rho|{\bf u}|^2+R(1+\rho\log\rho-\rho)+\frac{R}{\gamma-1}\rho(\theta-\log\theta-1)\right)\mathrm{d}{\bf x}.
\end{align*}

Next, we employ the framework of striated regularity established by Chemin \cite{C1}  to characterize the tangential regularity of the density. To this end, we first present the following definition.
\begin{Definition}[Striated regularity]
Let $p\in (3,\infty)$.

1). Base space: We define
\begin{align*}
\mathbb{L}^{\infty,p}(\mathbb{R}^3)=\left\{{\bf Y}\in L^{\infty}(\mathbb{R}^3)|\|{\bf Y}\|_{\mathbb{L}^{\infty,p}}=\|{\bf Y}\|_{L^\infty}+\|\nabla {\bf Y}\|_{L^p}<\infty\right\}.
\end{align*}
For a family of vector fields $\mathbf{y}=({\bf Y}_1, {\bf Y}_2,{\bf Y}_3)\subset\mathbb{L}^{\infty,p}(\mathbb{R}^3)$, we define the $\|\cdot\|_{\mathbb{L}^{\infty,p}}$ as
\begin{align*}
\|\mathbf{y}\|_{\mathbb{L}^{\infty,p}}=\sup\limits_{1\le i\le 3}\|{\bf Y}_i\|_{\mathbb{L}^{\infty,p}}.
\end{align*}

2). Nondegeneracy of vector fields: Let $\mathbf{y}=({\bf Y}_1, {\bf Y}_2,{\bf Y}_3)\subset\mathbb{L}^{\infty,p}(\mathbb{R}^3)$ be a family of vector fields with $p\in (3,\infty)$. we say $\mathbf{y}$ is nondegenerate if it satisfies the following property:
\begin{align*}
I(\mathbf{y})=\inf\limits_{{\bf x}\in \mathbb{R}^3}\sup\limits_{1\le v_1<v_2\le 3}\left|{\bf Y}_{v_1}\times{\bf Y}_{v_2}\right|^\f12>0,
\end{align*}
where $\times$ denotes the standard cross product in $\mathbb{R}^3$.

3). Striated regularity space: For the nondegenerate family $\mathbf{y}=({\bf Y}_1, {\bf Y}_2 ,{\bf Y}_3)$. The striated regularity space $\mathbb{L}^p_{\mathbf{y}}(\mathbb{R}^3)$ is defined as
\begin{align}\label{xy}
\mathbb{L}^p_{\mathbf y}=\left\{g\in L^{\infty}(\mathbb{R}^3)|\partial_{{\bf  Y}_{v}}g=\divv(g{\bf Y}_v)-g\divv{\bf Y}_v\in L^p(\mathbb{R}^3) \  \mathrm{for \ all} \  1\le v \le 3\right\},
\end{align}
endowed with the norm
\begin{align}\label{111}
\|g\|_{\mathbb{L}^p_{\mathbf{y}}}=\frac{1}{I(\mathbf{y})}\sup\limits_{1\le v\le 3}\left(\|g\|_{L^{\infty}}\|{\bf Y}_v\|_{\mathbb{L}^{\infty,p}}+\|\divv(g{\bf Y}_v)\|_{L^p}\right).
\end{align}
\end{Definition}

Moreover, the \textit{effective viscous flux} $G$ and vorticity ${\bf w}$ are defined by
\begin{equation}\label{1.7}
G\overset{\text{def}}= (2\mu+\lambda)\divv{\bf u}-R(\rho\theta-1)\ \ \text{and} \ \ {\bf w}\overset{\text{def}}=\nabla\times {\bf u}.
\end{equation}
According to \eqref{1.1}$_2$, one has that
\begin{equation}\Delta G=\divv(\rho\dot{{\bf u}})\ \ \text{and} \ \ \mu\Delta  {\bf w}
=\nabla\times(\rho\dot {\bf u}),\label{1.8}
\end{equation}
where $``\ \dot\ \ "$ denotes the material derivative which is defined by
$$\dot f\overset{\text{def}}=f_t+{\bf u}\cdot\nabla f.$$

For the initial data $(\rho_0,{\bf u}_0,\theta_0)$, we assume that there are non-negative numbers $\alpha$, $\bar\theta$, and $M$ such that
\begin{align}\label{1.9}
\rho_0=\alpha{\bf 1}_{\Omega_0}+{\bf 1}_{\Omega_0^c}, \ \ 0\le \theta_0\le \bar\theta,\ \ \mu^{\f12}\|\nabla{\bf u}_0\|_{L^2}+(2\mu+\lambda)^\f12\|\divv{\bf u}_0\|_{L^2}\leq M,
\end{align}
and the compatibility conditions
\begin{gather}\label{CC}
-\mu\Delta{\bf u}_0-(\mu+\lambda)\nabla\divv{\bf u}_0+R\nabla(\rho_0\theta_0)=\sqrt\rho_0g_1,
\\ \label{DD}
\kappa\Delta\theta_0+2\mu|\mathfrak{D}({\bf u}_0)|^2+\lambda(\divv{\bf u}_0)^2=\sqrt\rho_0g_2,
\end{gather}
where $\Omega_0\subset\mathbb{R}^3$ is a simply connected $W^{2,p}$ $(p>3)$ bounded domain and $g_1, g_2 \in L^2$. Furthermore, we assume that
\begin{align}\label{1.14}
\rho_0\in\mathbb{L}^p_{\mathcal{X}_0},
\end{align}
where $\mathcal{X}_0=({\bf X}_{0,1},..., {\bf X}_{0,m})\subset\mathbb{L}^{\infty,p}(\mathbb{R}^3)$ is a given nondegenerate family of vector fields for some $m\geq 2$ and $p\in(3,\infty)$.

\begin{Remark}
It should be noted that the assumption
\begin{align*}
\rho_0\in \mathbb{L}^p_{\mathcal{X}_0}(\mathbb{R}^3)
\end{align*}
is not an artificial technical restriction. In fact, this condition is naturally satisfied by piecewise constant densities separated by a sharp interface with suitable regularity.
By the standard geometric construction in \cite[Proposition 3.2]{GS}, one can choose a nondegenerate, divergence-free family of vector fields $\mathcal X_0$ tangent to $\partial\Omega_0$. Since these vector fields are tangent to the jump interface, differentiating $\rho_0$ along $\mathcal X_0$ does not create a singular measure on $\partial\Omega_0$. Consequently, the initial density belongs to $\mathbb{L}^p_{\mathcal X_0}(\mathbb R^3)$. Thus, the striated regularity framework naturally encompasses the classical density-patch problem, which is a primary motivation for this work.
\end{Remark}

Let's state the first result concerning the global existence and uniqueness of  solutions.
\begin{Theorem}\label{1mainth}
For given positive numbers $\bar\theta>1$, $\bar\rho>\max\{2,\alpha\}$, and $M$ (not necessarily small), let the initial data $(\rho_0,{\bf u}_0,\theta_0)$ satisfy \eqref{1.9}--\eqref{1.14}.
Then there is a positive constant $\varepsilon$ depending only on $R$, $\gamma$, $\mu, \kappa, \bar\rho, \bar\theta,$ and $M$ such that if
\begin{align}\label{1.15}
C_0\leq\varepsilon,
\end{align}
the Cauchy problem \eqref{1.1}--\eqref{far} admits a unique global solution $(\rho,{\bf u},\theta)$ on $\mathbb R^3\times[0,\infty)$ satisfying
\begin{gather}\label{1.16}
(\rho(\theta-1),\rho {\bf u}, \rho|{\bf u}|^2)\in C([0,\infty);H^{-1}),
\\ \label{1.17}
\nabla {\bf u}\in L^2([0,\infty)\times\mathbb R^3),
\\ \label{1.18}
\left({\bf u}, \nabla\theta, {\bf w}\right)(\cdot,t)\in H^1,\ \nabla G\in L^2,\ \ \text{for any}\ \ t>0,
\\
(\rho-1)\in C([0,\infty); L^2\cap L^p),\ \ \text{for any}\ \ p>2,
\\ \label{1.20}
0\leq\rho({\bf x},t)\leq 2 \bar\rho,\  \theta\geq0\ \hbox{a.e.}\ \text{on}\ \mathbb R^3\times[0,\infty),\\  \label{cz1.20}
(\rho(\cdot,t), \rho\theta(\cdot, t)-1)\in\mathbb{L}^p_{\mathcal{X}},\ \ \text{for any}\ \ t>0,\ 3<p<6.
\end{gather}
Moreover, $\nabla{\bf u}\in L_{\loc}^1([0,\infty); L^{\infty})$ with the following estimates:
\begin{align}\label{1.22}
\begin{cases}
A_4(t)=\|\mathcal{X}\|_{\mathbb{L}^{\infty,p}}+\sup\limits_{1\le v\le m}\|\partial_{{\bf X}_v}\rho\|_{L^p}\le CA_{4}(0)\exp\left\{C\left(\int_0^t\|\nabla{\bf u}(t')\|_{L^{\infty}}\mathrm{d}t'+1+\sqrt{t}\right)\right\},\\
\frac{1}{I(\mathcal{X}(t))}\le \frac{1}{I(\mathcal{X}(0))}\exp\left\{C\int_0^t\|\nabla{\bf u}(t')\|_{L^\infty}\mathrm{d}t'\right\},\\
\int_0^t\|\nabla{\bf u}(t')\|_{L^{\infty}}\mathrm{d}t'\le C\left(t+(1+\frac{A_4(0)}{I(\mathcal{X}_0)})(\sqrt{t}+1)\right)\exp\{C\sqrt{t}\}.
\end{cases}
\end{align}
\end{Theorem}

\begin{Remark}
The initial density patch \(\rho_0=\alpha{\bf 1}_{\Omega_0}+{\bf 1}_{\Omega_0^c}\) describes two regions with different densities separated by a sharp interface. By \eqref{1.22}, the velocity field \({\bf u}\) is Lipschitz continuous in space, integrably in time, while the transported vector fields \(\mathcal X(t)\) remain nondegenerate and bounded in \(\mathbb L^{\infty,p}\). Consequently, if the initial boundary \(\partial\Omega_0\) is of class \(W^{2,p}\) and the initial vector fields are chosen tangent to it, the moving interface \(\partial\Omega(t)\), transported by the flow of \({\bf u}\), preserves its \(W^{2,p}\) regularity for all \(t>0\). Moreover, \((\rho(t),\rho(t)\theta(t)-1)\in\mathbb L^p_{\mathcal X(t)}\), showing that the tangential regularity of both the density and the pressure perturbation is maintained along the transported vector fields.
\end{Remark}

\begin{Remark}
Although the initial temperature may have patch-type discontinuities, thermal diffusion smooths out these discontinuities for any positive time when \(\kappa>0\). However, when \(\kappa=0\), this smoothing effect is no longer present. Understanding the evolution of temperature patches with initial data \(\theta_0=\alpha{\bf 1}_{\Omega_0}+{\bf 1}_{\Omega_0^c}\) is an interesting problem that we leave for future work.
\end{Remark}

\begin{Remark}[The purpose of the compatibility condition]
In the non-isentropic regime, pressure depends explicitly on temperature, for which no uniform $L^\infty$ bound exists. This critical limitation prevents the pressure term from being amenable to the classical Chemin--Danchin striated regularity framework. Most critically, we clarify that the compatibility condition is required to derive a time-dependent $L^\infty$ bound for temperature over any finite interval. This bound is fully sufficient for our analysis, as we investigate the propagation of interface regularity up to arbitrary finite times. In the absence of this condition, interface regularity can only be established on $[\tau, T]$ for enough small $\tau>0$, meaning that the regularity of the interface immediately after the initial time cannot be characterized by the present approach.

The main obstruction is the control of the temperature-dependent singular integral term, in particular \begin{equation*}\|\mathcal{R}^i\mathcal{R}^j(\rho\theta-1)\|_{L^\infty},\end{equation*} where $\mathcal{R}^j$ $(j=1,2,3)$ are the Riesz operators. Since Riesz transforms are not bounded on $L^\infty$, the current striated regularity method does not directly handle this quantity. Whether a refined estimate for such terms can obviate the compatibility condition remains an open problem, which we leave for future study.
\end{Remark}

\begin{Remark}
Regarding the evolution of density discontinuity interfaces, Hoff's work \cite{Hoff3} is one of the early contributions in this direction. In \cite{Hoff3}, the initial density is allowed to have a jump discontinuity across a curve. It is proved that the curve is transported by the flow map and preserves its regularity, while the density remains H\"older continuous on both sides of the interface and the jump across the interface decays exponentially in time. Hoff's result relies on a pressure law $(P(\rho)\sim\rho^{\gamma}, \gamma>1)$ and small bulk viscosity. In this paper, we study density interfaces with Sobolev regularity. We remove the stringent restrictions and allow both a sufficiently large bulk viscosity coefficient and large $L^\infty(\mathbb{R}^3)$ bounds on the density. Even for nonlinear pressure laws and vacuum states, the interface regularity is always preserved in $W^{2,p}$.
\end{Remark}

The next result treats the incompressible limit (characterised by the large value of the bulk viscosity) of the global-in-time solutions to the Cauchy problem \eqref{1.1}--\eqref{far} obtained in Theorem \ref{1mainth}.

\begin{Theorem}[Incompressible limit]\label{2mainth}
Let $(\rho_0, {\bf u}_0, \theta_0)$ be the initial data given in \eqref{1.2}--\eqref{far} satisfying \eqref{1.9}--\eqref{1.14}, and $\divv{\bf u}_0=0$. Let $\{(\rho^\lambda,{\bf u}^\lambda,\theta^\lambda)({\bf x},t)\}$ be the corresponding unique solution in Theorem \ref{1mainth}. Then there exists a subsequence \{$\lambda_k$\} with ${\lambda_k}\rightarrow\infty$ satisfying
\begin{equation}
(\rho^\lambda, {\bf u}^\lambda, \theta^\lambda)\rightarrow (\varrho, {\bf v}, \vartheta)\  weakly^*\ in\  L^\infty((0,\infty)\times\mathbb{R}^3)\times L^\infty((0, \infty); H^1)\times L^\infty_{\loc}((0, \infty); \dot H^1),
\end{equation}
where $(\varrho,{\bf v},\vartheta)$ is a global solution to the inhomogeneous incompressible Navier-Stokes equations \eqref{1.4} with initial data $(\rho_0, {\bf v}_0, \vartheta_0)$ in the distribution sense. Moreover, we have
\begin{align*}
\begin{cases}
\divv{\bf u}^{\lambda}=\mathcal{O}(\frac{1}{\sqrt{\lambda}}), \ \ \ \ \ \ \ \ \ \ \  \ \ \ \ \ \ \ \  \ \ \ \ \ \ \ \ \ \ \ \ \ \ \ \ \ \ \ \ \ \ \ \ \ \ \ \ \ \ \ \ \ \ \ \ \ \ \ \  \text{in} \ L^2((0, \infty)\times L^2)\cap L^\infty((0, \infty); L^2), \\
\rho^{\lambda}(\partial_t{\bf u}^{\lambda}+{\bf u}^{\lambda}\cdot\nabla{\bf u}^{\lambda})-\nabla G^{\lambda}-\mu\Delta{\bf u}^{\lambda}=\mathcal{O}(\frac{1}{\sqrt{\lambda}}),\ \ \ \ \ \ \ \ \ \ \ \ \ \ \ \ \ \ \ \ \ \  \ \ \ \ \ \ \ \ \ \  \ \  \ \ \ \ \ \  \ \  \text{in} \ L^\infty((0, \infty); \dot H^{-1}), \\
(\rho^\lambda E^\lambda)_t+\divv(\rho^\lambda E^\lambda{\bf u}^\lambda)-\Delta\left(\kappa\theta^\lambda+\f12\mu|{\bf u}^\lambda|^2\right)-\divv(\mu{\bf u}^\lambda\cdot\nabla{\bf u}^\lambda)-\frac{\lambda}{2\mu+\lambda}\nabla G^\lambda\cdot{\bf u}^\lambda\\ \quad\quad\quad\quad\quad\quad \quad\quad\quad\quad\quad\quad\quad\quad\quad\quad\quad\quad\quad\quad\quad\quad\quad\quad \quad\quad\quad\quad\quad\quad =\mathcal{O}(\frac{1}{\sqrt{\lambda}}), \ \ \text{in}\ L^\infty((0,\infty);\dot H^{-1}).
\end{cases}
\end{align*}
\end{Theorem}
\begin{Remark}
As pointed out by Cramer \cite{Cramer}: ``Several fluids, including common diatomic gases, are seen to have bulk viscosities which are hundreds or thousands of times larger than their shear viscosities." That is, the large bulk viscosity coefficient is suitable for some physical models.
\end{Remark}

\subsection{Strategy of the proofs}
We now describe the main difficulties and strategies in our proof.
We begin with the construction of global smooth approximate solutions. More precisely, starting from approximate initial data with strictly positive density, we apply the local existence theory in Lemma \ref{lemm2.1} to obtain a local solution. Then we extend this solution globally in time by a continuity argument. The problem thus reduces to establishing {\it a priori} estimates independent of both the lower bound of initial density and the length of the existence time. To justify the incompressible limit, we need to establish uniform {\it a priori} estimates independent of the bulk viscosity $\lambda$. Compared with isentropic case \cite{Dan23,LZ}, our framework presents two additional difficulties: the change of the pressure law causes serious difficulties in estimating the effective viscous flux, together with the estimates required for the coupling terms between temperature and velocity (see \eqref{3.45}--\eqref{3.48}).

We start by deriving the basic energy estimate, and then apply the same method as in \cite{HL} to obtain an estimate for $\|\theta-1\|_{L^\infty([0,T];L^2)}$, which plays a crucial role in the estimate of $\|G\|_{L^2}$. The main difficulty lies in establishing uniform a priori estimates. To overcome this issue, with the help of the effective viscous flux, we can express $\divv{u}$, which is given by $\divv{\bf u}$ as
\begin{align*}
\divv{\bf u}=\frac{G+R(\rho\theta-1)}{2\mu+\lambda}.
\end{align*}
This particularly yields that some {\it bad terms} involving $\divv{\bf u}$ can be controlled independent of the bulk viscosity $\lambda$ (see, e.g., \eqref{3.30} and \eqref{3.41}). The second difficulty arises in deriving the estimation on the material derivative of velocity (see Lemma \ref{lemma3.5}). Actually, it seems very hard to obtain the uniform-in-$\lambda$ estimate regarding the term
\begin{align*}
(\mu+\lambda)\int\dot u^j\left[(\divv{\bf u})_{t j}+\divv({\bf u}\divv{\bf u}_j)\right]\mathrm{d}{\bf x}.
\end{align*}
In contrast, inspired by \cite{LZ}, we consider
\begin{align*}
(\mu+\lambda)\int\dot{G}^2\mathrm{d}{\bf x}
\ \ \text{ rather than}\ \
(\mu+\lambda)\int(\divv\dot{{\bf u}})^2\mathrm{d}{\bf x},
\end{align*}
since $\dot G$ has fewer terms than $\divv\dot{\bf u}$ from their expressions. In addition, we also use refined energy estimates
\begin{align}
\int_0^T\|\divv{\bf u}\|_{L^2}^2\mathrm{d}t\le \frac{CC_0}{2\mu+\lambda}\ \ \text{and}\ \ \int_0^T\sigma\|\dot G\|_{L^2}^2\mathrm{d}t\le \frac{CC_0^{\f16}}{2\mu+\lambda}
\end{align}
to obtain the required uniform {\it a priori} estimates.
We proceed by constructing approximate solutions with strictly positive initial densities, then take the limit as the density lower bound goes to zero. The limiting functions are shown to be global solutions to the Cauchy problem \eqref{2.2.1}, \eqref{far}, \eqref{2.2.3} satisfying \eqref{1.16}---\eqref{1.20}.

Finally, motivated by \cite{DFP}, we establish the striated regularity for the density using the geometric tools and striated distribution space theory from \cite{BCD}.  Using \eqref{X1}, we derive the evolution equations for $\divv{\bf X}_v$ and $\curl{\bf X}_v$ and obtain their $L^p$ estimates. The Hodge decomposition then gives the estimate for $\|\nabla{\bf X}_v\|_{L^p}$ (see \eqref{3.84}). Combining the previous {\it a priori} estimates with the Gr\"onwall inequality, we obtain the estimate for ${A}_4(T)$, which requires refined estimates for $\|\sqrt\rho\dot{\bf u}\|_{L^1((0,t);L^p)}$ and $\|\nabla\theta\|_{L^1((0,t);L^p)}$ (see \eqref{re}--\eqref{re2}). To prove the uniqueness of this solution, we require the Lipschitz continuity of $\nabla{\bf u}$. To this end, we decompose the velocity gradient as follows
\begin{align}\label{1.25}
(\nabla{\bf u})^{ij}\notag&=\left[-\nabla(-\Delta)^{-1}\nabla\divv{\bf u}+\nabla(-\Delta)^{-1}\curl\curl{\bf u}\right]^{ij}\notag\\
&=\left[-\frac{1}{2\mu+\lambda}\nabla(-\Delta)^{-1}\nabla(G+R(\rho\theta-1))+\nabla(-\Delta)^{-1}\curl\curl{\bf u}\right]^{ij}\notag\\
&=\underbrace{\frac{1}{2\mu+\lambda}\mathcal{R}^i\mathcal{R}^j(-\Delta)^{-1}\divv({\rho\dot{\bf u}})-\frac{1}{\mu}\varepsilon_{jkl}\mathcal{R}^i\mathcal{R}^k\left((-\Delta)^{-1}\curl(\rho\dot{\bf u})\right)^l}_{(\nabla\tilde{\bf u})^{ij}}\underbrace{-\frac{1}{2\mu+\lambda}\mathcal{R}^i\mathcal{R}^j\left(R(\rho\theta-1)\right)}_{(\nabla{\bf u}_\theta)^{ij}}\notag\\
&\triangleq (\nabla\tilde{\bf u})^{ij}+(\nabla{\bf u}_{\theta})^{ij},
\end{align}
which reduces the problem to deriving separate estimates for $\|\nabla\tilde{\bf u}\|_{L^1([0,T];L^\infty(\mathbb{R}^3))}$ and $\|\nabla{\bf u}_{\theta}\|_{L^1([0,T];L^\infty(\mathbb{R}^3))}$.

The estimate for $\|\nabla{\bf u}_{\theta}\|_{L^1([0,T];L^\infty(\mathbb{R}^3))}$ is particularly challenging. The difficulty stems from the unboundedness of Riesz operators on $L^\infty$. To overcome this obstacle, we utilize the following logarithmic-type inequality in \cite{BCD}:
\begin{equation}
\|\mathcal{R}^i\mathcal{R}^jf\|_{L^{\infty}(\mathbb{R}^3)}\le C\|f\|_{L^q(\mathbb{R}^3)}+C\|f\|_{L^\infty(\mathbb{R}^3)}\left(1+\log\left(e+\frac{\|f\|_{\mathbb{L}^p_{\mathcal{X}}(\mathbb{R}^3)}}{\|f\|_{L^\infty(\mathbb{R}^3)}}\right)\right),
\end{equation}
 which in turn requires us to establish striated regularity for $\|\rho\theta-1\|_{L^p_{\mathcal{X}}}$ (see \eqref{3.88}) and show that $(\rho\theta-1)(t)\in L^\infty\cap L^2$ for all $t\in [0,T]$. The absence of an $L^\infty$ bound for the temperature necessitates that we rely on the compatibility conditions to establish time-unweighted estimates (see \eqref{3.66} and \eqref{3.69}). We thus obtain an upper bound for $\|\nabla{\bf u}\|_{L^1([0,T];L^\infty)}$ using the above method. Combining this bound on $\|\nabla {\bf u}\|_{L^\infty}$ with the previously established estimate for ${A}_4(t)$, we deduce directly from the definition of $\|\rho\|_{L^p_\mathcal{X}}$ that $\rho \in L^p_\mathcal{X}$. Finally, we prove the uniqueness of solutions in the compressible non-isentropic case in Lagrangian coordinates, using the previously established striated regularity and estimates for $\|\nabla{\bf u}\|_{L^1([0,T];L^\infty)}$.

The rest of the paper is organized as follows. In the next section, we recall some known facts and elementary inequalities that will be used later. Section \ref{sec3} is devoted to establishing uniform {\it a priori} estimates. Then we give the proof of Theorem \ref{1mainth} in Section \ref{sec5}, while the proof of Theorem \ref{2mainth} is carried out in the last section.

\section{Preliminaries}\label{sec2}

In this section we collect some elementary facts and inequalities that will be used later.

To begin with, it is straightforward to verify that, for a classical solution $(\rho,{\bf u},\theta)$, the system \eqref{1.1}--\eqref{far} can be reformulated in the following equivalent form:
\begin{align}\label{2.2.1}
\begin{cases}
 \rho_t+\divv(\rho {\bf u})=0,\\
(\rho {\bf u})_t+\divv(\rho {\bf u}\otimes{\bf u})+\nabla P(\rho)=\mu\Delta {\bf u}+(\mu+\lambda) \nabla\divv{\bf u},\\
\frac{R}{\gamma-1}\rho(\theta_t+{\bf u}\cdot\nabla\theta)+P\divv{\bf u}=\kappa\Delta{\bf \theta}+\lambda(\divv{\bf u})^2+2\mu|\mathfrak{D}({\bf u})|^2,
\end{cases}
\end{align}
with the far-field behavior
\begin{equation}\label{2.2.2}
(\rho_0({\bf x}),{\bf u}_0({\bf x}),{\bf \theta}_0({\bf x}))\rightarrow (1,{\bf 0}, 1)~\text{as}~|{\bf x}|\rightarrow \infty,
\end{equation}
and the initial data
\begin{equation}\label{2.2.3}(\rho,\rho{\bf u},\rho{\bf\theta})\big|_{t=0}=(\rho_0({\bf x}),\rho_0{\bf u}_0({\bf x}),\rho_0{\bf \theta}_0({\bf x})),\ \ {\bf x}\in\mathbb R^3.
\end{equation}

Similar to the proofs to \cite[Theorem 1.4]{LZ} and \cite[Theorem 5.2]{MN}, we have the local existence of solutions.
\begin{Lemma}\label{lemm2.1}
Assume that $(\rho_0, {\bf u}_0, \theta_0)$ satisfies \eqref{1.9}--\eqref{DD}, and \eqref{1.14}. We further assume the strict positivity of initial data as follows:
\begin{align*}
0<\underline\rho\leq \rho_0,  \ \ 0<\underline\theta\leq \theta_0.\
\end{align*}
Then there exists a small time $T>0$ and a solution $(\rho, {\bf u}, \theta)$ to the Cauchy problem \eqref{1.1}--\eqref{far} on $\mathbb{R}^3\times(0, T)$ satisfying the following properties:
\begin{align*}
\begin{cases}
({\bf u},\theta-1)\in C([0,T], H^1(\mathbb{R}^3)),\ (\dot{\bf u},\dot{\theta})\in C([0,T], L^2(\mathbb{R}^3)),\\
(\sqrt\sigma\nabla\dot{\bf u},\sqrt\sigma\nabla\dot\theta,\sigma\ddot{\bf u},\sigma\ddot\theta)\in L^\infty((0,T), L^2(\mathbb{R}^3)),\ (\nabla\dot{\bf u},\nabla\dot{\theta})\in L^2((0,T)\times\mathbb{R}^3)\\
(\sqrt\sigma\ddot{\bf u},\sqrt\sigma\ddot\theta,\sigma\nabla\ddot{\bf u},\sigma\nabla\ddot\theta)\in L^2((0,T)\times\mathbb{R}^3),\\
\rho\in \mathbb{L}^p_{\mathcal{X}(t)}(\mathbb{R}^3), \  \text{for all}\ 0<t<T,
\end{cases}
\end{align*}
where $\sigma(t)\triangleq \min\{1,t\}$ and $\mathcal{X}(t)=\{{\bf X}_v\}_{1\le v\le m}$ is the nondegenerate family of vector fields transported by the fluid flow. More precisely, each vector field ${\bf X}_v$$(1\le v\le m)$ uniquely solves the following Cauchy problem:
\begin{align}\label{X1}
\begin{cases}
\partial_t{\bf X}_v+{\bf u}\cdot\nabla{\bf X}_v=\partial_{{\bf X}_v}{\bf u}=({\bf X}_v\cdot\nabla){\bf u},\\
{\bf X}_{v|t=0}={\bf X}_{0,v}.
\end{cases}
\end{align}
The velocity field is Lipschitz continuous when integrated in time, that is, $\nabla{\bf u}\in L^1((0, T);L^\infty)$. Moreover, for any $({\bf x},t)\in \mathbb{R}^3\times[0,T]$, the following estimate holds
\begin{align}\label{2.2.4}
\theta({\bf x}, t)\geq \inf\limits_{{\bf x}\in \mathbb{R}^3}\theta_0({\bf x})\exp\left\{-(\gamma-1)\int_0^T\|\divv{\bf u}(s)\|_{L^\infty}\mathrm{d}s\right\},
\end{align}
provided $\inf\limits_{{\bf x}\in \mathbb{R}^3}\theta_0({\bf x})\geq0$.
\end{Lemma}

Next, we recall the well-known Gagliardo--Nirenberg inequality (see \cite[Theorem 12.87]{LG}).
 \begin{Lemma}\label{1interpolation}
 (Gagliardo--Nirenberg inequality, general case). Let $1 \leq$ $p, q \leq \infty, m \in \mathbb{N}, k \in \mathbb{N}_0$, with $0 \leq k<m$, and let $a$, $r$ be such that
\begin{align*}
0 \leq a \leq 1-\frac{k}{m}
\end{align*}
and
\begin{align*}
(1-a)\left(\frac{1}{p}-\frac{m-k}{3}\right)+a\left(\frac{1}{q}+\frac{k}{3}\right)\
=\frac{1}{r}\in[0,1].
\end{align*}
Then there exists a constant $C=C(m, p, q, a, k)>0$ such that
\begin{equation}\label{2.1}
\|\nabla^k f\|_{L^r} \leq C\|f\|_{L^q}^a\left\|\nabla^m f\right\|_{L^p}^{1-a}
\end{equation}
for every $f \in L^q\left(\mathbb{R}^3\right) \cap \dot{W}^{m, p}\left(\mathbb{R}^3\right)$(where the homogeneous Sobolev space $\dot{W}^{m, p}\left(\mathbb{R}^3\right)$ is the space of all functions $f\in  L_{\loc}^1(\mathbb{R}^3)$ whose $\alpha$-th weak derivative $\partial^\alpha f$ belongs to $L^p(\mathbb{R}^3)$
with $|\alpha|=m$), with the following exceptional cases:

\vspace{0.1cm}

(i) If $k=0, m p<3$, and $q=\infty$, we assume that $f$ vanishes at infinity.

\vspace{0.2cm}

(ii) If $1<p<\infty$ and $m-k-\frac3p$ is a nonnegative integer, then \eqref{2.1} only holds for $0<a \leq 1-\frac{k}{m}$.
\end{Lemma}

By adapting the arguments in \cite[lemma 2.3]{HL}, we have
the following Poincar\'e--type inequality.
\begin{Lemma}\label{lem2.2.2}
Under the assumptions that $\rho\geq 0$ and $\rho-1\in L^2$, there exists a universal positive constant $C$, such that for any open set $\Sigma\subset\mathbb{R}^3$ and $f\in \{f\in\mathcal{D}^1 | \ \rho|f|^r\in L^1(\Sigma)\}$ with $r\in [1,2],$ the following estimate holds
\begin{align} \label{z2.2.2}
\int_{\Sigma}|f|^r\mathrm{d}{\bf x}\le C\int_{\Sigma}\rho|f|^r\mathrm{d}{\bf x}+C\|\rho-1\|_{L^2}^{\frac{6-r}{3}}\|\nabla f\|_{L^2}^r.
\end{align}
\begin{proof}
It follows from \eqref{2.1} and Young's inequality that
\begin{align*}
\int_{\Sigma}|f|^r\mathrm{d}{\bf x}&\le \int_{\Sigma}\rho|f|^r\mathrm{d}{\bf x}+\int_{\Sigma}|\rho-1||f|^r\mathrm{d}{\bf x}\notag\\
&\le \int_{\Sigma}\rho|f|^r\mathrm{d}{\bf x}+\|\rho-1\|_{L^2}\|f\|_{L^r(\Sigma)}^{\frac{r(3-r)}{6-r}}\|f\|_{L^6}^{\frac{3r}{6-r}}\notag\\
&\le \int_{\Sigma}\rho|f|^r\mathrm{d}{\bf x}+\f12\int_{\Sigma}|f|^r\mathrm{d}{\bf x}+C\|\rho-1\|_{L^2}^{\frac{6-r}{3}}\|\nabla f\|_{L^2}^{r},
\end{align*}
which implies \eqref{z2.2.2} directly.
\end{proof}
\end{Lemma}

Next, the following estimates follow from \eqref{1.8}, the fact $2\mu+\lambda>\mu$, and the standard $L^p$-estimate of elliptic system, whose proof can be found in \cite[Lemma 2.3]{HLX12}.
\begin{Lemma}\label{Lemm2.2} Let $(\rho,{\bf u},{\bf \theta})$ be as in Theorem \ref{1mainth}, then, for $p\in[2,6]$, there exists a positive constant $C$ depending only on $\mu$, $R$, and $p$ such that
\begin{equation}\norm{\nabla G}_{L^p}+\norm{\nabla{\bf w}}_{L^p}\leq C\norm{\rho\dot {\bf u}}_{L^p},\label{2.2}\end{equation}
\begin{equation}\norm{G}_{L^p}\leq C\norm{\rho\dot {\bf u}}_{L^2}^\frac{3p-6}{2p}\left((\lambda+2\mu)\norm{\divv{\bf u}}_{L^2}+\norm{\rho\theta-1}_{L^2}\right)^\frac{6-p}{2p},\label{2.3}\end{equation}
\begin{equation}\norm{{\bf w}}_{L^p}\leq C\norm{\rho\dot {\bf u}}_{L^2}^\frac{3p-6}{2p}\norm{\nabla{\bf u}}_{L^2}^\frac{6-p}{2p},\label{bu2.3}\end{equation}
\begin{equation}\norm{\nabla {\bf u}}_{L^6}\leq C\big(\|\rho\dot{\bf u}\|_{L^2}+\|\rho\theta-1\|_{L^6}\big).\label{2.5}\end{equation}
\end{Lemma}

We use the following inequality (see \cite[Lemma 2.5]{HL}) to derive a uniform upper bound on the density.
\begin{Lemma}[Gr\"onwall-type inequality]\label{lemm2.5}
For $T>0$ and $T_1\in [0,T]$, assume $g\in L^p(0,T_1)\cap L^q(T_1,T)$ with $p, q\geq 1$. Let $y\in W^{1,1}(0,T)$ be the solution of the ODE system
\begin{align*}
y'(t)+\beta y(t)\le g(t)\ \ \text{on} \ [0, T],\ y(0)=y_0,
\end{align*}
where $\beta>0$ is a positive constant. Then,
\begin{align*}
\sup\limits_{0\le t\le T}y(t)\le |y_0|+(1+\beta^{-1})(\|g\|_{L^p(0, T_1)}+\|g\|_{L^q(T_1, T)}).
\end{align*}
\end{Lemma}

The following Hodge-type decomposition is given in \cite{JA}.
\begin{Lemma}
Let $2<p<6$. For ${\bf u}\in W^{1,p}(\mathbb{R}^3)$, there exists a positive constant C depending only on $p$ such that
\begin{align}\label{div-curl}
\|\nabla{\bf u}\|_{L^p}\le C(\|\divv{\bf u}\|_{L^p}+\|\curl{\bf u}\|_{L^p}).
\end{align}
\end{Lemma}

From the work of Bahouri--Chemin--Danchin \cite{BCD}, where they established the corresponding tangential regularity of $f$, it follows that $\mathcal{R}^i\mathcal{R}^jf\in L^\infty$. To prove the $L^\infty$ bound for $\mathcal{R}^i\mathcal{R}^j(\rho\theta-1)$,  we employ the key logarithmic inequality below.
\begin{Lemma}\label{log}
Let $\mathcal{X}=({\bf X}_v)_{1\le v\le m}\subset\mathbb{L}^{\infty,p}(\mathbb{R}^3)$, with $p>3$, be a nondegenerate family of $m\in \mathbb{N}^*$ vector fields. Let $1\le q<\infty$, there exists a constant $C$ depending only on $m$, $p$, and $q$ such that, for $f\in L^q(\mathbb{R}^3)\cap L^\infty(\mathbb{R}^3)\cap\mathbb{L}^p_{\mathcal{X}}(\mathbb{R}^3)$,
\begin{align}\label{logg}
\|\mathcal{R}^i\mathcal{R}^jf\|_{L^{\infty}(\mathbb{R}^3)}\le C\|f\|_{L^q(\mathbb{R}^3)}+C\|f\|_{L^\infty(\mathbb{R}^3)}\left(1+\log\left(e+\frac{\|f\|_{\mathbb{L}^p_{\mathcal{X}}(\mathbb{R}^3)}}{\|f\|_{L^\infty(\mathbb{R}^3)}}\right)\right).
\end{align}
\end{Lemma}

\begin{Lemma}
Let $\mathcal{X}=({\bf X}_v)_{1\le v\le m}\subset\mathbb{L}^{\infty,p}(\mathbb{R}^3)$, with $p>3$, be a nondegenerate family of $m\in \mathbb{N}^*$ vector fields. There exists a constant C depending only m and p such that
\begin{align}\label{Ix}
I(\mathcal{X})\geq I(\mathcal{X}_0)\exp\left(-C\int_0^t\|\nabla{\bf u}(s)\|_{L^\infty}\mathrm{d}s\right).
\end{align}
\end{Lemma}

To prove that the mollified initial data satisfy the compatibility conditions in Section \ref{sec5}, we require the following result in \cite[Lemma 1.4]{BCD}.
\begin{Lemma}\label{2.99}
Let $p,q,r\in [1,\infty]$ with $\frac{1}{p}+\frac{1}{r}=1+\frac{1}{q}.$ For any $f\in L^p(\mathbb{R}^3)$ and $g\in L^r(\mathbb{R}^3)$, we have
\begin{align}
\|f*g\|_{L^q}\le C\|f\|_{L^p}\|g\|_{L^r}.
\end{align}
\end{Lemma}
\section{\textit{A priori} estimates}\label{sec3}

In this section we establish certain \textit{a priori} bounds for solutions of \eqref{2.2.1}--\eqref{2.2.3} guaranteed by Lemma \ref{lemm2.1}. We should point out that these bounds are independent of $\lambda$, the lower bound of $\rho$, the initial regularity, and the time of existence. Specifically, let $T>0$ be fixed and assume that $(\rho,{\bf u},{\bf \theta})$ is the strong solution of the Cauchy problem \eqref{1.1}--\eqref{far} on $\mathbb R^3\times(0,T]$, we define auxiliary functionals as
\begin{align}\label{3.1}
 A_1(T)\triangleq&\frac{R}{2(\gamma-1)}\sup\limits_{0 \le t\le T}\int\rho({\bf \theta}-1)^2\mathrm{d}{\bf x}+\int_0^T\big(\mu\|\nabla{\bf u}\|_{L^2}^2+(\mu+\lambda)\|\divv{\bf u}\|_{L^2}^2+\kappa\|\nabla\theta\|_{L^2}^2\big)\mathrm{d}t,\\
A_2(T)\triangleq&\sup_{0\le t\le T}\big(\sigma\mu\|\nabla{\bf u}\|_{L^2}^2+\sigma(\mu+\lambda)\|\divv{\bf u}\|_{L^2}^2)+\sigma^2\|\sqrt\rho\dot{\bf u}\|_{L^2}^2+\sigma^2\kappa\|\nabla\theta\|_{L^2}^2\big)\notag\\
&+\int_0^T\bigg(\sigma\|\sqrt\rho\dot{\bf u}\|_{L^2}^2+\sigma^2\mu\|\nabla \dot{\bf u}\|_{L^2}^2+\sigma^2\frac{\mu+\lambda}{(2\mu+\lambda)^2}\| \dot{G}\|_{L^2}^2+\sigma^2\frac{R}{\gamma-1}\|\sqrt\rho\dot\theta\|_{L^2}^2\bigg)\mathrm{d}t,\label{3.2}\\
A_3(T)\triangleq& \sup_{0\le t\le T}\big(\mu\|\nabla{\bf u}\|_{L^2}^2+(\mu+\lambda)\|\divv{\bf u}\|_{L^2}^2)+\int_0^T\|\sqrt\rho\dot{\bf u}\|_{L^2}^2\mathrm{d}t,\label{3.3}
\end{align}
where
\begin{align*}
\sigma=\sigma(t)\overset{\text{def}}=\min\{1,t\}.
\end{align*}
It is worth mentioning that the difference between the new variable $\dot{G}$ and the conventional notation $\divv{\dot{\bf u}}$ in the literature is that the former has one item missing from their expressions.

We now establish the following key a priori bounds, which guarantee that $(\rho, {\bf u}, \theta)$ remains uniformly bounded.
\begin{proposition}\label{Proposition3.1}
For given numbers $M>0$, $\bar\rho>\max\{2,\alpha\}$, and $\bar\theta>1$, assume that $(\rho_0,{\bf u}_0,\theta_0)$ satisfies
\begin{equation}\label{3.4}
0<\inf{\rho_0}\leq\sup{\rho_0}<\bar\rho, \ \ 0<\inf{\theta_0}\leq\sup{\theta_0}\leq\bar\theta,\ \ \mu^{\f12}\|\nabla{\bf u}_0\|_{L^2}+(2\mu+\lambda)^\f12\|\divv{\bf u}\|_{L^2}\leq M.
\end{equation}
Then there exists a positive constant $\varepsilon$ depending only on $\mu,\kappa, R,\gamma,\bar\rho,\bar\theta, M$ such that if $(\rho,{\bf u},\theta)$ is a strong solution of the Cauchy problem \eqref{2.2.1}--\eqref{2.2.3} on $\mathbb{R}^3\times(0,T]$ satisfying
\begin{equation}\label{3.5}
0<\rho\le 2\bar\rho,\ \ A_1(T)\le 2C_0^{\f14},\ \ A_2(T)\le 2C_0^{\f16},\ \ A_3(\sigma(T))\le 3K,
\end{equation}
then one has
\begin{equation}\label{3.6}
0<\rho\le \frac{7\bar\rho}{4},\ \ A_1(T)\le C_0^{\f14},\ \ A_2(T)\le C_0^{\f16},\ \ A_3(\sigma(T))\le 2K,
\end{equation}
provided that
$$C_0\le \varepsilon_0.$$
\end{proposition}

Before proving Proposition \ref{Proposition3.1}, we show some necessary \textit{a priori} estimates, see Lemmas \ref{lemma3.1}--\ref{lemma3.9} below.
We start with the elementary energy estimate of
$\left(\rho,{\bf u},\theta\right)$.

\begin{Lemma}\label{lemma3.1}
It holds that
\begin{equation}\label{3.7}
\sup\limits_{0\le t\le T}\int\bigg(\frac{1}{2}\rho|{\bf u}|^2+(\rho-1)^2\bigg)\mathrm{d}{\bf x}\le C(\bar\rho)C_0
\end{equation}
and
\begin{equation}\label{3.8}
\|\theta(\cdot,t)-1\|_{L^2}\le C(\bar\rho)\big(C_0^{\f12}+C_0^{\f13}\|\nabla\theta(\cdot,t)\|_{L^2}\big).
\end{equation}
\end{Lemma}
\begin{proof}
First, it follows from \eqref{2.2.4} and \eqref{3.4} that, for all $({\bf x},t)\in \mathbb{R}^3\times(0,T),$
\begin{equation*}
\theta({\bf x},t)>0.
\end{equation*}
Multiplying \eqref{2.2.1}$_2$ by ${\bf u}$ and \eqref{2.2.1}$_3$ by $1-\theta^{-1}$, respectively, integrating the resultants over $\mathbb R^3$, and summing them, we arrive at
\begin{align}\label{3.9}
E'(t)=&-\int\left(\frac{\lambda(\divv{\bf u})^2+2\mu|\mathfrak{D}({\bf u})|^2}{\theta}+\kappa\frac{|\nabla\theta|^2}{\theta^2}\right)\mathrm{d}{\bf x}
-\int\mu\left(|\nabla{\bf u}|^2+(\divv{\bf u})^2-2|\mathfrak{D}({\bf u})|^2\right)\mathrm{d}{\bf x}\notag\\
=&-\int\left(\frac{\lambda(\divv{\bf u})^2+2\mu|\mathfrak{D}({\bf u})|^2}{\theta}+\kappa\frac{|\nabla\theta|^2}{\theta^2}\right)\mathrm{d}{\bf x},
\end{align}
where we have used
\begin{align*}
2\int|\mathfrak{D}({\bf u})|^2\mathrm{d}{\bf x}=\int\left(|\nabla{\bf u}|^2+(\divv{\bf u})^2\right)\mathrm{d}{\bf x}.
\end{align*}

Subsequently, by integrating \eqref{3.9} with respect to $t$ over $(0,T)$, it follows that
\begin{align}\label{3.10}
\sup\limits_{0\le t\le T}E(t)+\int_0^{T}\int\left(\frac{\lambda(\divv{\bf u})^2+2\mu|\mathfrak{D}({\bf u})|^2}{\theta}+\kappa\frac{|\nabla\theta|^2}{\theta^2}\right)\mathrm{d}{\bf x}\mathrm{d}t\le CC_0.
\end{align}
Employing the Taylor theorem and proceeding as in \cite{HL}, we conclude from \eqref{3.10} that
\begin{align}\label{3.11}
C_0\geq\rho\log\rho-\rho+1=(\rho-1)^2\int_0^1\frac{1-\alpha}{\alpha(\rho-1)+1}\mathrm{d}\alpha\geq \frac{1}{2(2\bar\rho+1)}(\rho-1)^2
\end{align}
and
\begin{align}\label{3.12}
\int\left(\rho(\theta-1)1_{(\theta(\cdot,t)>2)}+\rho(\theta-1)^{2}1_{(\theta(\cdot,t)<3)}\right)\leq C\int\rho(\theta-\log\theta-1)\mathrm{d}{\bf x}\le CC_0,
\end{align}
where we denote by
\begin{align*}
\{\theta(\cdot,t)>2\} \triangleq \{ x \in \mathbb{R}^3 | \theta(x, t) > 2 \},\ \
\{\theta(\cdot,t)<3\} \triangleq \{ x \in \mathbb{R}^3 | \theta(x, t) < 3 \}.
\end{align*}

Next, from \eqref{2.1}, \eqref{z2.2.2}, \eqref{3.11}, and \eqref{3.12}, we obtain that
\begin{align*}
\|\theta(\cdot, t)-1\|_{L^1(\theta(\cdot,t)>2)}\le C\|\rho(\theta-1)\|_{L^1(\theta(\cdot,t)>2)}+C(\bar\rho)C_0^{\f56}
\|\nabla\theta\|_{L^2}
\le C(\bar\rho)C_0+C(\bar\rho)C_0^{\f56}\|\nabla\theta\|_{L^2},
\end{align*}
and consequently,
\begin{align}\label{3.13}
\|\theta(\cdot,t)-1\|_{L^2(\theta(\cdot,t)>2)}\le C\|\theta(\cdot,t)-1\|^\f25_{L^1(\theta(\cdot,t)>2)}\|\nabla\theta(\cdot,t)
\|_{L^2}^{\f35}
\le C(\bar\rho)\big(C_0^{\f12}+C_0^{\f13}\|\nabla\theta(\cdot,t)\|_{L^2}\big).
\end{align}
Similarly, we get that
\begin{align}\label{3.14}
\|\theta(\cdot,t)-1\|_{L^2(\theta(\cdot,t)<3)}\le C(\bar\rho)C_0^{\f12}+C(\bar\rho)C_0^{\f13}\|\nabla\theta(\cdot,t)\|_{L^2}.
\end{align}
Therefore, combining \eqref{3.10}, \eqref{3.11}, \eqref{3.13} and \eqref{3.14} completes the proofs of \eqref{3.7} and \eqref{3.8}.
\end{proof}

The following lemma gives the time-weighted estimate of $\nabla\theta$.
\begin{Lemma}\label{lemma3.3}
Let the condition \eqref{3.5} be satisfied, then there exists a constant $\varepsilon_1$ depending only on $\mu,\kappa, R, \gamma, \bar\rho, \bar\theta$, and $M$ such that
\begin{equation}\label{3.23}
A_1(T)\le C_0^\f14,
\end{equation}
provided $C_0\leq \varepsilon_1$.
\end{Lemma}
\begin{proof}
Multiplying $\eqref{2.2.1}_2$ by ${\bf u}$ and integrating the resulting equality over $\mathbb{R}^3$, one gets that
\begin{align}\label{3.24}
\frac{\mathrm{d}}{\mathrm{d}t}\int\left(\f12\rho|{\bf u}|^2+R(1+\rho\log\rho-\rho)\right)\mathrm{d}{\bf x}+\mu\|\nabla{\bf u}\|_{L^2}^2+(\mu+\lambda)\|\divv{\bf u}\|_{L^2}^2=R\int\rho(\theta-1)\divv{\bf u}\mathrm{d}{\bf x}.
\end{align}
Multiplying $\eqref{2.2.1}_3$ by $\theta-1$ and integrating the resulting equality over $\mathbb{R}^3$ leads to
\begin{align*}
&\frac{R}{2(\gamma-1)}\frac{\mathrm{d}}{\mathrm{d}t}\int\rho(\theta-1)^2\mathrm{d}{\bf x}+\kappa\|\nabla\theta\|_{L^2}^2\notag\\&=-R\int\rho\theta(\theta-1)\divv{\bf u}\mathrm{d}{\bf x}+\lambda\int(\theta-1)(\divv{\bf u})^2\mathrm{d}{\bf x}+2\mu\int(\theta-1)|\mathfrak{D}({\bf u})|^2\mathrm{d}{\bf x}.
\end{align*}
which combined with \eqref{3.24} yields that
\begin{align}\label{3.26}
&\frac{\mathrm{d}}{\mathrm{d}t}\int\left(\f12\rho|{\bf u}|^2+R(1+\rho\log\rho-\rho)+\frac{R}{2(\gamma-1)}\rho(\theta-1)^2\right)\mathrm{d}{\bf x}+\mu\|\nabla{\bf u}\|_{L^2}^2+(\mu+\lambda)\|\divv{\bf u}\|_{L^2}^2+\kappa\|\nabla\theta\|_{L^2}^2\notag\\
&=-R\int\rho(\theta-1)^2\divv{\bf u}\mathrm{d}{\bf x}+\lambda\int(\theta-1)(\divv{\bf u})^2\mathrm{d}{\bf x}+2\mu\int(\theta-1)|\mathfrak{D}({\bf u})|^2\mathrm{d}{\bf x}=\sum\limits_{i=1}^{3}\mathcal{I}_i.
\end{align}

In order to estimate the last two terms in \eqref{3.26}, we begin with the following estimates. By H{\"o}lder's inequality, \eqref{2.1}, \eqref{3.5}, and \eqref{3.7}, we have that, for $p\in [2,6]$,
\begin{align}\label{3.18}
\|\rho\theta-1\|_{L^p} &\le\|\rho(\theta-1)\|_{L^p}+\|\rho-1\|_{L^p}\notag\\
&\le C\|\rho(\theta-1)\|_{L^2}^{\frac{6-p}{2p}}\|\rho(\theta-1)\|_{L^6}^{\frac{3(p-2)}{2p}}+\|\rho-1\|_{L^p}\notag\\
&\le C(\bar\rho)C_0^{\frac{6-p}{16p}}\|\nabla\theta\|_{L^2}^{\frac{3(p-2)}{2p}}+C(\bar\rho)C_0^{\f1p},
\end{align}
which together with \eqref{2.5} yields
\begin{align}\label{3.19}
\|\nabla{\bf u}\|_{L^6}\le C(\|\sqrt\rho\dot{\bf u}\|_{L^2}+\|\nabla\theta\|_{L^2}+C_0^{\f16}).
\end{align}
Using \eqref{2.2},\eqref{3.5}, \eqref{3.8}, \eqref{3.18}, and \eqref{3.19}, we obtain that, if $C_0\le 1$,
\begin{align}
\mathcal{I}_1&\le C\|\sqrt\rho(\theta-1)\|_{L^6}\|\sqrt\rho(\theta-1)\|_{L^3}\|\nabla{\bf u}\|_{L^2}\notag\\
&\le C(\bar\rho)\|\nabla\theta\|_{L^2}^{\f32}\|\sqrt\rho(\theta-1)\|_{L^2}^{\f12}\|\nabla{\bf u}\|_{L^2}\notag\\&\le C(\bar\rho, M)C_0^{\frac{1}{16}}(\|\nabla{\bf u}\|_{L^2}^2+\|\nabla\theta\|_{L^2}^2),\label{3.27}\\
\mathcal{I}_2&\le C\frac{\lambda}{2\mu+\lambda}\int|\theta-1||\divv{\bf u}||G+R(\rho\theta-1)|\mathrm{d}{\bf x}\notag\\
&\le C\|\theta-1\|_{L^3}\|\nabla{\bf u}\|_{L^2}\|G\|_{L^6}+C\|\theta-1\|_{L^6}\|\nabla{\bf u}\|_{L^2}\|\rho\theta-1\|_{L^3}\notag\\
&\le C\|\theta-1\|_{L^2}^{\f12}\|\nabla\theta\|_{L^2}^{\f12}\|\sqrt\rho\dot{\bf u}\|_{L^2}\|\nabla{\bf u}\|_{L^2}+C\|\nabla\theta\|_{L^2}\|\nabla{\bf u}\|_{L^2}\|\rho\theta-1\|_{L^2}^{\f12}\|\rho\theta-1\|_{L^6}^{\f12}\notag\\
&\le CC_0^{\f14}\|\nabla\theta\|_{L^2}^{\f12}\|\sqrt\rho\dot{\bf u}\|_{L^2}\|\nabla{\bf u}\|_{L^2}+CC_0^{\f16}\|\nabla\theta\|_{L^2}\|\sqrt\rho\dot{\bf u}\|_{L^2}\|\nabla{\bf u}\|_{L^2}\notag\\&\quad+CC_0^{\frac{1}{16}}\|\nabla\theta\|_{L^2}\|\nabla{\bf u}\|_{L^2}(\|\nabla\theta\|_{L^2}+C_0^{\f16})^{\f12},\notag\\
&\le CC_0^{\frac{7}{24}}\|\sqrt\rho\dot{\bf u}\|_{L^2}^2+CC_0^{\frac{1}{24}}(\|\nabla{\bf u}\|_{L^2}^2+\|\nabla\theta\|_{L^2}^2),\label{3.28}\\
\mathcal{I}_3&\le C\int|\nabla{\bf u}|^2|\theta-1|\mathrm{d}{\bf x}\notag\\
&\le C\|\nabla{\bf u}\|_{L^2}\|\nabla{\bf u}\|_{L^6}\|\theta-1\|_{L^3}\notag\\&\le C\|\nabla{\bf u}\|_{L^2}(\|\sqrt\rho\dot{\bf u}\|_{L^2}+\|\nabla\theta\|_{L^2}+C_0^{\f16})\|\theta-1\|_{L^2}^{\f12}\|\nabla\theta\|_{L^2}^{\f12}\notag\\
&\le C(C_0^{\f14}\|\nabla\theta\|_{L^2}^{\f12}+C_0^{\f16}\|\nabla\theta\|_{L^2})(\|\sqrt\rho\dot{\bf u}\|_{L^2}+\|\nabla\theta\|_{L^2}+C_0^{\f16})\notag\\
&\le CC_0^{\frac{7}{24}}(\|\sqrt\rho\dot{\bf u}\|_{L^2}^2+1)+CC_0^{\frac{1}{24}}\|\nabla\theta\|_{L^2}^2,\label{3.29}
\end{align}
where we have used
\begin{align}\label{3.30}
&\sup_{0\le t\le T}\big(\mu\|\nabla{\bf u}\|_{L^2}^2+(\mu+\lambda)\|\divv{\bf u}\|_{L^2}^2\big)\notag\\&\le \sup_{0 \le t \le \sigma(T)}\big(\mu\|\nabla{\bf u}\|_{L^2}^2+(\mu+\lambda)\|\divv{\bf u}\|_{L^2}^2\big)
+\sup_{\sigma(T)\le t \le T}\big[\sigma\big(\mu\|\nabla{\bf u}\|_{L^2}^2+(\mu+\lambda)\|\divv{\bf u}\|_{L^2}^2)]\notag\\
&\le C(\bar\rho,M).
\end{align}
Substituting \eqref{3.27}--\eqref{3.29} into \eqref{3.26} and integrating it over $(0,\sigma(T))$, we have that
\begin{align}\label{3.31}
&\sup_{0\le t\le \sigma(T)}\int\left(\f12\rho|{\bf u}|^2+R(1+\rho\log\rho-\rho)+\frac{R}{2(\gamma-1)}\rho(\theta-1)^2\right)\mathrm{d}{\bf x}\notag\\
&\quad+\int_0^{\sigma(T)}\big(\mu\|\nabla{\bf u}\|_{L^2}^2+(\mu+\lambda)\|\divv{\bf u}\|_{L^2}^2+\kappa\|\nabla\theta\|_{L^2}^2\big)\mathrm{d}t\notag\\
&\le CC_0^{\frac{7}{24}}\left(\int_0^{\sigma(T)}\|\sqrt\rho\dot{\bf u}\|_{L^2}^2+1\right)+CC_0^{\frac{1}{24}}\int_0^{\sigma(T)}(\|\nabla{\bf u}\|_{L^2}^2+\|\nabla\theta\|_{L^2}^2)\mathrm{d}t\notag\\
&\le CC_0^{\frac{7}{24}}.
\end{align}
For $t\in [\sigma(T),T]$, a straightforward computation yields
\begin{align}\label{3.32}
\int|\theta-1||\nabla{\bf u}|^2\mathrm{d}{\bf x}&\le C\|\theta-1\|_{L^6}\|\nabla{\bf u}\|_{L^2}^{\f32}\|\nabla{\bf u}\|_{L^6}^{\f12}\notag\\
&\le C\|\nabla\theta\|_{L^2}\|\nabla{\bf u}\|_{L^2}^{\f32}\left(\|\sqrt\rho\dot{\bf u}\|_{L^2}^{\f12}+\|\nabla\theta\|_{L^2}^{\f12}+C_0^{\frac{1}{12}}\right)\notag\\
&\le CC_0^{\frac{1}{12}}(\|\nabla{\bf u}\|_{L^2}^2+\|\nabla\theta\|_{L^2}^2),
\end{align}
where we have used
\begin{align*}
\sup_{\sigma(T)\le t\le T}(\sigma\|\sqrt\rho\dot{\bf u}\|_{L^2}^{\f12})\le CC_0^{\frac{1}{24}}, \ \ \sup_{\sigma(T)\le t\le T}\|\nabla{\bf u}\|_{L^2}\le CC_0^{\frac{1}{12}}.
\end{align*}
Then, substituting \eqref{3.27}, \eqref{3.28}, and \eqref{3.32} into \eqref{3.26} and integrating over $(\sigma(T),T)$ yields
\begin{align}\label{3.33}
&\sup_{\sigma(T)\le t\le T}\int\left(\f12\rho|{\bf u}|^2+R(1+\rho\log\rho-\rho)+\frac{R}{2(\gamma-1)}\rho(\theta-1)^2\right)\mathrm{d}{\bf x}\notag\\
&\quad+\int_{\sigma(T)}^T\big(\mu\|\nabla{\bf u}\|_{L^2}^2+(\mu+\lambda)\|\divv{\bf u}\|_{L^2}^2+\kappa\|\nabla\theta\|_{L^2}^2\big)\mathrm{d}t\notag\\
&\le CC_0^{\frac{7}{24}}+CC_0^{\f13}\le CC_0^{\frac{7}{24}}.
\end{align}
It follows directly from \eqref{3.31} and \eqref{3.33} that
\begin{align*}
&\sup_{0\le t\le T}\int\left(\f12\rho|{\bf u}|^2+R(1+\rho\log\rho-\rho)+\frac{R}{2(\gamma-1)}\rho(\theta-1)^2\right)\mathrm{d}{\bf x}\notag\\
&\quad+\int_{0}^T\big(\mu\|\nabla{\bf u}\|_{L^2}^2+(\mu+\lambda)\|\divv{\bf u}\|_{L^2}^2+\kappa\|\nabla\theta\|_{L^2}^2\big)\mathrm{d}t\notag\\
&\le C_1C_0^{\frac{7}{24}}\le C_0^{\f14}
\end{align*}
provided
\begin{align*}
C_0\leq\varepsilon_1\triangleq\min\left\{1,
\frac{1}{C_1^{24}}\right\}.\tag*{\qedhere}
\end{align*}
\end{proof}

Inspired by the approach developed in \cite{hoff}, to close ${A}_2(T)$, we establish two key lemmas (Lemma \ref{lemma3.5} and Lemma \ref{lemm2}) which give important estimates for $\dot{u}$, $\dot{G}$, and $\dot{\theta}$.
\begin{Lemma}\label{lemma3.5}
Let the condition \eqref{3.5} be satisfied, then it holds that
\begin{align}\label{3.34}
&\sup_{0\le t\le T}\big[\sigma^2\left(\|\sqrt\rho\dot{\bf u}\|_{L^2}^2+\kappa\|\nabla\theta\|_{L^2}^2\right)\big]+\int_0^T\sigma^2\left(\frac{R}{\gamma-1}\|\sqrt\rho\dot\theta\|_{L^2}^2+\mu\|\nabla\dot{\bf u}\|_{L^2}^2+\frac{\mu+\lambda}{(2\mu+\lambda)^2}\|\dot G\|_{L^2}^2\right)\mathrm{d}t\notag\\
&\le  CC_0^{\frac{5}{24}}+\int_0^T\sigma\|\sqrt\rho\dot{\bf u}\|_{L^2}^2\mathrm{d}t+C\int_0^{T}\sigma^2\|\nabla{\bf u}\|_{L^4}^4\mathrm{d}t,
\end{align}
provided $C_0\leq \varepsilon_1$.
\end{Lemma}
\begin{proof}
According to the definition of material derivative, we can rewrite \eqref{2.2.1}$_2$ as
\begin{align}\label{3.35}
\rho\dot {\bf u}=\mu\Delta {\bf u}+(\mu+\lambda)\nabla \divv{\bf u}-\nabla P(\rho,\theta)
=\mu\Delta {\bf u}+\frac{\mu+\lambda}{2\mu+\lambda}\nabla G-\frac{\mu}{2\mu+\lambda}\nabla(R(\rho\theta-1)).
\end{align}
For $m\ge 0$, operating $\sigma^m\dot{\bf u}^{j}[\partial/\partial t+\divv({\bf u}\cdot)]$ to the $j$-th equation of \eqref{3.35} and integrating the resulting equation over $\mathbb R^3$, we obtain after adding them together that
\begin{align}\label{3.36}
&\frac{1}{2}\frac{\mathrm{d}}{\mathrm{d}t}\int\sigma^m \rho|\dot{\bf u}|^2\mathrm{d}{\bf x}-\frac{m}{2}\sigma^{m-1}\sigma'\int\rho|\dot{\bf u}|^2\mathrm{d}{\bf x}\nonumber\\&=-\sigma^m\frac{R\mu}{2\mu+\lambda}\int\dot u^j\left[(\rho\theta-1)_{tj}+\divv((\rho\theta-1)_j{\bf u})\right]\mathrm{d}{\bf x}
+\mu\sigma^m\int\dot u^j\big[\Delta u^j_t+\divv({\bf u}\Delta u^j)\big]\mathrm{d}{\bf x}
\nonumber\\&\quad+\frac{\mu+\lambda}{2\mu+\lambda}\sigma^m\int\dot u^j\left[(G)_{t j}+\divv({\bf u}G_j)\right]\mathrm{d}{\bf x}=\sum\limits_{i=1}^{3}\mathcal{J}_i.
\end{align}

Based on \eqref{2.2.1}$_1$, $\eqref{2.2.1}_2$, and $P=R\rho\theta$, we obtain the following equation
\begin{align}\label{3.37}
P_t=R\rho\dot\theta-\divv(P{\bf u}).
\end{align}
Integration by parts together with \eqref{3.5}, \eqref{3.18}, \eqref{3.30}, \eqref{3.37}, and Young's inequality yields that
\begin{align}\label{3.38}
\mathcal J_1=&\sigma^m\frac{\mu}{2\mu+\lambda}\int P_t\divv{\dot{\bf u}}\mathrm{d}{\bf x}+\sigma^m\frac{R\mu}{2\mu+\lambda}\int(\rho\theta)_j{\bf u}\cdot\nabla\dot{u}^{j}\mathrm{d}{\bf x}\notag\\
&=\sigma^m\frac{R\mu}{2\mu+\lambda}\int\rho\dot\theta\divv{\dot{\bf u}}\mathrm{d}{\bf x}-\sigma^m\frac{\mu}{2\mu+\lambda}\int P\divv{\bf u}\divv{\dot{\bf u}}\mathrm{d}{\bf x}-\sigma^m\frac{\mu}{2\mu+\lambda}\int{\bf u}\cdot\nabla P\divv{\dot{\bf u}}\mathrm{d}{\bf x}\notag\\
&\quad +\sigma^m\frac{R\mu}{2\mu+\lambda}\int(\rho\theta)_j{\bf u}\cdot\nabla\dot{u}^{j}\mathrm{d}{\bf x}\notag\\
&= \sigma^m\frac{R\mu}{2\mu+\lambda}\int\rho\dot\theta\divv{\dot{\bf u}}\mathrm{d}{\bf x}-\sigma^m\frac{R\mu}{2\mu+\lambda}\int \rho\theta\divv{\bf u}\divv{\dot{\bf u}}\mathrm{d}{\bf x}+\sigma^m\frac{R\mu}{2\mu+\lambda}\int\rho\theta\divv{\bf u}\divv{\dot{\bf u}}\mathrm{d}{\bf x}\notag\\
&\quad+\sigma^m\frac{R\mu}{2\mu+\lambda}\int\rho\theta{\bf u}\cdot\nabla\divv{\dot{\bf u}}\mathrm{d}{\bf x}-\sigma^m\frac{R\mu}{2\mu+\lambda}\int\rho\theta{\bf u}_j\cdot\nabla\dot{u}^{j}\mathrm{d}{\bf x}-\sigma^m\frac{R\mu}{2\mu+\lambda}\int\rho\theta{\bf u}\cdot\nabla\divv{\dot{\bf u}}\mathrm{d}{\bf x}\notag\\
&= \sigma^m\frac{R\mu}{2\mu+\lambda}\int\rho\dot\theta\divv{\dot{\bf u}}\mathrm{d}{\bf x}-\sigma^m\frac{R\mu}{2\mu+\lambda}\int\rho\theta{\bf u}_j\cdot\nabla\dot{u}^{j}\mathrm{d}{\bf x}\notag\\
&\le C\sigma^m\frac{R}{\gamma-1}\|\nabla\dot{\bf u}\|_{L^2}\|\rho\dot\theta\|_{L^2}+C\sigma^m\|\theta-1\|_{L^6}\|\nabla{\bf u}\|_{L^3}\|\nabla\dot{\bf u}\|_{L^2}+C\sigma^m\|\nabla{\bf u}\|_{L^2}\|\nabla\dot{\bf u}\|_{L^2}\notag\\
&\le \sigma^m\frac{\mu}{4}\|\nabla\dot{\bf u}\|_{L^2}^2+C\sigma^m\frac{R}{\gamma-1}\|\sqrt\rho\dot\theta\|_{L^2}^2+C\sigma^m\|\nabla\theta\|_{L^2}^2\|\nabla{\bf u}\|_{L^2}(\|\sqrt\rho\dot{\bf u}\|_{L^2}+\|\nabla\theta\|_{L^2}+C_0^{\f16})+C\|\nabla{\bf u}\|_{L^2}^2\notag\\
&\le \sigma^m\frac{\mu}{4}\|\nabla\dot{\bf u}\|_{L^2}^2+C\sigma^m\|\sqrt\rho\dot\theta\|_{L^2}^2+C\sigma^m\|\nabla\theta\|_{L^2}^4+C\sigma^m\|\nabla{\bf u}\|_{L^2}^2(1+\|\sqrt\rho\dot{\bf u}\|_{L^2}^2)+C\|\nabla\theta\|_{L^2}^2.
\end{align}
A direct calculation shows
\begin{align}\label{3.39}
\mathcal{J}_2&=-\sigma^m\mu\int|\nabla\dot{\bf u}|^2\mathrm{d}{\bf x}-\sigma^m\mu\int(u^ku_k^j)_{ii}\dot{u}^j\mathrm{d}{\bf x}+\sigma^m\mu\int(u^ku^j_{ii})_k\dot{u}^j\mathrm{d}{\bf x}\notag\\
&=-\sigma^m\mu\int|\nabla\dot{\bf u}|^2\mathrm{d}{\bf x}+\sigma^m\mu\int(u^ku_k^j)_i\dot{u}_i^j\mathrm{d}{\bf x}+\sigma^m\mu\int u_k^ku_{ii}^j\dot{u}^j\mathrm{d}{\bf x}+\sigma^m\mu\int u^ku_{iik}^j\dot{u}^j\mathrm{d}{\bf x}\notag\\&=-\sigma^m\mu\int|\nabla\dot{\bf u}|^2\mathrm{d}{\bf x}+\sigma^m\mu\int u_i^ku_k^j\dot{u}_i^j\mathrm{d}{\bf x}+\sigma^m\mu\int u^ku_{ki}^j\dot{u}_i^j\mathrm{d}{\bf x}-\sigma^m\mu\int u^j_iu_{k}^k\dot{u}_i^j\mathrm{d}{\bf x}\notag\\
&\quad-\sigma^m\mu\int u^ku_{ik}^j\dot{u}_i^j\mathrm{d}{\bf x}-\sigma^m\mu\int(u_i^ku_i^j)_k\dot{u}^j\mathrm{d}{\bf x}\notag\\
&=-\sigma^m\mu\int|\nabla\dot{\bf u}|^2\mathrm{d}{\bf x}+\sigma^m\mu\int(u_i^ku_k^j\dot{u}_i^j-u_k^ku_i^j\dot{u}_i^j+u_i^ku_i^j\dot{u}_k^j)\mathrm{d}{\bf x}\notag\\
&\le-\frac{3}{4}\sigma^m\mu\|\nabla\dot{\bf u}\|_{L^2}^2+C\sigma^m\|\nabla{\bf u}\|_{L^4}^4.
\end{align}

By combining \eqref{1.7}, $\eqref{2.2.1}_3$,  and \eqref{3.37}, we derive the following identity
\begin{align}\label{3.40}
\divv{\dot{\bf u}}&=\divv{\bf u}_t+{\bf u}\cdot\nabla\divv{\bf u}+u_i^ju^i_j\notag\\
&=\frac{1}{2\mu+\lambda}G_t+\frac{1}{2\mu+\lambda}P_t+\frac{1}{2\mu+\lambda}{\bf u}\cdot\nabla G+\frac{1}{2\mu+\lambda}{\bf u}\cdot\nabla P+u_i^ju^i_j\notag\\
&=\frac{1}{2\mu+\lambda}\dot{G}+\frac{1}{2\mu+\lambda}(P_t+\divv(P{\bf u})-P\divv{\bf u})+u_i^ju^i_j\notag\\
&=\frac{1}{2\mu+\lambda}\dot{G}+\frac{1}{2\mu+\lambda}\left(-\gamma P\divv{\bf u}+(\gamma-1)\kappa\Delta\theta+(\gamma-1)(\lambda(\divv{\bf u})^2+2\mu|\mathfrak{D}({\bf u})|^2)\right)+u_i^ju^i_j.
\end{align}
 Combining \eqref{3.40} with integration by parts and \eqref{2.2}, we obtain that
\begin{align}\label{3.41}
\mathcal{J}_3&=-\sigma^m\frac{\mu+\lambda}{2\mu+\lambda}\int G_t\divv{\dot{\bf u}}\mathrm{d}{\bf x}-\sigma^m\frac{\mu+\lambda}{2\mu+\lambda}\int {\bf u}\cdot\nabla\dot{\bf u}\cdot\nabla G\mathrm{d}{\bf x}\notag\\
&=-\sigma^m\frac{\mu+\lambda}{2\mu+\lambda}\int \dot G\divv{\dot{\bf u}}\mathrm{d}{\bf x}+\sigma^m\frac{\mu+\lambda}{2\mu+\lambda}\int ({\bf u}\cdot\nabla G)\divv{\dot{\bf u}}\mathrm{d}{\bf x}-\sigma^m\frac{\mu+\lambda}{2\mu+\lambda}\int {\bf u}\cdot\nabla\dot{\bf u}\cdot\nabla G\mathrm{d}{\bf x}\notag\\
&=-\sigma^m\frac{\mu+\lambda}{(2\mu+\lambda)^2}\int \dot{G}\left(\dot G+\left(-\gamma P\divv{\bf u}+(\gamma-1)\kappa\Delta\theta+(\gamma-1)(\lambda(\divv{\bf u})^2+2\mu|\mathfrak{D}({\bf u})|^2)\right)\right)\mathrm{d}{\bf x}\notag\\
&\quad-\sigma^m\frac{\mu+\lambda}{2\mu+\lambda}\int \dot{G}u_i^ju_j^i\mathrm{d}{\bf x}-\sigma^m\frac{\mu+\lambda}{2\mu+\lambda}\int G\divv{\bf u}\divv{\dot{\bf u}}\mathrm{d}{\bf x}+\sigma^m\frac{\mu+\lambda}{2\mu+\lambda}\int G{\bf u}_i\cdot\nabla\dot{u}^i\mathrm{d}{\bf x}\notag\\
&\le -\sigma^m\frac{\mu+\lambda}{(2\mu+\lambda)^2}\|\dot G\|_{L^2}^2+C\sigma^m\frac{\mu+\lambda}{(2\mu+\lambda)^2}\|\theta-1\|_{L^6}\|\dot G\|_{L^2}\|\nabla{\bf u}\|_{L^3}+C\sigma^m\frac{\mu+\lambda}{(2\mu+\lambda)^2}\|\dot G\|_{L^2}\|\nabla{\bf u}\|_{L^2}\notag\\
&\quad+C\sigma^m\frac{\mu+\lambda}{(2\mu+\lambda)^2}\|\dot{G}\|_{L^2}\|\nabla^2\theta\|_{L^2}+C\sigma^m\frac{(\mu+\lambda)\lambda}{(2\mu+\lambda)^2}\|\dot G\|_{L^2}\|\divv{\bf u}\|_{L^4}^2+C\sigma^m\frac{(\mu+\lambda)\mu}{(2\mu+\lambda)^2}\|\dot{G}\|_{L^2}\|\nabla{\bf u}\|_{L^4}^2\notag\\
&\quad+C\sigma^m\frac{\mu+\lambda}{2\mu+\lambda}\|\dot G\|_{L^2}\|\nabla{\bf u}\|_{L^4}^2+C\sigma^m\frac{\mu+\lambda}{2\mu+\lambda}\|G\|_{L^6}\|\nabla{\bf u}\|_{L^3}\|\nabla\dot{\bf u}\|_{L^2}\notag\\
&\le -\sigma^m\frac{\mu+\lambda}{2(2\mu+\lambda)^2}\|\dot G\|_{L^2}^2+\sigma^m\frac{\mu}{8}\|\nabla\dot{\bf u}\|_{L^2}^2+C\sigma^m\frac{1}{2\mu+\lambda}\|\nabla^2\theta\|_{L^2}^2+C\sigma^m\|\nabla{\bf u}\|_{L^3}^2\|\sqrt\rho\dot{\bf u}\|_{L^2}^2\notag\\
&\quad +C\sigma^m\|\nabla\theta\|_{L^2}^4+C\sigma^m\|\nabla{\bf u}\|_{L^4}^4+C\sigma^m\|\nabla{\bf u}\|_{L^3}^4+C\|\nabla{\bf u}\|_{L^2}^2.
\end{align}

We now apply the $L^2$-estimate to the elliptic problem given below
\begin{align}
\begin{cases}
\kappa\Delta\theta=\frac{R}{\gamma-1}\rho\dot\theta+R\rho\theta\divv{\bf u}-\lambda(\divv{\bf u})^2-2\mu|\mathfrak{D}({\bf u})|^2,\notag\\
\theta\rightarrow 1\ \ \ \text{as}\ |{\bf x}|\rightarrow\infty,
\end{cases}
\end{align}
gives
\begin{align}\label{3.42}
\|\nabla^2\theta\|_{L^2}^2&\le C(\bar\rho)\left(\frac{R}{\gamma-1}\|\sqrt\rho\dot{\theta}\|_{L^2}^2+\|\theta-1\|_{L^6}^2\|\nabla{\bf u}\|_{L^3}^2+\|\nabla{\bf u}\|_{L^2}^2+(2\mu+\lambda)\|\nabla{\bf u}\|_{L^4}^4\right)\notag\\
&\le C(\bar\rho)\left(\frac{R}{\gamma-1}\|\sqrt\rho\dot{\theta}\|_{L^2}^2+\|\nabla\theta\|_{L^2}^4+\|\nabla{\bf u}\|_{L^2}^2\|\sqrt\rho\dot{\bf u}\|_{L^2}^2+(2\mu+\lambda)\|\nabla{\bf u}\|_{L^4}^4+\|\nabla{\bf u}\|_{L^2}^2\right).
\end{align}
Substituting \eqref{3.38}, \eqref{3.39} and \eqref{3.41} into \eqref{3.36}, we derive that
\begin{align}\label{3.43}
&\frac{\mathrm{d}}{\mathrm{d}t}\left(\sigma^m\|\sqrt\rho\dot{\bf u}\|_{L^2}^2\right)+\sigma^m\mu\|\nabla\dot{\bf u}\|_{L^2}^2+\sigma^m\frac{\mu+\lambda}{(2\mu+\lambda)^2}\|\dot{G}\|_{L^2}^2\notag\\
&\le m\sigma^{m-1}\sigma'\|\sqrt\rho\dot{\bf u}\|_{L^2}^2+C\sigma^m\|\nabla{\bf u}\|_{L^4}^4+C\sigma^m\|\nabla\theta\|_{L^2}^4+C\sigma^m\|\nabla{\bf u}\|_{L^2}^2(\|\sqrt\rho\dot{\bf u}\|_{L^2}^2+\|\nabla\theta\|_{L^2}^2+C_0^{\f13})\notag\\
&\quad+ C\sigma^m\frac{1}{2\mu+\lambda}\left(\frac{R}{\gamma-1}\|\sqrt\rho\dot{\theta}\|_{L^2}^2+\|\theta-1\|_{L^6}\|\nabla{\bf u}\|_{L^3}^2+\|\nabla{\bf u}\|_{L^2}^2+(2\mu+\lambda)\|\nabla{\bf u}\|_{L^4}^4\right)+C\sigma^m\frac{R}{\gamma-1}\|\sqrt\rho\dot{\theta}\|_{L^2}^2\notag\\
&\quad+C\sigma^m\|\nabla{\bf u}\|_{L^2}^2\|\sqrt\rho\dot{\bf u}\|_{L^2}^2+C\sigma^m\|\nabla\theta\|_{L^2}^2\|\nabla{\bf u}\|_{L^2}^2+C\sigma^m\|\nabla{\bf u}\|_{L^2}^2\notag\\
&\le m\sigma^{m-1}\sigma'\|\sqrt\rho\dot{\bf u}\|_{L^2}^2+C\sigma^m\|\nabla{\bf u}\|_{L^4}^4+C\sigma^m(\|\nabla{\bf u}\|_{L^2}^2+\|\nabla\theta\|_{L^2}^2)\|\sqrt\rho\dot{\bf u}\|_{L^2}^2+C_3\sigma^m\frac{R}{\gamma-1}\|\sqrt\rho\dot{\theta}\|_{L^2}^2\notag\\
&\quad+C\sigma^m\|\sqrt\rho\dot{\bf u}\|_{L^2}^2\|\nabla{\bf u}\|_{L^2}+C\sigma^m\|\sqrt\rho\dot{\bf u}\|_{L^2}^3+C\sigma^m\|\nabla\theta\|_{L^2}^4+C(\|\nabla{\bf u}\|_{L^2}^2+\|\nabla\theta\|_{L^2}^2).
\end{align}

On the other hand, multiplying $\eqref{2.2.1}_3$ by $\sigma^m\dot\theta$ and integrating the resultant over $\mathbb{R}^3$, we get that
\begin{align}\label{3.44}
&\frac{R}{\gamma-1}\sigma^m\int\rho|\dot\theta|^2\mathrm{d}{\bf x}+\frac{\kappa}{2}\sigma^m\frac{\mathrm{d}}{\mathrm{d}t}\|\nabla\theta\|_{L^2}^2\notag\\&=-\kappa\sigma^m\int\nabla\theta\cdot\nabla({\bf u}\cdot\nabla\theta)\mathrm{d}{\bf x}-R\sigma^m\int\rho\theta\divv{\bf u}\dot{\theta}\mathrm{d}{\bf x}+\sigma^m\lambda\int(\divv{\bf u})^2\dot{\theta}\mathrm{d}{\bf x}+2\sigma^m\mu\int|\mathfrak{D}({\bf u})|^2\dot{\theta}\mathrm{d}{\bf x}\notag\\
&=\sum\limits_{i=1}^4\mathcal{K}_i.
\end{align}
Combining integration by parts with \eqref{3.18}, \eqref{3.30}, and \eqref{3.42}, we derive that
\begin{align}\label{3.45}
\mathcal{K}_1&=-\sigma^m\kappa\int(\nabla\theta\cdot\nabla){\bf u}\cdot\nabla\theta\mathrm{d}{\bf x}+\sigma^m\frac{\kappa}{2}\int\divv{\bf u}|\nabla\theta|^2\mathrm{d}{\bf x}\notag\\
&\le C\sigma^m\|\nabla\theta\|_{L^3}\|\nabla{\bf u}\|_{L^2}\|\nabla\theta\|_{L^6}\notag\\
&\le C\sigma^m\|\nabla{\bf u}\|_{L^2}\|\nabla\theta\|_{L^2}^{\f12}\|\nabla^2\theta\|_{L^2}^{\f32}\notag\\
&\le C\sigma^m\|\nabla{\bf u}\|_{L^2}\|\nabla\theta\|_{L^2}^{\f12}\Big(\|\sqrt\rho\dot{\bf u}\|_{L^2}+\|\nabla{\bf u}\|_{L^4}^2+\|\nabla\theta\|_{L^2}\|\nabla{\bf u}\|_{L^2}^{\f12}(\|\sqrt\rho\dot{\bf u}\|_{L^2}+\|\nabla\theta\|_{L^2}+C_0^{\f16})^{\f12}+\|\nabla{\bf u}\|_{L^2}\notag\\&\quad+\|\nabla{\bf u}\|_{L^2}^{\f12}(\|\sqrt\rho\dot{\bf u}\|_{L^2}+\|\nabla\theta\|_{L^2}+C_0^{\f16})^{\f32}\Big)^{\f32}\notag\\
&\le \frac{R}{3(\gamma-1)}\sigma^m\|\sqrt\rho\dot{\theta}\|_{L^2}^2+C\sigma^m(\|\sqrt\rho\dot{\bf u}\|_{L^2}^3+\|\nabla\theta\|_{L^2}^{\frac{11}{4}})+C\sigma^m\|\nabla{\bf u}\|_{L^4}^4+C(\|\nabla{\bf u}\|_{L^2}^2+\|\nabla\theta\|_{L^2}^2),
\end{align}
where we adjust the estimate of $\|\nabla^2\theta\|_{L^2}$ as follows to handle the difficulty from the term $\lambda(\divv{\bf u})^2$, so as to obtain a uniform estimate independent of $\lambda$:
\begin{align}\label{3.46}
\|\nabla^2\theta\|_{L^2}&\le C(\|\sqrt\rho\dot{\theta}\|_{L^2}+\|\theta-1\|_{L^6}\|\nabla{\bf u}\|_{L^3}+\|\nabla{\bf u}\|_{L^2}+\lambda\|\divv{\bf u}\|_{L^3}\|\divv{\bf u}\|_{L^6}+\|\nabla{\bf u}\|_{L^4}^2)\notag\\
&\le C(\|\sqrt\rho\dot{\theta}\|_{L^2}+\|\nabla\theta\|_{L^2}\|\nabla{\bf u}\|_{L^2}^{\f12}(\|\sqrt\rho\dot{\bf u}\|_{L^2}+\|\nabla\theta\|_{L^2}+C_0^{\f16})^{\f12}+\|\nabla{\bf u}\|_{L^4}^2)\notag\\&\quad+C\frac{\lambda}{2\mu+\lambda}\|\nabla{\bf u}\|_{L^2}^{\f12}\|\nabla{\bf u}\|_{L^6}^{\f12}(\|G\|_{L^6}+\|\rho\theta-1\|_{L^6})+C\|\nabla{\bf u}\|_{L^2}\notag\\
&\le C(\|\sqrt\rho\dot{\theta}\|_{L^2}+\|\nabla\theta\|_{L^2}\|\nabla{\bf u}\|_{L^2}^{\f12}(\|\sqrt\rho\dot{\bf u}\|_{L^2}+\|\nabla\theta\|_{L^2}+C_0^{\f16})^{\f12}+\|\nabla{\bf u}\|_{L^4}^2)\notag\\&\quad+C\|\nabla{\bf u}\|_{L^2}^{\f12}(\|\sqrt\rho\dot{\bf u}\|_{L^2}+\|\nabla\theta\|_{L^2}+C_0^{\f16})^\f32+C\|\nabla{\bf u}\|_{L^2}.
\end{align}
By \eqref{3.18} and \eqref{3.30}, we obtain that
\begin{align}\label{3.47}
\mathcal{K}_2&\le C\sigma^m\|\theta-1\|_{L^6}\|\sqrt\rho\dot\theta\|_{L^2}\|\nabla{\bf u}\|_{L^3}+C\sigma^m\|\sqrt\rho\dot\theta\|_{L^2}\|\nabla{\bf u}\|_{L^2}\notag\\
&\le \frac{R}{3(\gamma-1)}\sigma^m\|\sqrt\rho\dot{\theta}\|_{L^2}^2+C\sigma^m\|\nabla\theta\|_{L^2}^2\|\nabla{\bf u}\|_{L^2}\big(\|\sqrt\rho\dot{\bf u}\|_{L^2}+\|\nabla\theta\|_{L^2}+C_0^{\f16}\big)+C\|\nabla{\bf u}\|_{L^2}^2\notag\\
&\le \frac{R}{3(\gamma-1)}\sigma^m\|\sqrt\rho\dot{\theta}\|_{L^2}^2+C\sigma^m\|\nabla\theta\|_{L^2}^4+C\sigma^m\|\nabla{\bf u}\|_{L^2}^2\|\sqrt\rho\dot{\bf u}\|_{L^2}^2+C(\|\nabla{\bf u}\|_{L^2}^2+\|\nabla\theta\|_{L^2}^2).
\end{align}

Next, using integration by parts, \eqref{3.19}, and Young's inequality yields that
\begin{align}\label{3.48}
\mathcal{K}_3&=\sigma^m\lambda\int(\divv{\bf u})^2\theta_t\mathrm{d}{\bf x}+\sigma^m\lambda\int(\divv{\bf u})^2({\bf u}\cdot\nabla\theta)\mathrm{d}{\bf x}\notag\\
&=\sigma^m\lambda\frac{\mathrm{d}}{\mathrm{d}{t}}\left(\int(\divv{\bf u})^2\theta\mathrm{d}{\bf x}\right)-2\lambda\sigma^m\int\divv{\bf u}\divv{\bf u}_t\theta\mathrm{d}{\bf x}+\sigma^m\lambda\int(\divv{\bf u})^2({\bf u}\cdot\nabla\theta)\mathrm{d}{\bf x}\notag\\
&=\lambda\frac{\mathrm{d}}{\mathrm{d}t}\left(\sigma^m\int(\divv{\bf u})^2\theta\mathrm{d}{\bf x}\right)-m\sigma^{m-1}\sigma'\lambda\int(\divv{\bf u})^2\theta\mathrm{d}{\bf x}-\sigma^m\frac{2\lambda}{2\mu+\lambda}\int\theta\divv{\bf u}\dot{G}\mathrm{d}{\bf x}\notag\\
&\quad-\sigma^m\frac{2\lambda R}{2\mu+\lambda}\int\theta\rho\dot\theta\divv{\bf u}\mathrm{d}{\bf x}+\sigma^m\frac{2\lambda}{2\mu+\lambda}\int P\theta(\divv{\bf u})^2\mathrm{d}{\bf x}+2\sigma^m\lambda\int\theta\divv{\bf u}({\bf u}\cdot\nabla\divv{\bf u})\mathrm{d}{\bf x}\notag\\
&\quad+\sigma^m\lambda\int(\divv{\bf u})^2({\bf u}\cdot\nabla\theta)\mathrm{d}{\bf x}\notag\\
&=\lambda\frac{\mathrm{d}}{\mathrm{d}t}\left(\sigma^m\int(\divv{\bf u})^2\theta\mathrm{d}{\bf x}\right)-m\sigma^{m-1}\sigma'\lambda\int(\divv{\bf u})^2\theta\mathrm{d}{\bf x}-\sigma^m\frac{2\lambda}{2\mu+\lambda}\int\theta\divv{\bf u}\dot{G}\mathrm{d}{\bf x}\notag\\
&\quad-\sigma^m\frac{2\lambda R}{2\mu+\lambda}\int\theta\rho\dot\theta\divv{\bf u}\mathrm{d}{\bf x}+\sigma^m\frac{2\lambda}{2\mu+\lambda}\int P\theta(\divv{\bf u})^2\mathrm{d}{\bf x}-\sigma^m\lambda\int\theta(\divv{\bf u})^3\mathrm{d}{\bf x}\notag\\
&\le \lambda\frac{\mathrm{d}}{\mathrm{d}t}\left(\sigma^m\int(\divv{\bf u})^2\theta\mathrm{d}{\bf x}\right)+C\sigma^{m-1}\sigma'\lambda\|\theta-1\|_{L^6}\|\divv{\bf u}\|_{L^2}\|\divv{\bf u}\|_{L^3}+C\|\divv{\bf u}\|_{L^2}^2\notag\\&\quad+\sigma^m\frac{2\lambda}{2\mu+\lambda}\|\theta-1\|_{L^6}\|\divv{\bf u}\|_{L^3}\|\dot{G}\|_{L^2}+C\sigma^m\|\dot G\|_{L^2}\|\divv{\bf u}\|_{L^2}+\sigma^m\frac{C\lambda R}{2\mu+\lambda}\|\theta-1\|_{L^6}\|\rho\dot\theta\|_{L^2}\|\nabla{\bf u}\|_{L^3}\notag\\&\quad +C\sigma^m\frac{2\lambda R}{2\mu+\lambda}\|\rho\dot\theta\|_{L^2}\|\nabla{\bf u}\|_{L^2}+C\sigma^m\frac{2\lambda}{2\mu+\lambda}\big(\|\theta-1\|_{L^6}^2\|\nabla{\bf u}\|_{L^3}^2+\|\theta-1\|_{L^6}\|\nabla{\bf u}\|_{L^3}\|\nabla{\bf u}\|_{L^2}\big)\notag\\
&\quad+C\sigma^m\frac{\lambda}{2\mu+\lambda}\int|\theta-1||G+R(\rho\theta-1)||\nabla{\bf u}|^2\mathrm{d}{\bf x}+C\sigma^m\frac{\lambda}{2\mu+\lambda}\int|G+R(\rho\theta-1)||\nabla{\bf u}|^2\mathrm{d}{\bf x}\notag\\
&\le \lambda\frac{\mathrm{d}}{\mathrm{d}t}\left(\sigma^m\int(\divv{\bf u})^2\theta\mathrm{d}{\bf x}\right)+\sigma^{m-1}\sigma'\frac{C\lambda}{(2\mu+\lambda)^{\f54}}\|\nabla\theta\|_{L^2}\left((2\mu+\lambda)\|\divv{\bf u}\|_{L^2}^2\right)^{\f34}\left(\|G\|_{L^6}+\|\rho\theta-1\|_{L^6}\right)^{\f12}\notag\\
&\quad+C\sigma^m\frac{2\lambda}{(2\mu+\lambda)^2}\|\nabla\theta\|_{L^2}(\|G\|_{L^3}+\|\rho\theta-1\|_{L^3})\|\dot{G}\|_{L^2}+C\sigma^m\|\dot G\|_{L^2}\|\nabla{\bf u}\|_{L^2}\notag\\
&\quad+C\sigma^m\frac{\lambda}{2\mu+\lambda}\|\nabla\theta\|_{L^2}\|\rho\dot{\theta}\|_{L^2}\|\nabla{\bf u}\|_{L^2}^{\f12}(\|\sqrt\rho\dot{\bf u}\|_{L^2}+\|\nabla\theta\|_{L^2}+C_0^{\f16})^{\f12}+C\sigma^m\|\sqrt\rho\dot\theta\|_{L^2}\|\nabla{\bf u}\|_{L^2}\notag\\
&\quad+C\sigma^m\frac{\lambda}{2\mu+\lambda}\|\nabla\theta\|_{L^2}^2\|\nabla{\bf u}\|_{L^2}(\|\sqrt\rho\dot{\bf u}\|_{L^2}+\|\nabla\theta\|_{L^2}+C_0^{\f16})\notag\\&\quad+C\sigma^m\frac{\lambda}{2\mu+\lambda}\|\nabla\theta\|_{L^2}\|\nabla{\bf u}\|_{L^2}^\f32(\|\sqrt\rho\dot{\bf u}\|_{L^2}+\|\nabla\theta\|_{L^2}+C_0^{\f16})^\f12\notag\\
&\quad+C\sigma^m\|\nabla\theta\|_{L^2}(\|G\|_{L^6}+\|\rho\theta-1\|_{L^6})\|\nabla{\bf u}\|_{L^2}(\|\sqrt\rho\dot{\bf u}\|_{L^2}+\|\nabla\theta\|_{L^2}+C_0^{\f16})\notag\\
&\quad+C\sigma^m(\|G\|_{L^6}+\|\rho\theta-1\|_{L^6})\|\nabla{\bf u}\|_{L^3}\|\nabla{\bf u}\|_{L^2}
\notag\\
&\le \lambda\frac{\mathrm{d}}{\mathrm{d}t}\left(\sigma^m\int(\divv{\bf u})^2\theta\mathrm{d}{\bf x}\right)+\sigma^{m-1}\sigma'(2\mu+\lambda)\|\divv{\bf u}\|_{L^2}^2\|\sqrt\rho\dot{\bf u}\|_{L^2}^2+\sigma^m\frac{\mu+\lambda}{4(2\mu+\lambda)^2(C_3+1)}\|\dot{G}\|_{L^2}^2\notag\\
&\quad+\sigma^m\frac{R}{3(\gamma-1)}\|\sqrt\rho\dot{\theta}\|_{L^2}^2+C\sigma^m\|\nabla\theta\|_{L^2}^4+C\sigma^m(\|\nabla{\bf u}\|_{L^2}^2+\|\nabla\theta\|_{L^2}^2)\|\sqrt\rho\dot{\bf u}\|_{L^2}^2\notag\\
&\quad+C(\|\nabla{\bf u}\|_{L^2}^2+(2\mu+\lambda)\|\divv{\bf u}\|_{L^2}^2+\|\nabla\theta\|_{L^2}^2),
\end{align}
where we have used
\begin{align*}
\divv{\bf u}_t&=\big((\divv{\bf u})_t+{\bf u}\cdot\nabla\divv{\bf u}\big)-{\bf u}\cdot\nabla\divv{\bf u}\notag\\
&=\frac{1}{2\mu+\lambda}(\dot{G}+P_t+{\bf u}\cdot\nabla P)-{\bf u}\cdot\nabla\divv{\bf u}\notag\\
&=\frac{1}{2\mu+\lambda}(\dot{G}+R\rho\dot{\theta}-P\divv{\bf u})-{\bf u}\cdot\nabla\divv{\bf u}.
\end{align*}
Together with Young's inequality, \eqref{3.18} yields
\begin{align}\label{3.49}
\mathcal{K}_4&=2\mu\frac{\mathrm{d}}{\mathrm{d}t}\left(\sigma^m\int|\mathfrak{D}({\bf u})|^2\theta\mathrm{d}{\bf x}\right)-2m\sigma^{m-1}\sigma'\mu\int\theta|\mathfrak{D}({\bf u})|^2\mathrm{d}{\bf x}\notag\\
&\quad -\sigma^m\mu\int(\nabla{\bf u}+(\nabla{\bf u})^{\top}):(\nabla{\bf u}_t+(\nabla{\bf u}_t)^{\top})\theta\mathrm{d}{\bf x}+2\sigma^m\mu\int|\mathfrak{D}({\bf u})|^2({\bf u}\cdot\nabla\theta)\mathrm{d}{\bf x}\notag\\
&\le 2\mu\frac{\mathrm{d}}{\mathrm{d}t}\left(\sigma^m\int|\mathfrak{D}({\bf u})|^2\theta\mathrm{d}{\bf x}\right)+Cm\sigma^{m-1}\sigma'\|\nabla{\bf u}\|_{L^3}\|\nabla{\bf u}\|_{L^2}\|\theta-1\|_{L^6}+C\sigma\|\nabla\dot{\bf u}\|_{L^2}\|\nabla{\bf u}\|_{L^3}\|\theta-1\|_{L^6}\notag\\
&\quad+C\sigma^m\|\nabla{\bf u}\|_{L^4}^2\|\nabla{\bf u}\|_{L^3}\|\theta-1\|_{L^6}+C\sigma^m\|\nabla{\bf u}\|_{L^6}^2\|{\bf u}\|_{L^6}\|\nabla\theta\|_{L^2}+C\sigma^m\|\nabla\dot{\bf u}\|_{L^2}\|\nabla{\bf u}\|_{L^2}+C\sigma^m\|\nabla{\bf u}\|_{L^3}^3\notag\\
&\le 2\mu\frac{\mathrm{d}}{\mathrm{d}t}\left(\sigma^m\int|\mathfrak{D}({\bf u})|^2\theta\mathrm{d}{\bf x}\right)+\sigma^m\frac{\mu}{4(C_3+1)}\|\nabla\dot{\bf u}\|_{L^2}^2+C(\sigma^{m-1}\sigma'+\sigma^m)\|\nabla{\bf u}\|_{L^2}^2\|\sqrt\rho\dot{\bf u}\|_{L^2}^2\notag\\
&\quad+C\sigma^m\|\nabla\theta\|_{L^2}^4+C\sigma^m\|\nabla{\bf u}\|_{L^2}\|\nabla{\bf u}\|_{L^4}^2+C(\|\nabla{\bf u}\|_{L^2}^2+\|\nabla\theta\|_{L^2}^2)\notag\\
&\le 2\mu\frac{\mathrm{d}}{\mathrm{d}t}\left(\sigma^m\int|\mathfrak{D}({\bf u})|^2\theta\mathrm{d}{\bf x}\right)+\sigma^m\frac{\mu}{4(C_3+1)}\|\nabla\dot{\bf u}\|_{L^2}^2+C(\sigma^{m-1}\sigma'+\sigma^m)\|\nabla{\bf u}\|_{L^2}^2\|\sqrt\rho\dot{\bf u}\|_{L^2}^2\notag\\
&\quad+C\sigma^m\|\nabla\theta\|_{L^2}^4+C\sigma^m\|\nabla{\bf u}\|_{L^4}^4+C(\|\nabla{\bf u}\|_{L^2}^2+\|\nabla\theta\|_{L^2}^2),
\end{align}
where we have used the following fact
\begin{align*}
&\int(\nabla{\bf u}+(\nabla{\bf u})^{\top}):(\nabla{\bf u}_t+(\nabla{\bf u}_t)^{\top})\theta\mathrm{d}{\bf x}\notag\\
&=\int(\nabla{\bf u}+(\nabla{\bf u})^{\top}):(\nabla\dot{\bf u}+(\nabla\dot{\bf u})^{\top})\theta\mathrm{d}{\bf x}-2\int\nabla{\bf u}:\nabla({\bf u}\cdot\nabla{\bf u})\theta\mathrm{d}{\bf x}-2\int(\nabla{\bf u})^{\top}:\nabla({\bf u}\cdot\nabla{\bf u})\theta\mathrm{d}{\bf x}\notag\\
&=\int(\nabla{\bf u}+(\nabla{\bf u})^{\top}):(\nabla\dot{\bf u}+(\nabla\dot{\bf u})^{\top})\theta\mathrm{d}{\bf x}-2\int u_i^ju_i^ku_k^j\theta\mathrm{d}{\bf x}-2\int u_i^ju^ku_{ki}^j\theta\mathrm{d}{\bf x}-2\int u_i^ju_j^ku_k^i\theta\mathrm{d}{\bf x}\notag\\&\quad-2\int u_i^ju^ku_{kj}^i\theta\mathrm{d}{\bf x}\notag\\
&=\int(\nabla{\bf u}+(\nabla{\bf u})^{\top}):(\nabla\dot{\bf u}+(\nabla\dot{\bf u})^{\top})\theta\mathrm{d}{\bf x}-2\int u_i^ju_i^ku_k^j\theta\mathrm{d}{\bf x}+\int u_i^ju_k^ku_i^j\theta\mathrm{d}{\bf x}+\int u_i^ju^ku_i^j\theta_k\mathrm{d}{\bf x}\notag\\&\quad-2\int u_i^ju_j^ku_k^i\theta\mathrm{d}{\bf x}+\int u_i^ju_k^ku_j^i\theta\mathrm{d}{\bf x}+\int u_i^ju^ku_j^i\theta_k\mathrm{d}{\bf x}\notag\\
&\le C\big(\|\nabla{\bf u}\|_{L^3}\|\theta-1\|_{L^6}\|\nabla\dot{\bf u}\|_{L^2}+\|\nabla{\bf u}\|_{L^2}\|\nabla\dot{\bf u}\|_{L^2}\big)+C\big(\|\nabla{\bf u}\|_{L^4}^2\|\nabla{\bf u}\|_{L^3}\|\theta-1\|_{L^6}+\|\nabla{\bf u}\|_{L^3}^3\big)\notag\\&\quad+C\|\nabla{\bf u}\|_{L^6}^2\|{\bf u}\|_{L^6}\|\nabla\theta\|_{L^2}.
\end{align*}
Substituting \eqref{3.45} and \eqref{3.47}--\eqref{3.49} into \eqref{3.43} leads to
\begin{align}\label{3.50}
&\frac{R}{\gamma-1}\sigma^m\int\rho|\dot\theta|^2\mathrm{d}{\bf x}+\kappa\sigma^m\frac{\mathrm{d}}{\mathrm{d}t}\|\nabla\theta\|_{L^2}^2\notag\\
&\le\lambda\frac{\mathrm{d}}{\mathrm{d}t}\left(\sigma^m\int(\divv{\bf u})^2\theta\mathrm{d}{\bf x}\right)+2\mu\frac{\mathrm{d}}{\mathrm{d}t}\left(\sigma^m\int|\mathfrak{D}({\bf u})|^2\theta\mathrm{d}{\bf x}\right)\notag\\&\quad+C\sigma'\sigma^{m-1}(\|\nabla{\bf u}\|_{L^2}^2+(2\mu+\lambda)\|\divv{\bf u}\|_{L^2}^2)\|\sqrt\rho\dot{\bf u}\|_{L^2}^2+\sigma^m\frac{\mu}{2(C_3+1)}\|\nabla\dot{\bf u}\|_{L^2}^2\notag\\
&\quad+\sigma^m\frac{\mu+\lambda}{2(2\mu+\lambda)^2(C_3+1)}\|\dot G\|_{L^2}^2+C\sigma^m\|\nabla{\bf u}\|_{L^4}^4+C\sigma^m(\|\nabla{\bf u}\|_{L^2}^2+\|\nabla\theta\|_{L^2}^2)\|\sqrt\rho\dot{\bf u}\|_{L^2}^2\notag\\
&\quad+C\sigma^m\|\sqrt\rho\dot{\bf u}\|_{L^2}^3+C\sigma^m\|\nabla\theta\|_{L^2}^{\frac{11}{4}}+C\sigma^m\|\nabla\theta\|_{L^2}^4+C(\|\nabla{\bf u}\|_{L^2}^2+(2\mu+\lambda)\|\divv{\bf u}\|_{L^2}^2+\|\nabla\theta\|_{L^2}^2).
\end{align}

Finally, adding \eqref{3.50} multiplied by $(C_3+1)$ to \eqref{3.43}, we obtain that
\begin{align}\label{3.51}
&\frac{\mathrm{d}}{\mathrm{d}t}\left[\sigma^m\left(\|\sqrt\rho\dot{\bf u}\|_{L^2}^2+\kappa\|\nabla\theta\|_{L^2}^2\right)\right]+\sigma^m\frac{R}{\gamma-1}\|\sqrt\rho\dot\theta\|_{L^2}^2+\sigma^m\mu\|\nabla\dot{\bf u}\|_{L^2}^2+\sigma^m\frac{\mu+\lambda}{(2\mu+\lambda)^2}\|\dot G\|_{L^2}^2\notag\\
&\le \lambda\frac{\mathrm{d}}{\mathrm{d}t}\left(\sigma^m\int(\divv{\bf u})^2\theta\mathrm{d}{\bf x}\right)+2\mu\frac{\mathrm{d}}{\mathrm{d}t}\left(\sigma^m\int|\mathfrak{D}({\bf u})|^2\theta\mathrm{d}{\bf x}\right)+m\sigma^{m-1}\sigma'\|\sqrt\rho\dot{\bf u}\|_{L^2}^2\notag\\
&\quad+C\sigma'\sigma^{m-1}(\|\nabla{\bf u}\|_{L^2}^2+(2\mu+\lambda)\|\divv{\bf u}\|_{L^2}^2)\|\sqrt\rho\dot{\bf u}\|_{L^2}^2+C\sigma^m\|\nabla{\bf u}\|_{L^4}^4+C\sigma^m(\|\nabla{\bf u}\|_{L^2}^2\notag\\
&\quad+\|\nabla\theta\|_{L^2}^2)\|\sqrt\rho\dot{\bf u}\|_{L^2}^2+C\sigma^m\|\sqrt\rho\dot{\bf u}\|_{L^2}^3+C\sigma^m\|\nabla\theta\|_{L^2}^{\frac{11}{4}}+C\sigma^m\|\nabla\theta\|_{L^2}^4\notag\\
&\quad +C(\|\nabla{\bf u}\|_{L^2}^2+(2\mu+\lambda)\|\divv{\bf u}\|_{L^2}^2+\|\nabla\theta\|_{L^2}^2).
\end{align}
Taking $m=2$ in \eqref{3.51}, integrating the resultant over $(0,T)$, we derive that, if $C_0\le 1$,
\begin{align*}
&\sup_{0\le t\le T}\big[\sigma^2\left(\|\sqrt\rho\dot{\bf u}\|_{L^2}^2+\kappa\|\nabla\theta\|_{L^2}^2\right)\big]+\int_0^T\sigma^2\left(\frac{R}{\gamma-1}\|\sqrt\rho\dot\theta\|_{L^2}^2+\mu\|\nabla\dot{\bf u}\|_{L^2}^2+\frac{\mu+\lambda}{(2\mu+\lambda)^2}\|\dot G\|_{L^2}^2\right)\mathrm{d}t\notag\\
&\le C\sigma^2\frac{\lambda}{(2\mu+\lambda)^{\f54}}\|\nabla\theta\|_{L^2}\left((2\mu+\lambda)\|\divv{\bf u}\|_{L^2}^2\right)^{\f34}\left(\|G\|_{L^6}+\|\rho\theta-1\|_{L^6}\right)^{\f12}\notag\\
&\quad+C\sigma^2\|\nabla\theta\|_{L^2}\|\nabla{\bf u}\|_{L^2}^{\f32}\big(\|\sqrt\rho\dot{\bf u}\|_{L^2}+\|\nabla\theta\|_{L^2}+C_0^{\f16}\big)^{\f12}+\int_0^T\sigma\|\sqrt\rho\dot{\bf u}\|_{L^2}^2\mathrm{d}t+C\int_0^{T}\sigma^2\|\nabla{\bf u}\|_{L^4}^4\mathrm{d}t+CC_0^{\frac{1}{4}}\notag\\
&\le CC_0^{\frac{5}{24}}+\int_0^T\sigma\|\sqrt\rho\dot{\bf u}\|_{L^2}^2\mathrm{d}t+C\int_0^{T}\sigma^2\|\nabla{\bf u}\|_{L^4}^4\mathrm{d}t,
\end{align*}
as desired.
\end{proof}

\begin{Lemma}\label{lemm2}
Let the condition \eqref{3.5} be satisfied, then there exists a constant $\varepsilon_1$ depending only on $\mu$, $\kappa$, $R$, $\gamma$, $\bar\rho$, $\bar\theta$, and $M$ such that
\begin{align}\label{l3.4}
&\sup_{0\le t\le T}\left[\sigma\left(\mu\|\nabla{\bf u}\|_{L^2}^2+(\mu+\lambda)\|\divv{\bf u}\|_{L^2}^2\right)\right]+\int_0^T\sigma\|\sqrt\rho\dot{\bf u}\|_{L^2}^2\mathrm{d}t\notag\\&\le  CC_0^\f14+\frac{R}{8(\gamma-1)}\int_0^T\sigma^2\|\sqrt\rho\dot\theta\|_{L^2}^2\mathrm{d}t+C\int_0^T\sigma^2\|\nabla{\bf u}\|_{L^4}^4\mathrm{d}t,
\end{align}
provided $C_0\leq\varepsilon_1$.
\end{Lemma}
\begin{proof}
Multiplying $\eqref{2.2.1}_2$ by $\sigma\dot{\bf u}$ and integration by parts, we have that
\begin{align}\label{mmm}
 \sigma \int \rho |\dot{\bf u}|^2 \mathrm{d}{\bf x}
=\int \left(- \sigma \dot{\bf u}\cdot\nabla P+\mu \sigma \Delta {\bf u}\cdot\dot{\bf u}+(\lambda+\mu) \sigma\nabla\divv {\bf u}\cdot\dot{\bf u}
\right)\mathrm{d}{\bf x}\triangleq \sum_{i=1}^3 \mathcal{M}_i.
\end{align}
By \eqref{3.37} and integration by parts, we obtain that
\begin{align}\label{mm1}
\mathcal{M}_1
&=
\int  \sigma\big(R(\rho\theta-1)\divv {\bf u}\big)_t\mathrm{d}{\bf x}
+\int  \sigma\left(-P_t\divv{\bf u}+P{\bf u}\cdot\nabla\divv {\bf u}\right)\mathrm{d}{\bf x}
+\int  \sigma Pu_i^ju_j^i\mathrm{d}{\bf x}
\notag\\
&=
R\left( \sigma\int (\rho\theta-1)\divv {\bf u}\mathrm{d}{\bf x}\right)_t
-R\sigma'\int (\rho\theta-1)\divv{\bf u}\mathrm{d}{\bf x}
-R \sigma\int\rho\dot{\theta}\divv{\bf u}\mathrm{d}{\bf x}
\notag\\
&\quad+ \sigma\int \divv(P{\bf u}\divv {\bf u})\mathrm{d}{\bf x}
+ \sigma\int P u_i^ju_j^i\mathrm{d}{\bf x}
\notag\\
&\le R\left( \sigma\int (\rho\theta-1)\divv{\bf u}\mathrm{d}{\bf x}\right)_t
+C\sigma'\|\nabla {\bf u}\|_{L^2}\|\rho\theta-1\|_{L^2}
+C\sigma\|\nabla {\bf u}\|_{L^2}
\|\sqrt\rho\dot{\theta}\|_{L^2}
+C \sigma\int \theta|\nabla {\bf u}|^2\mathrm{d}{\bf x}
\notag\\
&\le
R\left( \sigma\int (\rho\theta-1)\divv {\bf u}\mathrm{d}{\bf x}\right)_t
+CC_0^{\f14}\sigma'+\frac{R}{16(\gamma-1)} \sigma^2\|\sqrt\rho\dot{\theta}\|_{L^2}^2
+\f14 \sigma\|\sqrt\rho\dot{\bf u}\|_{L^2}^2
\notag\\&\quad+C\left(\|\nabla {\bf u}\|_{L^2}^2
+\|\nabla\theta\|_{L^2}^2
\right),
\end{align}
where we have used
\begin{align*}
C\int \theta|\nabla {\bf u}|^2\mathrm{d}{\bf x}
&\le
C\int |\theta-1||\nabla {\bf u}|^2\mathrm{d}{\bf x}
+C\int |\nabla {\bf u}|^2\mathrm{d}{\bf x}
\notag\\
&\le
C\|\theta-1\|_{L^6}
\|\nabla {\bf u}\|_{L^2}^{\f32}
\|\nabla {\bf u}\|_{L^6}^{\f12}
+C\|\nabla {\bf u}\|_{L^2}^2
\notag\\
&\le
C\|\nabla\theta\|_{L^2}
\|\nabla {\bf u}\|_{L^2}^{\f32}
\left(
\|\rho\dot{\bf u}\|_{L^2}
+\|\nabla\theta\|_{L^2}
+C_0^\f16
\right)^{\f12}
+C\|\nabla {\bf u}\|_{L^2}^2
\notag\\
&\le
\f14\|\sqrt\rho\dot{\bf u}\|_{L^2}^2
+C\|\nabla\theta\|_{L^2}^2
+C\|\nabla {\bf u}\|_{L^2}^2.
\end{align*}
Integration by parts gives
\begin{align}\label{mm2}
\mathcal{M}_2
&=
\mu \sigma\int \Delta {\bf u}\cdot\dot{\bf u}\mathrm{d}{\bf x}
\notag\\
&=
-\frac{\mu}{2}\frac{\mathrm{d}}{\mathrm{d}t}\left( \sigma\|\nabla {\bf u}\|_{L^2}^2\right)
+\frac{\mu }{2}\sigma'\|\nabla {\bf u}\|_{L^2}^2
-\mu \sigma
\int  u_i^j
\left(u^{k}u_k^j\right)_i\mathrm{d}{\bf x}
\notag\\
&=
-\frac{\mu}{2}\frac{\mathrm{d}}{\mathrm{d}t}
\left( \sigma\|\nabla {\bf u}\|_{L^2}^2\right)
+\frac{\mu }{2}\sigma'\|\nabla {\bf u}\|_{L^2}^2
-\mu \sigma
\int  u_i^j u_i^k u_k^j\mathrm{d}{\bf x}
+\frac{\mu}{2} \sigma
\int |\nabla {\bf u}|^2\divv{\bf u}\mathrm{d}{\bf x}
\notag\\
&\le
-\frac{\mu}{2}\frac{\mathrm{d}}{\mathrm{d}t}
\left( \sigma\|\nabla {\bf u}\|_{L^2}^2\right)
+C\|\nabla {\bf u}\|_{L^2}^2
+C \sigma^2\|\nabla {\bf u}\|_{L^4}^4.
\end{align}
It follows from integration by parts, H{\"o}lder's inequality, Sobolev's inequality, \eqref{1.7}, \eqref{3.5}, and \eqref{3.18} that
\begin{align}\label{mm3}
\mathcal{M}_3&=(\mu+\lambda) \sigma\int\nabla\divv{\bf u}\cdot\dot {\bf u}\mathrm{d}{\bf x} \notag \\
& =(\mu+\lambda) \sigma\int\nabla\divv{\bf u}\cdot({\bf u}_t+{\bf u}\cdot\nabla{\bf u})\mathrm{d}{\bf x} \notag \\
&=-\frac{\mu+\lambda}{2}\frac{\mathrm{d}}{\mathrm{d}t}
\int \sigma(\divv {\bf u})^2\mathrm{d}{\bf x}+\frac{\mu+\lambda}{2}\sigma'\norm{\divv{\bf u}}_{L^2}^2 -(\mu+\lambda) \sigma\int u^i_ju^j_i\divv{\bf u}\mathrm{d}{\bf x}\notag\\&\quad+\frac{\mu+\lambda}{2} \sigma\int(\divv{\bf u})^3\mathrm{d}{\bf x}
\nonumber
\\ & \le -\frac{\mu+\lambda}{2}\frac{\mathrm{d}}{\mathrm{d}t}
\int \sigma(\divv {\bf u})^2\mathrm{d}{\bf x}+\frac{\mu+\lambda}{2}\sigma'\norm{\divv{\bf u}}_{L^2}^2 +2\frac{\mu+\lambda}{2\mu+\lambda} \sigma\int\Big|G+R(\rho\theta-1)\Big||\nabla {\bf u}|^2\mathrm{d}{\bf x}\nonumber\\
&\le -\frac{\mu+\lambda}{2}\frac{\mathrm{d}}{\mathrm{d}t}
\int \sigma(\divv {\bf u})^2\mathrm{d}{\bf x}+\frac{(\mu+\lambda)}{2}\sigma'\norm{\divv{\bf u}}_{L^2}^2+C \sigma\|G\|_{L^6}\|\nabla{\bf u}\|_{L^2}\|\nabla{\bf u}\|_{L^3}\notag\\
&\quad+C\sigma'\sigma\sup\limits_{0\le t\le \sigma(T)}\|\rho\theta-1\|_{L^6}\|\nabla{\bf u}\|_{L^3}\|\nabla{\bf u}\|_{L^2}+C \sigma\sup\limits_{\sigma(T)\le t\le T}\|\rho\theta-1\|_{L^\infty}\|\nabla{\bf u}\|_{L^2}^2\notag\\
&\le -\frac{\mu+\lambda}{2}\frac{\mathrm{d}}{\mathrm{d}t}\int \sigma(\divv {\bf u})^2\mathrm{d}{\bf x}+\frac{(\mu+\lambda)m}{2}\sigma'\norm{\divv{\bf u}}_{L^2}^2+\frac{ \sigma}{4}\|\sqrt\rho\dot{\bf u}\|_{L^2}^2+C(\|\nabla{\bf u}\|_{L^2}^2+\|\nabla{\bf \theta}\|_{L^2}^2)\notag\\&\quad+C\sigma'\sigma(\|\nabla\theta\|_{L^2}+C_0^\f16)\|\nabla{\bf u}\|_{L^4}^\f23\|\nabla{\bf u}\|_{L^2}^\f43+C\sup\limits_{\sigma(T)\le t\le T}(\|\theta-1\|_{L^\infty}+\|\rho-1\|_{L^\infty})\|\nabla{\bf u}\|_{L^2}^2\notag\\
&\le -\frac{\mu+\lambda}{2}\frac{\mathrm{d}}{\mathrm{d}t}\int \sigma(\divv {\bf u})^2\mathrm{d}{\bf x}+\frac{(\mu+\lambda)}{2}\sigma'\norm{\divv{\bf u}}_{L^2}^2+\frac{ \sigma}{4}\|\sqrt\rho\dot{\bf u}\|_{L^2}^2+C(\|\nabla{\bf u}\|_{L^2}^2+\|\nabla{\bf \theta}\|_{L^2}^2)\notag\\&\quad+C\sigma'C_0+\sigma^{2}\|\nabla{\bf u}\|_{L^4}^4,
\end{align}
where we have used
\begin{align*}
&\sup\limits_{\sigma(T)\le t\le T}\|\theta-1\|_{L^\infty}\notag\\&\le \sup\limits_{\sigma(T)\le t\le T}\Big(\sigma^2\|\nabla\theta\|_{L^2}+\sigma^2\|\nabla^2\theta\|_{L^2}\big)\notag\\
&\le C\sup\limits_{\sigma(T)\le t\le T}\Big(\sigma^2\|\nabla\theta\|_{L^2}+\sigma^2\|\sqrt\rho\dot\theta\|_{L^2}+\sigma^2\|\nabla\theta\|_{L^2}\|\nabla{\bf u}\|_{L^2}^{\f12}\Big(\|\sqrt\rho\dot{\bf u}\|_{L^2}+\|\nabla\theta\|_{L^2}+C_0^{\f16}\Big)^{\f12}\notag\\&\quad+\sigma^2\|\nabla{\bf u}\|_{L^2}^\f12\|\nabla{\bf u}\|_{L^6}^\f32+\sigma^2\|\nabla{\bf u}\|_{L^2}^{\f12}\Big(\|\sqrt\rho\dot{\bf u}\|_{L^2}+\|\nabla\theta\|_{L^2}+C_0^{\f16}\Big)^\f32+C\|\nabla{\bf u}\|_{L^2}\Big)\notag\\
&\le C,
\end{align*}
due to \eqref{3.5} and \eqref{3.46}.

Consequently, substituting \eqref{mm1}--\eqref{mm3} into \eqref{mmm} gives
\begin{align}\label{mmmm}
&\f12\frac{\mathrm{d}}{\mathrm{d}t}\left(\sigma(\mu\|\nabla{\bf u}\|_{L^2}^2+(\mu+\lambda)\|\divv{\bf u}\|_{L^2}^2)\right)+\sigma\|\sqrt\rho\dot{\bf u}\|_{L^2}^2\notag\\
&\le C\sigma'(\mu\|\nabla{\bf u}\|_{L^2}^2+(\mu+\lambda)\|\divv{\bf u}\|_{L^2}^2)+\frac{\mathrm{d}}{\mathrm{d}t}\left(R\sigma\int(\rho\theta-1)\divv{\bf u}\mathrm{d}{\bf x}\right)\notag\\
&\quad+\f12\sigma\|\sqrt\rho\dot{\bf u}\|_{L^2}^2+C(\|\nabla{\bf u}\|_{L^2}^2+\|\nabla\theta\|_{L^2}^2)+C\sigma'C_0^\f14+\frac{R}{16(\gamma-1)}\sigma^2\|\sqrt\rho\dot\theta\|_{L^2}^2+C\sigma^2\|\nabla{\bf u}\|_{L^4}^4.
\end{align}
Integrating \eqref{mmmm} over $(0,T)$, we obtain that
\begin{align*}
&\sup_{0\le t\le T}\left[\sigma\left(\mu\|\nabla{\bf u}\|_{L^2}^2+(\mu+\lambda)\|\divv{\bf u}\|_{L^2}^2\right)\right]+\int_0^T\|\sqrt\rho\dot{\bf u}\|_{L^2}^2\mathrm{d}t
\notag\\&\le CC_0^\f14+\frac{R}{8(\gamma-1)}\int_0^T\sigma^2\|\sqrt\rho\dot\theta\|_{L^2}^2\mathrm{d}t+C\int_0^T\sigma^2\|\nabla{\bf u}\|_{L^4}^4\mathrm{d}t,
\end{align*}
as desired.
\end{proof}

Next, we close the {\it a priori} estimate for $\mathcal{A}_2(T)$ as follows.
\begin{Lemma}\label{lemma3333}
Let the condition \eqref{3.5} be satisfied, then there exists a positive constant $\varepsilon_2$ depending only on $\mu, \kappa, \gamma, R, \bar\rho, \bar\theta$, and $M$ such that
\begin{equation}\label{3.599}
A_3(\sigma(T))\le 2K,
\end{equation}
provided $C_0\leq\varepsilon_2$.
\end{Lemma}
\begin{proof}
Multiplying $\eqref{2.2.1}_2$ by $ {\bf u}_t$ and integration by parts, we have that

\begin{align}\label{l3.45}
&\frac{1}{2}\frac{\mathrm{d}}{\mathrm{d}t}\left( \big(\mu\|\nabla{\bf u}\|_{L^2}^2+(\mu+\lambda)\|\divv{\bf u}\|_{L^2}^2\big)\right)+ \|\sqrt\rho\dot{\bf u}\|_{L^2}^2\notag\\
&=- \int\nabla P\cdot{\bf u}_t\mathrm{d}{\bf x}+ \int\rho\dot{\bf u}\cdot({\bf u}\cdot\nabla{\bf u})\mathrm{d}{\bf x}\notag\\
&=\frac{\mathrm{d}}{\mathrm{d}t}\left(R \int(\rho\theta-1)\divv{\bf u}\mathrm{d}{\bf x}\right)- \int P_t\divv{\bf u}\mathrm{d}{\bf x}+ \int\rho\dot{\bf u}\cdot({\bf u}\cdot\nabla{\bf u})\mathrm{d}{\bf x}.
\end{align}
In view of
\begin{align}\label{divv}
\divv{\bf u}=\frac{G+R(\rho\theta-1)}{2\mu+\lambda},\ \ \frac{1}{2\mu+\lambda}<\frac{1}{\mu},
\end{align}
and
\begin{align*}
P_t=-\divv(P{\bf u})-(\gamma-1)P\divv{\bf u}+(\gamma-1)\kappa\Delta\theta+(\gamma-1)\big(\lambda(\divv{\bf u})^2+2\mu|\mathfrak{D}({\bf u})|^2\big),
\end{align*}
we derive that
\begin{align}\label{l3.46}
& \int P_t\divv{\bf u}\mathrm{d}{\bf x}\notag\\
&=\frac{ }{2\mu+\lambda}\int P_tG \mathrm{d}{\bf x}+\frac{R }{2\mu+\lambda}\int P_t(\rho\theta-1)\mathrm{d}{\bf x}\notag\\
&\le \frac{C}{2\mu+\lambda} \int P|{\bf u}||\nabla G|\mathrm{d}{\bf x}+\frac{C}{2\mu+\lambda} \int P|\nabla{\bf u}||G|\mathrm{d}{\bf x}+\frac{C}{2\mu+\lambda} \int|\nabla\theta||\nabla G|\mathrm{d}{\bf x}\notag\\
&\quad+C\frac{\lambda}{2\mu+\lambda} \int(\divv{\bf u})^2|G|\mathrm{d}{\bf x}+C\frac{2\mu}{2\mu+\lambda} \int|\nabla{\bf u}|^2|G|\mathrm{d}{\bf x}+\frac{R^2}{2(2\mu+\lambda)} \frac{\mathrm{d}}{\mathrm{d}t}\int(\rho\theta-1)^2\mathrm{d}{\bf x}\notag\\
&\le \frac{R^2}{2(2\mu+\lambda)} \frac{\mathrm{d}}{\mathrm{d}t}\int(\rho\theta-1)^2\mathrm{d}{\bf x}+\frac{C}{2\mu+\lambda} \int P(|G||\nabla{\bf u}|+|{\bf u}||\nabla G|)\mathrm{d}{\bf x}\notag\\
& \quad+\frac{C}{2\mu+\lambda} \int(|\nabla\theta||\nabla G|+|\nabla{\bf u}|^2|G|)\mathrm{d}{\bf x}\notag\\
&\le \frac{R^2}{2(2\mu+\lambda)} \frac{\mathrm{d}}{\mathrm{d}t}\int(\rho\theta-1)^2\mathrm{d}{\bf x}+\frac{CR}{2\mu+\lambda} \int \rho(\theta-1)(|G||\nabla{\bf u}|+|{\bf u}||\nabla G|)\mathrm{d}{\bf x}\notag\\
& \quad+\frac{CR}{2\mu+\lambda} \int \rho(|G||\nabla{\bf u}|+|{\bf u}||\nabla G|)\mathrm{d}{\bf x}+\frac{C}{2\mu+\lambda} \int(|\nabla\theta||\nabla G|+|\nabla{\bf u}|^2|G|)\mathrm{d}{\bf x}\notag\\
&\le\frac{R^2}{2(2\mu+\lambda)} \frac{\mathrm{d}}{\mathrm{d}t}\int(\rho\theta-1)^2\mathrm{d}{\bf x}+\frac{C}{2\mu+\lambda} \big(\|\theta-1\|_{L^6}\|\nabla{\bf u}\|_{L^2}\|G\|_{L^3}+\|{\bf u}\|_{L^6}\|\rho(\theta-1)\|_{L^3}\|\nabla G\|_{L^2}\big)\notag\\
&\quad+C (\|\sqrt\rho{\bf u}\|_{L^2}\|\nabla{\bf u}\|_{L^2}+\big(\|\nabla{\bf u}\|_{L^2}+\|\rho\theta-1\|_{L^2})\|\nabla{\bf u}\|_{L^2}\big)+C \|\nabla\theta\|_{L^2}\|\nabla G\|_{L^2}\notag\\&\quad+C \|G\|_{L^6}\|\nabla{\bf u}\|_{L^3}\|\nabla{\bf u}\|_{L^2}\notag\\
&\le \frac{R^2}{2(2\mu+\lambda)} \frac{\mathrm{d}}{\mathrm{d}t}\int(\rho\theta-1)^2\mathrm{d}{\bf x}+\f18 \|\sqrt\rho\dot{\bf u}\|_{L^2}^2+C(\|\nabla{\bf u}\|_{L^2}^2+\|\nabla\theta\|_{L^2}^2)\notag\\
&\quad+C \|\nabla{\bf u}\|_{L^2}^3\big(\|\sqrt\rho\dot{\bf u}\|_{L^2}+\|\nabla\theta\|_{L^2}+C_0^{\f16}\big)+CC_0\notag\\
&\le \frac{R^2}{2(2\mu+\lambda)}\frac{\mathrm{d}}{\mathrm{d}t} \int(\rho\theta-1)^2\mathrm{d}{\bf x}+\f14 \|\sqrt\rho\dot{\bf u}\|_{L^2}^2+C(\|\nabla{\bf u}\|_{L^2}^2+\|\nabla\theta\|_{L^2}^2)+CC_0,
\end{align}
where we have used
\begin{align*}
 \|{\bf u}\|_{L^6}\|\rho(\theta-1)\|_{L^3}\|\nabla G\|_{L^2}
&\le C \|\rho(\theta-1)\|_{L^2}^\f12\|\nabla{\theta}\|_{L^2}^\f12\|\nabla{\bf u}\|_{L^2}\|\nabla G\|_{L^2}\notag\\
&\le \frac{1}{16}\|\sqrt\rho\dot{\bf u}\|_{L^2}^2+C(\|\nabla{\bf u}\|_{L^2}^2+\|\nabla\theta\|_{L^2}^2).
\end{align*}
On the other hand, we have that
\begin{align}\label{l3.47}
 \int\rho\dot{\bf u}\cdot({\bf u}\cdot\nabla{\bf u})\mathrm{d}{\bf x}&\le C \|\sqrt\rho\dot{\bf u}\|_{L^2}\|{\bf u}\|_{L^6}\|\nabla{\bf u}\|_{L^3}\notag\\
&\le \f18 \|\sqrt\rho\dot{\bf u}\|_{L^2}^2+C \|\nabla{\bf u}\|_{L^2}^3\Big(\|\sqrt\rho\dot{\bf u}\|_{L^2}+ \|\nabla\theta\|_{L^2}+C_0^{\f16}\Big)\notag\\
&\le \f14 \|\sqrt\rho\dot{\bf u}\|_{L^2}^2+C(\|\nabla{\bf u}\|_{L^2}^2+\|\nabla\theta\|_{L^2}^2).
\end{align}
Substituting \eqref{l3.46} and \eqref{l3.47} into \eqref{l3.45} gives
\begin{align}\label{l3.50}
&\f12\frac{\mathrm{d}}{\mathrm{d}t}\left( (\mu\|\nabla{\bf u}\|_{L^2}^2+(\mu+\lambda)\|\divv{\bf u}\|_{L^2}^2)\right)+ \|\sqrt\rho\dot{\bf u}\|_{L^2}^2\notag\\
&\le R\frac{\mathrm{d}}{\mathrm{d}t}\int(\rho\theta-1)\divv{\bf u}\mathrm{d}{\bf x}
-\frac{R^2}{2(2\mu+\lambda)}\frac{\mathrm{d}}{\mathrm{d}t} \int(\rho\theta-1)^2\mathrm{d}{\bf x}+\f12 \|\sqrt\rho\dot{\bf u}\|_{L^2}^2\notag\\
&\quad+C(\|\nabla{\bf u}\|_{L^2}^2+\|\nabla\theta\|_{L^2}^2)+CC_0.
\end{align}
Integrating \eqref{l3.50} over $(0,\sigma(T))$, we deduce that
\begin{align*}
&\sup_{0\le t\le \sigma(T)}\left(\mu\|\nabla{\bf u}\|_{L^2}^2+(2\mu+\lambda)\|\divv{\bf u}\|_{L^2}^2\right)+\int_0^{\sigma(T)}\|\sqrt\rho\dot{\bf u}\|_{L^2}^2\mathrm{d}t\notag\\
&\le CM+CC_0^\f14+CC_0^\f12\sup_{0\le t\le \sigma(T)}\|\nabla{\bf u}\|_{L^2}
\le K+C_2C_0^\f12\sup_{0\le t\le \sigma(T)}\|\nabla{\bf u}\|_{L^2},
\end{align*}
where $K$ is defined by
\begin{align*}
K\triangleq CM+CC_0^\f14.
\end{align*}
We thus finish the proof of \eqref{3.599} by choosing
\begin{align*}
C_0\le\varepsilon_2\triangleq \min\left\{\varepsilon_1, \frac{K}{3C_2^2}\right\}.\tag*{\qedhere}
\end{align*}
\end{proof}

Next, we close the {\it a priori} estimate for $A_2(T)$ as follows.
\begin{Lemma}\label{lemma3.7}
Let the condition \eqref{3.5} be satisfied, then there exists a positive constant $\varepsilon_3$ depending only on $\mu, \kappa, \gamma, R, \bar\rho, \bar\theta$, and $M$ such that
\begin{equation}\label{3.59}
A_2(T)\le C_0^{\f16},
\end{equation}
provided $C_0\leq\varepsilon_3$.
\end{Lemma}
\begin{proof}
Applying \eqref{2.1}, \eqref{2.2}, \eqref{2.3}, \eqref{div-curl}, \eqref{3.5}, and \eqref{3.19}, one has that
\begin{align}\label{3.60}
\|\nabla{\bf u}\|_{L^4}^4&\le C\|\divv{\bf u}\|_{L^4}^4+C\|{\bf w}\|_{L^4}^4\notag\\
&\le \frac{C}{(2\mu+\lambda)^4}\left(\|G\|_{L^4}^4+\|\rho\theta-1\|_{L^4}^4\right)+C\|\nabla{\bf u}\|_{L^2}\|{\bf w}\|_{L^6}^3\notag\\
&\le  \frac{C}{(2\mu+\lambda)^4}\left(\|G\|_{L^2}\|\sqrt\rho\dot{\bf u}\|_{L^2}^3+\|\rho(\theta-1)\|_{L^4}^4+\|\rho-1\|_{L^4}^4\right)+C\|\nabla{\bf u}\|_{L^2}\|\sqrt\rho\dot{\bf u}\|_{L^2}^3\notag\\
&\le \frac{C}{(2\mu+\lambda)^4}\left((2\mu+\lambda)\|\divv{\bf u}\|_{L^2}+\|\rho\theta-1\|_{L^2}\right)\|\sqrt\rho\dot{\bf u}\|_{L^2}^3+C\|\rho(\theta-1)\|_{L^2}\|\nabla\theta\|_{L^2}^3\notag\\
&\quad+\frac{C}{2\mu+\lambda}\|\rho-1\|_{L^4}^4+C\|\nabla{\bf u}\|_{L^2}\|\sqrt\rho\dot{\bf u}\|_{L^2}^3\notag\\
&\le C\|\sqrt\rho\dot{\bf u}\|_{L^2}^3+C\|\nabla\theta\|_{L^2}^3+\frac{C}{2\mu+\lambda}\|\rho-1\|_{L^4}^4.
\end{align}

From $\eqref{2.2.1}_1$ and \eqref{divv}, we derive the following equation
\begin{align}\label{3.61}
(\rho-1)_t+\frac{R(\rho-1)}{2\mu+\lambda}=-\frac{G}{2\mu+\lambda}-\frac{R\rho(\theta-1)}{2\mu+\lambda}-{\bf u}\cdot\nabla(\rho-1)-(\rho-1)\divv{\bf u},
\end{align}
which, multiplied by $4\sigma^m(\rho-1)^3$ $(m\ge 1)$ and integrating the resultant over $\mathbb{R}^3$, yields
\begin{align}\label{3.62}
&\frac{\mathrm{d}}{\mathrm{d}t}\left(\sigma^m\|\rho-1\|_{L^4}^4\right)-\sigma'\sigma^{m-1}\|\rho-1\|_{L^4}^4+\sigma^m\frac{4R}{2\mu+\lambda}\|\rho-1\|_{L^4}^4\notag\\&=-3\sigma^m\int\divv{\bf u}(\rho-1)^4\mathrm{d}{\bf x}-\sigma^m\frac{4}{2\mu+\lambda}\int(\rho-1)^3G\mathrm{d}{\bf x}-\sigma^m\frac{4R}{2\mu+\lambda}\int(\rho-1)^3\rho(\theta-1)\mathrm{d}{\bf x}\notag\\
&\le C\sigma^m\|\divv{\bf u}\|_{L^2}\|\rho-1\|_{L^4}^2+\sigma^m\frac{C}{2\mu+\lambda}\|\rho-1\|_{L^4}^3\|G\|_{L^4}\mathrm{d}{\bf x}+\sigma^m\frac{C}{2\mu+\lambda}\|\rho-1\|_{L^4}^3\|\rho(\theta-1)\|_{L^4}\notag\\
&\le\sigma^m\frac{2R}{2\mu+\lambda}\|\rho-1\|_{L^4}^4+C\sigma^m(2\mu+\lambda)\|\divv{\bf u}\|_{L^2}^2+\sigma^m\frac{C}{2\mu+\lambda}\|\rho-1\|_{L^4}^3\|\rho(\theta-1)\|_{L^2}^{\f14}\|\nabla\theta\|_{L^2}^{\f34}\notag\\
&\quad+\sigma^m\frac{C}{2\mu+\lambda}\|\rho-1\|_{L^4}^3\left((2\mu+\lambda)\|\divv{\bf u}\|_{L^2}+\|\rho\theta-1\|_{L^2}\right)^{\f14}\|\sqrt\rho\dot{\bf u}\|_{L^2}^{\f34}\notag\\
&\le \sigma^m\frac{2R}{2\mu+\lambda}\|\rho-1\|_{L^4}^4+C\sigma^m(2\mu+\lambda)\|\divv{\bf u}\|_{L^2}^2+C\sigma^m\|\sqrt\rho\dot{\bf u}\|_{L^2}^3+C\sigma^m\|\nabla\theta\|_{L^2}^3.
\end{align}
Taking $m=2$ in \eqref{3.62} and integrating it over $(0, T)$, using \eqref{3.5} and \eqref{3.7}, we obtain
\begin{align}\label{3.63}
&\sup_{0\le t\le T}\left[\sigma^2\left(\|\rho-1\|_{L^4}^4\right)\right]+\frac{2R}{2\mu+\lambda}\int_0^T\sigma^2\|\rho-1\|_{L^4}^4\mathrm{d}t\notag\\&\le \int_0^{\sigma(T)}\sigma'\sigma\|\rho-1\|_{L^4}^4\mathrm{d}t+CC_0^{\f14}+CC_0^{\frac{1}{12}}\int_0^T\sigma\|\sqrt\rho\dot{\bf u}\|_{L^2}^2\mathrm{d}t\le CC_0^{\f14}.
\end{align}
By \eqref{3.5}, \eqref{3.60}, and \eqref{3.63}, we get that
\begin{align}\label{3.64}
\int_0^T\sigma^2\|\nabla{\bf u}\|_{L^4}^4\mathrm{d}t\le CC_0^{\f14}+\frac{C}{2\mu+\lambda}\int_0^T\sigma^2\|\rho-1\|_{L^4}^4\mathrm{d}t\le CC_0^{\f14}.
\end{align}

Finally, adding \eqref{l3.4} multiplied by $2$ to \eqref{3.34} and using \eqref{3.64}, we find that
\begin{align*}
A_2(T)\le CC_{0}^{\frac{5}{24}}+CC_0^{\f14}+C\int_0^T\sigma^2\|\nabla{\bf u}\|_{L^4}^4\mathrm{d}t\le C_3C_0^{\frac{5}{24}}\le C_0^{\f16},
\end{align*}
provided that
\begin{align*}
C_0\leq\varepsilon_3\triangleq\min\left\{\varepsilon_2,
\left(\frac{1}{C_3}\right)^{24}\right\}.\tag*{\qedhere}
\end{align*}
\end{proof}

Inspired by \cite{HL}, we derive the upper pointwise bound of the density, which is independent of time, initial smoothness, and $\lambda$.
\begin{Lemma}\label{lemma3.9}
Let the condition \eqref{3.5} be satisfied, then there exists a positive constant $\varepsilon_0$ depending only on $\mu,\tilde\rho,R,\gamma,\bar\rho,\bar\theta$, and $M$ such that
\begin{equation}\label{3.101}
\sup\limits_{0\le t\le T}\|\rho(\cdot, t)\|_{L^\infty}\le \frac{7\bar\rho}{4},
\end{equation}
provided $C_0$ $\le\varepsilon_{0}$.
\end{Lemma}
\begin{proof}
We first set $m=1$ in \eqref{3.62}, integrate it over $(0, \sigma(T))$, and then apply \eqref{3.6}, we deduce that
\begin{align*}
\int_0^{\sigma(T)}\sigma\|\rho-1\|_{L^4}^4\mathrm{d}t\le C(\bar\rho, M),
\end{align*}
which implies that
\begin{align}\label{44}
\int_0^{\sigma(T)}\sigma\|\nabla{\bf u}\|_{L^4}^4\mathrm{d}t&\le C\int_0^{\sigma(T)}\sigma\|\sqrt\rho\dot{\bf u}\|_{L^2}^3\mathrm{d}t+C\int_0^{\sigma(T)}\sigma\|\nabla\theta\|_{L^2}^3\mathrm{d}t+\frac{C}{2\mu+\lambda}\int_0^{\sigma(T)}\sigma\|\rho-1\|_{L^4}^4\mathrm{d}t\notag\\
&\le C(\bar\rho, M).
\end{align}
We then set $m=1$ in \eqref{3.51}. Integrating over $(0, \sigma(T))$ and using \eqref{44} and \eqref{3.5}, we get
\begin{align}\label{2121}
&\sup_{0\le t\le \sigma(T)}\big[\sigma\left(\|\sqrt\rho\dot{\bf u}\|_{L^2}^2+\kappa\|\nabla\theta\|_{L^2}^2\right)\big]+\int_0^{\sigma(T)}\sigma\left(\frac{R}{\gamma-1}\|\sqrt\rho\dot\theta\|_{L^2}^2+\mu\|\nabla\dot{\bf u}\|_{L^2}^2+\frac{\mu+\lambda}{(2\mu+\lambda)^2}\|\dot G\|_{L^2}^2\right)\mathrm{d}t\notag\\
&\le CC_0^{\frac{5}{24}}+\int_0^{\sigma(T)}\|\sqrt\rho\dot{\bf u}\|_{L^2}^2\mathrm{d}t+C\int_0^{\sigma(T)}\sigma\|\nabla{\bf u}\|_{L^4}^4\mathrm{d}t\le C(\bar\rho, M).
\end{align}
 By virtue of \eqref{3.42}, \eqref{3.6}, \eqref{44}, and \eqref{2121}, we arrive at
\begin{align}\label{434}
\int_0^{\sigma(T)}\sigma\|\nabla^2\theta\|_{L^2}^2\mathrm{d}t\le C(\bar\rho, M).
\end{align}
On the one hand, one deduces from \eqref{2.1}, \eqref{3.6}, \eqref{434}, and H\"older's inequality that
\begin{align}\label{rho1}
\frac{1}{2\mu+\lambda}\int_0^{\sigma(T)}\|\theta-1\|_{L^\infty}\mathrm{d}t&\le \frac{C}{2\mu+\lambda}\int_0^{\sigma(T)}\|\nabla\theta\|_{L^2}^\f12\left(t\|\nabla^2\theta\|_{L^2}^2\right)^\f14 t^{-\f14}\mathrm{d}t\notag\\
&\le \frac{C}{2\mu+\lambda}\left(\int_0^{\sigma(T)}\|\nabla\theta\|_{L^2}^2\mathrm{d}t\right)^\f14\left(\int_0^{\sigma(T)}t\|\nabla^2\theta\|_{L^2}^2\mathrm{d}t\right)^\f14\left(\int_0^{\sigma(T)}t^{-\f12}\mathrm{d}t\right)^\f12\notag\\
&\le CC_0^{\frac{5}{48}}
\end{align}
and
\begin{align}\label{rho2}
\frac{1}{2\mu+\lambda}\int_{\sigma(T)}^T\|\theta-1\|_{L^\infty}^2\mathrm{d}t&\le C\int_{\sigma(T)}^T\|\nabla\theta\|_{L^2}\|\nabla^2\theta\|_{L^2}\mathrm{d}t\notag\\
&\le C\int_{\sigma(T)}^T\|\nabla\theta\|_{L^2}^2\mathrm{d}t+C\int_{\sigma(T)}^T\|\nabla^2\theta\|_{L^2}^2\mathrm{d}t
\le CC_0^{\f16}.
\end{align}
On the other hand, \eqref{2.1}, \eqref{2.2}, \eqref{2.3}, \eqref{3.6}, \eqref{2121}, and H\"older's inequality lead to
\begin{align}\label{rho3}
\frac{1}{2\mu+\lambda}\int_0^{\sigma(T)}\|G\|_{L^\infty}\mathrm{d}t&\le \frac{C}{2\mu+\lambda}\int_0^{\sigma(T)}\|\nabla G\|_{L^2}^\f12\|\nabla G\|_{L^6}^\f12\mathrm{d}t\notag\\
&\le  \int_0^{\sigma(T)}\|\rho\dot{\bf u}\|_{L^2}^\f12\|\nabla\dot{\bf u}\|_{L^2}^\f12\mathrm{d}t\notag\\
&\le C\int_0^{\sigma(T)}\left(t\|\sqrt\rho\dot{\bf u}\|_{L^2}\right)^\f14\left(t\|\sqrt\rho\dot{\bf u}\|_{L^2}^2\right)^\f18\left(t\|\nabla\dot{\bf u}\|_{L^2}^2\right)^\f14 t^{-\f58}\mathrm{d}t\notag\\
&\le CC_0^{\frac{1}{48}}\left(\int_0^{\sigma(T)}t\|\nabla\dot{\bf u}\|_{L^2}^2\mathrm{d}t\right)^\f14\left(\int_0^{\sigma(T)}t^{-\f56}
\mathrm{d}t\right)^\f34\le CC_0^{\frac{1}{48}}
\end{align}
and
\begin{align}\label{rho4}
\frac{1}{2\mu+\lambda}\int_{\sigma(T)}^T\|G\|_{L^\infty}^2\mathrm{d}t&\le C\int_{\sigma(T)}^T\|\nabla G\|_{L^2}\|\nabla G\|_{L^6}\mathrm{d}t\notag\\
&\le C\int_{\sigma(T)}^T\|\sqrt\rho\dot{\bf u}\|_{L^2}^2\mathrm{d}t+C\int_{\sigma(T)}^T\|\nabla\dot{\bf u}\|_{L^2}^2\mathrm{d}t\le CC_0^{\f16}.
\end{align}

Rewriting \eqref{2.2.1} in Lagrangian coordinates yields the following form
\begin{align*}
(2\mu+\lambda)D_t\rho+R\rho(\rho-1)=-R\rho^2(\theta-1)-\rho G
\le C\left(\|\theta-1\|_{L^\infty}+\|G\|_{L^\infty}\right),
\end{align*}
which gives
\begin{align*}
D_t(\rho-1)+\frac{R}{2\mu+\lambda}(\rho-1)\le \frac{C}{2\mu+\lambda}\left(\|\theta-1\|_{L^\infty}+\|G\|_{L^\infty}\right)
\end{align*}
Applying Lemma \ref{lemm2.5} with
\begin{align*}
y=\rho-1,\ \ \beta=\frac{R}{2\mu+\lambda},\ \ g=C(\|\theta-1\|_{L^\infty}+\|G\|_{L^\infty}),\ \ T_1=\sigma(T),
\end{align*}
we thus deduce from \eqref{rho1}, \eqref{rho2}, \eqref{rho3}, and \eqref{rho4} that
\begin{align*}
\rho\le \bar\rho+1+\frac{C}{2\mu+\lambda}\left(\|g\|_{L^1(0,\sigma(T))}+\|g\|_{L^2(\sigma(T),T)}
\right)
\le \bar\rho+1+C_3C_0^{\frac{1}{48}},
\end{align*}
which yields \eqref{3.101} provided
\begin{align*}
C_0\le \varepsilon_0\triangleq\min\left\{\varepsilon_2,\left(\frac{3\bar\rho-4}{4C_3}\right)^{48}\right\}.\tag*{\qedhere}
\end{align*}
\end{proof}
To derive the estimate of $\|\theta-1\|_{L^\infty([0,T],L^\infty)}$, we require unweighted-in-time estimates for the  solution. We now define $\bar g_1$ and $\bar g_2$ as
\begin{gather}\label{com1}
\bar{g}_1\triangleq \rho_0^{-\f12}(-\mu\Delta{\bf u}_0-(\mu+\lambda)\nabla\divv{\bf u}_0+R\nabla(\rho_0\theta_0))
,\\ \label{com2}
\bar{g}_2\triangleq\rho^{-\f12}_0\big(\kappa\Delta\theta_0+\frac{\mu}{2}|\nabla{\bf u}_0+{\nabla{\bf u}_0}^{\top}|^2+\lambda(\divv{\bf u}_0)^2\big).
\end{gather}
\begin{Lemma}
Let the condition \eqref{3.5} be satisfied, then it holds that
\begin{align}\label{3.66}
&\sup_{0\le t'\le t}\left(\|\sqrt\rho\dot{\bf u}(t')\|_{L^2}^2+\kappa\|\nabla\theta(t')\|_{L^2}^2\right)
\notag\\&\quad+\int_0^t\left(\frac{R}{\gamma-1}\|\sqrt\rho\dot\theta(t')\|_{L^2}^2+\mu\|\nabla\dot{\bf u}(t')\|_{L^2}^2+\frac{\mu+\lambda}{(2\mu+\lambda)^2}\|\dot G(t')\|_{L^2}^2\right)\mathrm{d}t'\le C(1+t),
\end{align}
provided $C_0\le \varepsilon_0$.
\begin{proof}
Taking $m=0$ in \eqref{3.51} gives that
\begin{align}\label{3.67}
&\frac{\mathrm{d}}{\mathrm{d}t} \left( \|\sqrt{\rho} \dot{\mathbf{u}}\|_{L^2}^2 + \kappa \|\nabla \theta\|_{L^2}^2 \right)
+ \frac{R}{\gamma - 1} \|\sqrt{\rho} \dot{\theta}\|_{L^2}^2 + \mu \|\nabla \dot{\mathbf{u}}\|_{L^2}^2 + \frac{\mu + \lambda}{(2\mu + \lambda)^2} \|\dot{G}\|_{L^2}^2 \notag \\
&\leq \lambda \frac{\mathrm{d}}{\mathrm{d}t}\int (\operatorname{div} \mathbf{u})^2 \theta \,\mathrm{d}\mathbf{x}+ 2\mu \frac{\mathrm{d}}{\mathrm{d}t}\int |\mathfrak{D}(\mathbf{u})|^2 \theta \,\mathrm{d}\mathbf{x}+ C \|\nabla \mathbf{u}\|_{L^4}^4 + C \left( \|\nabla \mathbf{u}\|_{L^2}^2 + \|\nabla \theta\|_{L^2}^2 \right) \|\sqrt{\rho} \dot{\mathbf{u}}\|_{L^2}^2 \notag \\
&\quad + C \|\sqrt{\rho} \dot{\mathbf{u}}\|_{L^2}^3 + C \|\nabla \theta\|_{L^2}^{\frac{11}{4}} + C \|\nabla \theta\|_{L^2}^4 + C \left( \|\nabla \mathbf{u}\|_{L^2}^2 + (2\mu + \lambda) \|\operatorname{div} \mathbf{u}\|_{L^2}^2 + \|\nabla \theta\|_{L^2}^2 \right) \notag \\
&\leq \lambda \frac{\mathrm{d}}{\mathrm{d}t} \int (\operatorname{div} \mathbf{u})^2 \theta \,\mathrm{d}\mathbf{x}+ 2\mu \frac{\mathrm{d}}{\mathrm{d}t}\int |\mathfrak{D}(\mathbf{u})|^2 \theta \,\mathrm{d}\mathbf{x}+ C \left( \|\sqrt{\rho} \dot{\mathbf{u}}\|_{L^2}^4 + \|\nabla \theta\|_{L^2}^4 \right) + C,
\end{align}
due to \eqref{3.7}, \eqref{3.19}, and Young' inequality.

We denote $\Psi(t)$ by
\begin{align*}
\Psi(t)&\triangleq\sup_{0\le t'\le t}\left(\|\sqrt\rho\dot{\bf u}(t')\|_{L^2}^2+\kappa\|\nabla\theta(t')\|_{L^2}^2\right)
\notag\\&\quad+\int_0^t\left(\frac{R}{\gamma-1}\|\sqrt\rho\dot\theta(t')\|_{L^2}^2+\mu\|\nabla\dot{\bf u}(t')\|_{L^2}^2+\frac{\mu+\lambda}{(2\mu+\lambda)^2}\|\dot G(t')\|_{L^2}^2\right)\mathrm{d}t'.
\end{align*}
By $\eqref{2.2.1}_2$, \eqref{3.7}, and \eqref{com1}, we have that
\begin{align*}
\lim_{t\rightarrow 0^{+}}|\Psi(t)|\le C\|\bar g_1\|_{L^2}^2+C\le C.
\end{align*}
Integrating \eqref{3.67} over $(0, t)$ together with \eqref{3.7} and H\"older's inequality leads to
\begin{align*}
\Psi(t)\le C\int_0^t\left(\|\sqrt\rho\dot{\bf u}(t')\|_{L^2}^2+\|\nabla\theta(t')\|_{L^2}^2\right)\Psi\mathrm{d}t'+C(t+1),
\end{align*}
which combined with Gr\"onwall's inequality implies \eqref{3.66}.
\end{proof}
\end{Lemma}

\begin{Lemma}
Let the condition \eqref{3.5} be satisfied, then it holds that
\begin{align}\label{3.69}
\frac{R}{\gamma-1}\sup\limits_{0\le t'\le t}\big(\|\sqrt\rho\dot\theta(t')\|_{L^2}^2+\|\theta(t')-1\|_{L^\infty}\big)
+\kappa\int_0^t\|\nabla\theta(t')\|_{L^2}^2\mathrm{d}t'\le C(1+t^2),
\end{align}
provided $C_0\le \varepsilon_0$.
\begin{proof}
According to \eqref{1.7}, we can rewrite $\eqref{2.2.1}_3$ as
\begin{align}\label{213}
\frac{R}{\gamma-1}\rho\dot\theta+P\divv{\bf u}=\kappa\Delta\theta+\frac{\lambda}{(2\mu+\lambda)^2}\big(G+R(\rho\theta-1)\big)^2+2\mu|\mathfrak{D}({\bf u})|^2.
\end{align}
Applying the operator $\partial_t+\divv({\bf u}\cdot)$ to \eqref{213}, we then obtain from \eqref{1.7} and $\eqref{2.2.1}_1$ that
\begin{align}\label{3.71}
&\frac{R}{\gamma-1}\rho(\partial_t\dot\theta+{\bf u}\cdot\nabla\dot\theta)\notag\\&=\kappa\Delta\dot\theta+\kappa\big(\divv{\bf u}\Delta\theta-u_{ii}^j\theta_j-2u^j_i\theta_{ji}\big)+\left(\frac{\lambda}{(2\mu+\lambda)^2}\big(G+R(\rho\theta-1)\big)^2+2\mu|\mathfrak{D}({\bf u})|^2\right)\divv{\bf u}\notag\\
&\quad+R\rho\theta u_i^j u_j^i-R\rho\dot\theta\divv{\bf u}-R\rho\theta\divv{\dot{\bf u}}+\frac{2\lambda}{(2\mu+\lambda)^2}\big(G+R(\rho\theta-1)\big)\big(\dot{G}-R\rho\theta\divv{\bf u}+R\rho\dot\theta\big)\notag\\
&\quad +\mu\big(u_i^j+u^i_j\big)\big(\dot{u}^j_i+\dot{u}_j^i-u_i^k u_k^j-u_j^k u_k^i\big).
\end{align}
Multiplying \eqref{3.71} by $\dot\theta$ and integration by parts, one has that
\begin{align}\label{3.72}
&\frac{R}{\gamma-1}\frac{\mathrm{d}}{\mathrm{d}t}\|\sqrt\rho\dot\theta\|_{L^2}^2
+\kappa\|\nabla\dot\theta\|_{L^2}^2\notag\\
&\le C\int|\nabla{\bf u}|\big(|\nabla^2\theta||\dot\theta|+|\nabla\theta||\nabla\dot\theta|\big)\mathrm{d}{\bf x}+\frac{C\lambda}{(2\mu+\lambda)^2}\int(|G|^2+|\rho\theta-1|^2)|\dot\theta||\nabla{\bf u}|\mathrm{d}{\bf x}+C\int|\nabla{\bf u}|^2|\dot\theta||\theta|\mathrm{d}{\bf x}\notag\\
&\quad +C\int\rho|\dot\theta|^2|\nabla{\bf u}|\mathrm{d}{\bf x}+C\int \rho|\theta||\nabla\dot{\bf u}||\dot\theta|\mathrm{d}{\bf x}+C(\mu)\int|\nabla{\bf u}||\nabla\dot{\bf u}||\dot\theta|\mathrm{d}{\bf x}+C(\mu)\int|\nabla{\bf u}|^3|\dot\theta|\mathrm{d}{\bf x}\notag\\
&\quad+\frac{C}{2\mu+\lambda}\int\big(|G||\dot G||\dot\theta|
+|G||\theta||\nabla{\bf u}||\rho\dot\theta|+|G||\rho\dot\theta||\dot\theta|+|\rho\theta-1||\dot G||\dot\theta|+|\rho\theta-1||\theta||\nabla{\bf u}||\dot\theta|
\notag\\&\quad+|\rho\theta-1||\rho\dot\theta||\dot\theta|\big)\mathrm{d}{\bf x}\notag\\
&\le C\|\nabla{\bf u}\|_{L^3}\|\nabla^2\theta\|_{L^2}\|\dot\theta\|_{L^6}+C\|\nabla{\bf u}\|_{L^3}\|\nabla\theta\|_{L^6}\|\nabla\dot\theta\|_{L^2}+\frac{C}{2\mu+\lambda}\| G\|_{L^6}^2\|\dot\theta\|_{L^6}\|\nabla{\bf u}\|_{L^2}\notag\\
&\quad +\frac{C}{2\mu+\lambda}\|\rho\theta-1\|_{L^6}^2\|\nabla{\bf u}\|_{L^2}\|\dot\theta\|_{L^6}+C\|\nabla{\bf u}\|_{L^2}\|\nabla{\bf u}\|_{L^6}\|\theta-1\|_{L^6}\|\dot\theta\|_{L^6}+C\|\nabla{\bf u}\|_{L^2}\|\nabla{\bf u}\|_{L^3}\|\dot\theta\|_{L^6}\notag\\&\quad+C\|\rho\dot\theta\|_{L^2}\|\dot\theta\|_{L^6}\|\nabla{\bf u}\|_{L^3}+C\|\sqrt\rho(\theta-1)\|_{L^3}\|\nabla\dot{\bf u}\|_{L^2}\|\dot\theta\|_{L^6} +C\|\rho\dot\theta\|_{L^2}\|\nabla\dot{\bf u}\|_{L^2}\notag\\
&\quad +\frac{C}{2\mu+\lambda}\big(\|\dot G\|_{L^2}\|G\|_{L^3}\|\dot\theta\|_{L^6}+\|G\|_{L^6}\|\theta-1\|_{L^6}\|\dot\theta\|_{L^6}\|\nabla{\bf u}\|_{L^2}+\|G\|_{L^2}\|\dot\theta\|_{L^6}\|\nabla{\bf u}\|_{L^3}\notag\\&\quad+\|G\|_{L^3}\|\dot\theta\|_{L^6}\|\rho\dot\theta\|_{L^2}+\|\rho\theta-1\|_{L^3}\|\dot G\|_{L^2}\|\dot\theta\|_{L^6}+\|\rho\theta-1\|_{L^6}\|\nabla{\bf u}\|_{L^2}\|\theta-1\|_{L^6}\|\dot\theta\|_{L^6}\notag\\&\quad+\|\rho\theta-1\|_{L^2}\|\nabla{\bf u}\|_{L^3}\|\dot\theta\|_{L^6}+\|\rho\theta-1\|_{L^3}\|\sqrt\rho\dot\theta\|_{L^2}\|\dot\theta\|_{L^6}\big)+ C\|\nabla{\bf u}\|_{L^3}\|\nabla\dot{\bf u}\|_{L^2}\|\dot\theta\|_{L^6}\notag\\
&\le \frac{\kappa}{2}\|\nabla\dot{\theta}\|_{L^2}^2+C\left(\|\sqrt\rho\dot{\bf u}\|_{L^2}^2+\|\nabla\theta\|_{L^2}^2+\|\sqrt\rho\dot{\bf u}\|_{L^2}^4+\|\nabla\theta\|_{L^2}^4+1\right)+C\left(\|\sqrt\rho\dot{\bf u}\|_{L^2}+\|\nabla\theta\|_{L^2}+1\right)\|\nabla\dot{\bf u}\|_{L^2}^2\notag\\
&\quad +C(\|\nabla\theta\|_{L^2}^2+1)\|\sqrt\rho\dot\theta\|_{L^2}^2+\frac{C}{(2\mu+\lambda)^2}\|\sqrt\rho\dot{\bf u}\|_{L^2}\|\dot G\|_{L^2}^2.
\end{align}
Integrating \eqref{3.72} over $(0,t)$ together with Young's inequality and \eqref{3.66} leads to
\begin{align}\label{3.73}
&\sup\limits_{0\le t'\le t}\|\sqrt\rho\dot\theta(t')\|_{L^2}^2+\kappa\int_0^t\|\nabla\dot\theta(t')\|_{L^2}^2\mathrm{d}t'\notag\\
&\le C(\|\theta_0-1\|_{L^6}^2\|\nabla{\bf u}_0\|_{L^3}^2+\|\nabla{\bf u}_0\|_{L^2}^2)+C\|\bar g_2\|_{L^2}^2+C(1+t)+\sup\limits_{0\le t'\le t}\|\sqrt\rho\dot{\bf u}(t')\|_{L^2}^2\int_0^t\|\sqrt\rho\dot{\bf u}(t')\mathrm{d}t'\notag\\
&\quad +C\sup\limits_{0\le t'\le t}\|\nabla\theta(t')\|_{L^2}^2\int_0^t\|\nabla\theta(t')\|_{L^2}^2\mathrm{d}t'+C\sup\limits_{0\le t'\le t}\left(\|\sqrt\rho\dot{\bf u}(t')\|_{L^2}+\|\nabla\theta(t')\|_{L^2}+1\right)\int_0^t\|\nabla\dot{\bf u}(t')\|_{L^2}^2\mathrm{d}t'\notag\\
&\quad+C\sup\limits_{0\le t'\le t}(\|\nabla\theta(t')\|_{L^2}^2+1)\int_0^t\|\sqrt\rho\dot\theta(t')\|_{L^2}^2\mathrm{d}t'+\frac{C}{(2\mu+\lambda)^2}\sup\limits_{0\le t'\le t}\|\sqrt\rho\dot{\bf u}(t')\|_{L^2}\int_0^t\|\dot G(t')\|_{L^2}^2\mathrm{d}t'\notag\\
&\le C(1+t^2),
\end{align}
where we have used
\begin{align*}
\frac{R}{\gamma-1}\lim_{t\rightarrow 0^+}\sqrt\rho\dot\theta({\bf x}, t)=-R\sqrt{\rho_0}\theta_0\divv{\bf u}_0+\bar g_2,
\end{align*}
due to $\eqref{2.2.1}_3$ and \eqref{com2}.

Moreover, using \eqref{3.7}, \eqref{3.45}, \eqref{3.66}, \eqref{3.73}, and Young's inequality, it holds that
\begin{align*}
&\sup\limits_{0\le t'\le t}\|\theta(t')-1\|_{L^\infty} \notag \\
&\le C(\|\nabla\theta(t')\|_{L^2}^2+\|\nabla^2\theta(t')\|_{L^2}^2+1)\notag\\&\le C(\|\sqrt\rho\dot{\theta}(t')\|_{L^2}^2+\|\nabla{\bf u}(t')\|_{L^4}^4)+C\|\nabla{\bf u}(t')\|_{L^2}\Big(\|\sqrt\rho\dot{\bf u}(t')\|_{L^2}+\|\nabla\theta(t')\|_{L^2}+C_0^{\f16}\Big)^3\notag\\
&\le C\|\sqrt\rho\dot{\bf u}(t')\|_{L^2}^3+C\|\nabla\theta(t')\|_{L^2}^3
+\frac{C}{2\mu+\lambda}\|\rho(t')-1\|_{L^4}^4
+C\|\sqrt{\rho}\dot\theta(t')\|_{L^2}^2\notag\\
&\le C(1+t)^2,
\end{align*}
which together with \eqref{3.73} yields \eqref{3.69}.
\end{proof}
\end{Lemma}

Next, we show the propagation of tangential regularity of the density, along with the Lipschitz bound on the velocity.

We recall that the family of vector fields $\mathcal{X}(t)=({\bf X}_v(t))_{1\le v \le m}$ is defined as the solutions to the system
\begin{align}\label{3.75}
\begin{cases}
\partial_t{\bf X}_v+{\bf u}\cdot\nabla{\bf X}_v=\partial_{{\bf X}_v}{\bf u}=({\bf X}_v\cdot\nabla){\bf u},\\
{\bf X}_{v|t=0}={\bf X}_{0,v},
\end{cases}
\end{align}
and the norms of
\begin{align}\label{3.76}
\|\mathcal{X}(t)\|_{L^{\infty,p}}=\sup_{1\le v\le m}\|{\bf X}_v(t)\|_{L^{\infty,p}}=\sup_{1\le v\le m}\left(\|{\bf X}_v\|_{L^{\infty}}+\|\nabla{\bf X}_v\|_{L^p}\right).
\end{align}

\begin{Lemma}\label{zlemma3.7}
Let the condition \eqref{3.5} be satisfied, then it holds that
\begin{align}\label{3.77}
A_4(t)\le CA_{4}(0)\exp\left\{C\left(\int_0^t\|\nabla{\bf u}(t')\|_{L^{\infty}}\mathrm{d}t'+1+\sqrt{t}\right)\right\},
\\ \label{3.777}
\int_0^t\|\nabla{\bf u}\|_{L^{\infty}}\mathrm{d}t'\le C\left(t+(1+\frac{A_4(0)}{I(\mathcal{X}_0)})(\sqrt{t}+1)\right)\exp\{C\sqrt{t}\},
\end{align}
provided $C_0\le \varepsilon_0$.
\end{Lemma}
\begin{proof}
\textbf{Step 1. Estimate for $\|\nabla\mathcal{X}\|_{L^p}$.}
According to \eqref{3.75}, we arrive at
\begin{align}\label{3.78}
\|{\bf X}_v(t)\|_{L^{\infty}}\le \|{\bf X}_{0,v}\|_{L^{\infty}}+\int_0^t\|{\bf X}_{v}(t')\|_{L^{\infty}}\|\nabla{\bf u}(t')\|_{L^\infty}\mathrm{d}t'.
\end{align}
Applying the divergence operator to both sides of $\eqref{3.75}_1$ gives
\begin{align*}
\partial_t(\divv {\bf X}_v)=\divv({\bf X}_v\cdot\nabla{\bf u}-{\bf u}\cdot\nabla {\bf X}_v)={\bf X}_v\cdot\nabla\divv{\bf u}-{\bf u}\cdot\nabla\divv{{\bf X}_v},
\end{align*}
which combined with \eqref{divv} implies
\begin{align}\label{3.80}
\partial_t(\divv {\bf X}_v)+{\bf u}\cdot\nabla\divv{{\bf X}_v}=\frac{1}{2\mu+\lambda}\partial_{{\bf X}_v}G+\frac{R}{2\mu+\lambda}\partial_{{\bf X}_v}(\rho\theta-1).
\end{align}
Next, using \eqref{3.80} and H\"older's inequality, we obtain that
\begin{align}\label{3.81}
&\frac{\mathrm{d}}{\mathrm{d}t}\|\divv {\bf X}_v\|_{L^p}\notag\\&=\frac{1}{p}\left(\int(\divv {\bf X}_v)^p\mathrm{d}{\bf x}\right)^{\f1p-1}\int(\divv {\bf X}_v)^p_t\mathrm{d}{\bf x}\notag\\
&=\left(\int(\divv {\bf X}_v)^p\mathrm{d}{\bf x}\right)^{\f1p-1}\int(\divv {\bf X}_v)^{p-1}\Big(\frac{1}{2\mu+\lambda}\partial_{{\bf X}_v}G+\frac{R}{2\mu+\lambda}\partial_{{\bf X}_v}(\rho\theta-1)-{\bf u}\cdot\nabla\divv{{\bf X}_v}\Big)\mathrm{d}{\bf x}\notag\\
&\le \frac{1}{2\mu+\lambda}\|\partial_{{\bf X}_v}G\|_{L^p}+\frac{R}{2\mu+\lambda}\|\partial_{{\bf X}_v}(\rho\theta-1)\|_{L^p}+C\|\divv{\bf u}\|_{L^\infty}\|\divv{{\bf X}_v}\|_{L^p}.
\end{align}
Integrating \eqref{3.81} over $(0,t)$ leads to
\begin{align}\label{3.82}
\|\divv {\bf X}_v\|_{L^p}&\le \|\divv {\bf X}_{0,v}\|_{L^p}+\frac{R}{2\mu+\lambda}\int_0^t\|\partial_{{\bf X}_v}(\rho\theta-1)(t')\|_{L^p}\mathrm{d}t'+\frac{1}{2\mu+\lambda}\int_0^t\|{\bf X}_v(t')\|_{L^{\infty}}\|\nabla G(t')\|_{L^p}\mathrm{d}t'\notag\\
&\quad+C\int_0^t\|\divv{\bf u}(t')\|_{L^\infty}\|\divv{{\bf X}_v}(t')\|_{L^p}\mathrm{d}t'.
\end{align}

Due to \eqref{3.75}, a direct calculation yields
\begin{align*}
\partial_t\curl {\bf X}_v+{\bf u}\cdot\nabla\curl {\bf X}_v
&=\curl({\bf X}_v\cdot\nabla{\bf u}-{\bf u}\cdot\nabla {\bf X}_v)+{\bf u}\cdot\nabla\curl{{\bf X}_v}\notag\\
&=\varepsilon_{ijk}(X_v^{l}u_l^k)_j-\varepsilon_{ijk}(u^{l}{X_v}_l^k)_j+{\bf u}\cdot\nabla\curl {\bf X}_v\notag\\
&=\varepsilon_{ijk} {X_v}_j^{l}u_l^k+{\bf X}_v\cdot\nabla\curl{\bf u}-\varepsilon_{ijk}u_j^l{(X_v)}_l^k\notag\\
&=\nabla {X_v}^l\times u_l+{\bf X}_v\cdot\nabla\curl{\bf u}-\nabla u^l\times ({\bf X}_v)_l,
\end{align*}
which, combined with the same arguments as those used in \eqref{3.81} and \eqref{3.82}, indicates that
\begin{align*}
\|\curl {\bf X}_v\|_{L^p}\le \|\curl {\bf X}_{0,v}\|_{L^p}+C\int_0^t\big(\|\nabla{\bf u}(t')\|_{L^{\infty}}\|\nabla {\bf X}_v(t')\|_{L^p}+\|{\bf X}_v(t')\|_{L^{\infty}}\|\nabla\curl{\bf u}(t')\|_{L^p}\big)\mathrm{d}t'.
\end{align*}
This along with \eqref{div-curl} and \eqref{3.82} gives that
\begin{align}\label{3.84}
\|\nabla {\bf X}_v\|_{L^p}&\le C(\|\divv {\bf X}_v\|_{L^p}+\|\curl {\bf X}_v\|_{L^p})\notag\\&\le C\|\nabla {\bf X}_{0,v}\|_{L^p}+\frac{R}{2\mu+\lambda}\int_0^t\|\partial_{{\bf X}_v}(\rho\theta-1)(t')\|_{L^p}\mathrm{d}t'\notag\\
&\quad+C\int_0^t\|{\bf X}_v(t')\|_{L^{\infty}}\left(\frac{1}{2\mu+\lambda}\|\nabla G(t')\|_{L^p}+\|\nabla\curl{\bf u}(t')\|_{L^p}\right)\mathrm{d}t'\notag\\
&\quad+C\int_0^t\|\nabla {\bf X}_v(t')\|_{L^p}\|\nabla{\bf u}(t')\|_{L^{\infty}}\mathrm{d}t'.
\end{align}

\textbf{Step 2. Estimate for $A_4(t)= \|\mathcal{X}(t)\|_{L^{\infty,p}}+\sup\limits_{1\le v\le m}\|\partial_{{\bf X}_v}\rho\|_{L^p}$.}
By \eqref{xy} and \eqref{3.101}, we deduce that
\begin{align}
A_4(t)= \|\mathcal{X}(t)\|_{L^{\infty,p}}+\sup\limits_{1\le v\le m}\|\partial_{{\bf X}_v}\rho\|_{L^p}\le C(\|\mathcal{X}(t)\|_{L^{\infty,p}}+\|\divv(\rho {\bf X}_{v})(t)\|_{L^p}).
\end{align}
Combining $\eqref{2.2.1}_1$ and \eqref{3.75}, we obtain that
\begin{align}\label{3.85}
\left(\divv(\rho {\bf X}_v)\right)_t+\divv\left({\bf u}\divv(\rho {\bf X}_v)\right)=0.
\end{align}
Then we can apply the same method as that in \eqref{3.81} for \eqref{3.85} to derive
\begin{align}\label{3.86}
\frac{\mathrm{d}}{\mathrm{d}t}\|\divv(\rho {\bf X}_v)\|_{L^p}\le \Big(1-\f1p\Big)\|\divv{\bf u}\|_{L^{\infty}}\|\divv(\rho {\bf X}_v)\|_{L^p}.
\end{align}
Integrating \eqref{3.86} over $(0,t)$ yields that
\begin{align}\label{3.87}
\|\divv(\rho {\bf X}_v)(t)\|_{L^p}\le C\|\divv(\rho_0 {\bf X}_{0,v})\|_{L^p}+ C\int_0^t\|\divv{\bf u}(t')\|_{L^{\infty}}\|\divv(\rho{\bf X}_v)(t')\|_{L^p}\mathrm{d}t'.
\end{align}

Utilizing the following state equation
\begin{align*}
R\partial_{{\bf X}_v}(\rho\theta-1)&=R {\bf X}_v\cdot\nabla(\rho\theta-1)\notag\\&=R\theta\divv(\rho {\bf X}_v)-R\rho\theta\divv {\bf X}_v+R\rho {\bf X}_v\cdot\nabla\theta\notag\\
&=R(\theta-1)\divv(\rho {\bf X}_v)-R\rho(\theta-1)\divv {\bf X}_v+R\divv(\rho {\bf X}_v)-R\rho\divv {\bf X}_v+R\rho {\bf X}_v\cdot\nabla\theta,
\end{align*}
we derive that
\begin{align*}
R\|\partial_{{\bf X}_v}(\rho\theta-1)\|_{L^p}&\le C\|\theta-1\|_{L^{\infty}}\left(\|\divv(\rho {\bf X}_v)\|_{L^p}+\|\divv {\bf X}_v\|_{L^p}\right)+C\|\divv(\rho {\bf X}_v)\|_{L^p}\notag\\
&\quad+C\|\divv {\bf X}_v\|_{L^p}+C\|{\bf X}_v\|_{L^{\infty}}\|\nabla\theta\|_{L^p},
\end{align*}
which together with \eqref{2.2}, \eqref{3.78}, \eqref{3.84}, and \eqref{3.87} leads to
\begin{align*}
A_4(t)&\le \|{\bf X}_{0,v}\|_{L^{\infty}}+C\|\nabla {\bf X}_{0,v}\|_{L^p}+\|\divv(\rho_0 {\bf X}_{0,v})\|_{L^p}+\int_0^t\|{\bf X}_v(t')\|_{L^{\infty}}\|\nabla{\bf u}(t')\|_{L^{\infty}}\mathrm{d}t'\notag\\
&\quad+C\int_0^t\|\nabla {\bf X}_v(t')\|_{L^p}\|\nabla{\bf u}(t')\|_{L^{\infty}}\mathrm{d}t'+C\int_0^t\|\divv{\bf u}(t')\|_{L^{\infty}}\|\divv(\rho(t') {\bf X}_v(t'))\|_{L^p}\mathrm{d}t'\notag\\
&\quad +C\int_0^t\|{\bf X}_v(t')\|_{L^{\infty}}\left(\frac{1}{2\mu+\lambda}\|\nabla G(t')\|_{L^p}+\|\nabla\curl{\bf u}(t')\|_{L^p}\right)\mathrm{d}t'\notag\\
&\le CA_{4}(0)+C\int_0^t(\|\nabla{\bf u}(t')\|_{L^{\infty}}+\|\sqrt\rho\dot{\bf u}(t')\|_{L^p}+\|\theta(t')-1\|_{L^{\infty}}+\|\nabla\theta(t')\|_{L^p}+1\big)A_4(t')\mathrm{d}t'.
\end{align*}
This along with Gr\"onwall's inequality yields
\begin{align*}
A_4(t)&\le CA_{4}(0)\exp\left\{C\int_0^t(\|\nabla{\bf u}(t')\|_{L^{\infty}}+\|\sqrt\rho\dot{\bf u}(t')\|_{L^p}+\|\theta(t')-1\|_{L^{\infty}}+\|\nabla\theta(t')\|_{L^p}+1\big)\mathrm{d}t'\right\}\notag\\
&\le CA_{4}(0)\exp\left\{C\left(\int_0^t\|\nabla{\bf u}(t')\|_{L^{\infty}}\mathrm{d}t'+1+\sqrt{t}\right)\right\},
\end{align*}
where we have used
\begin{align}\label{re}
\int_0^t\|\sqrt\rho\dot{\bf u}(t')\|_{L^p}\mathrm{d}t'&\le C\int_0^t\|\sqrt\rho\dot{\bf u}(t')\|_{L^2}^{\frac{3p-6}{2p}}(\sigma(t')\|\nabla\dot{\bf u}(t')\|_{L^2}^2)^{\frac{6-p}{4p}}{\sigma(t')}^{\frac{p-6}{4p}}\mathrm{d}t'\notag\\
&\le \left(\int_0^{\sigma(t)}\|\sqrt\rho\dot{\bf u}(t')\|_{L^2}^2\mathrm{d}t'\right)^{\frac{3p-6}{4p}}\left(\int_0^{\sigma(t)}\sigma(t')\|\nabla\dot{\bf u}(t')\|_{L^2}^2\mathrm{d}t'\right)^{\frac{6-p}{4p}}\left(\int_0^{\sigma(t)} {t'}^{\frac{p-6}{2p}}\mathrm{d}t'\right)^{\f12}\notag\\
&\quad+\left(\int_{\sigma(t)}^t\|\sqrt\rho\dot{\bf u}(t')\|_{L^2}^2\mathrm{d}t'\right)^{\frac{3p-6}{4p}}\left(\int_{\sigma(t)}^t\sigma(t')\|\nabla\dot{\bf u}(t')\|_{L^2}^2\mathrm{d}t'\right)^{\frac{6-p}{4p}}\left(\int_{\sigma(t)}^t 1\mathrm{d}t'\right)^{\f12}\notag\\
&\le C(1+\sqrt t)
\end{align}
and
\begin{align*}
&\int_0^t\|\nabla\theta(t')\|_{L^p}\mathrm{d}t'\notag\\&\le C\int_0^t\|\nabla\theta(t')\|_{L^2}^{\frac{3p-6}{2p}}\|\nabla^2\theta(t')\|_{L^2}^{\frac{6-p}{2p}}\mathrm{d}t'\notag\\
&\le C\left(\int_0^{\sigma(t)}\|\nabla\theta(t')\|_{L^2}^2\mathrm{d}t'\right)^{\frac{3p-6}{4p}}\left(\int_0^{\sigma(t)}\sigma(t')\|\sqrt\rho\dot\theta(t')\|_{L^2}^2\mathrm{d}t'\right)^{\frac{6-p}{4p}}\left(\int_0^{\sigma(t)} {t'}^{\frac{p-6}{2p}}\mathrm{d}t'\right)^{\f12}\notag\\
&\quad+C\left(\int_{\sigma(t)}^t\|\nabla\theta(t')\|_{L^2}^2\mathrm{d}t'\right)^{\frac{3p-6}{4p}}\left(\int_{\sigma(t)}^t\sigma(t')\|\sqrt\rho\dot\theta(t')\|_{L^2}^2\mathrm{d}t'\right)^{\frac{6-p}{4p}}\left(\int_{\sigma(t)}^t 1\mathrm{d}t'\right)^{\f12}\notag\\
&\quad+C\sup_{0\le t'\le t}(\sigma(t')\|\sqrt\rho\dot{\bf u}(t')\|_{L^2}^2)^{\frac{3(6-p)}{8p}}\left(\int_0^t\|\nabla\theta(t')\|_{L^2}^2\mathrm{d}t'\right)^{\frac{3p-6}{4p}}\left(\int_0^{\sigma(t)}{t'}^{\f32}\mathrm{d}t'+\int_{\sigma(t)}^t 1\mathrm{d}t'\right)^{\frac{6-p}{4p}}\notag\\
&\quad+C\int_0^t\|\nabla\theta(t')\|_{L^2}^{\frac{3p+6}{4p}}\mathrm{d}t'+C\left(\int_0^{\sigma(t)}\|\nabla\theta(t')\|_{L^2}^2\mathrm{d}t'\right)^{\frac{3p-6}{4p}}\left(\int_0^{\sigma(t)}\sigma(t')\|\rho-1(t')\|_{L^2}^4\mathrm{d}t'\right)^{\frac{6-p}{4p}}\notag\\
&\quad\times\left(\int_0^{\sigma(t)} {t'}^{\frac{p-6}{2p}}\mathrm{d}t'\right)^{\f12}+C\left(\int_{\sigma(t)}^t\|\nabla\theta(t')\|_{L^2}^2\mathrm{d}t'\right)^{\frac{3p-6}{4p}}\left(\int_{\sigma(t)}^t\sigma\|(\rho-1)(t')\|_{L^2}^2\mathrm{d}t'\right)^{\frac{6-p}{4p}}\left(\int_{\sigma(t)}^t 1\mathrm{d}t'\right)^{\f12}\notag\\
&\quad+C_0^{\f16}\int_0^t\|\nabla\theta(t')\|_{L^2}^{\frac{3p-6}{2p}}\mathrm{d}t'\notag\\
&\le CC_0^{\frac{1}{12}}(1+\sqrt{t}),
\end{align*}
which follow from \eqref{2.1}, \eqref{3.46}, \eqref{3.60}, and \eqref{2121}. As a consequence, we get from \eqref{2.1}, \eqref{3.5}, \eqref{3.19}, \eqref{3.46}, \eqref{2121}, \eqref{3.66}, \eqref{3.69}, and Young's inequality that
\begin{align}\label{re2}
\int_0^t\|\theta-1(t')\|_{L^{\infty}}\mathrm{d}t'\le \int_0^t\|\nabla\theta(t')\|_{L^2}^{\f12}\|\nabla^2\theta(t')\|_{L^2}^\f12\mathrm{d}t'\le C_0^{\frac{1}{12}}(1+\sqrt{t}).
\end{align}

\textbf{Step 3. Estimate for $\int_0^t\|\nabla{\bf u}(t')\|_{L^\infty}\mathrm{d}t'.$}
It is straightforward to obtain that
\begin{align}\label{u1}
\int_0^t\|\nabla\tilde{\bf u}(t')\|_{L^{\infty}}\mathrm{d}t'&\le C(\mu)\int_0^t\left(\|\mathcal{R}^i\mathcal{R}^j(-\Delta)^{-1}\divv(\rho\dot{\bf u})(t')\|_{L^{\infty}}+\|\mathcal{R}^i\mathcal{R}^j(-\Delta)^{-1}\curl(\rho\dot{\bf u})(t')\|_{L^{\infty}}\right)\mathrm{d}t'\notag\\
&\le C\int_0^t\|\sqrt\rho\dot{\bf u}(t')\|_{L^2}^\f12\|\nabla\dot{\bf u}(t')\|_{L^2}^\f12\mathrm{d}t'\notag\\
&\le C\int_0^t\|\sqrt\rho\dot{\bf u}\|_{L^2}^{\f12}(\sigma^2(t')\|\nabla\dot{\bf u}\|_{L^2}^2)^{\f14}\sigma^{\f12}(t')\mathrm{d}t'\notag\\
&\le C\left(\int_0^{\sigma(t)}\|\sqrt\rho\dot{\bf u}(t')\|_{L^2}^2\mathrm{d}t'\right)^{\f14}\left(\int_0^{\sigma(t)}\sigma(t')\|\nabla\dot{\bf u}(t')\|_{L^2}^2\mathrm{d}t'\right)^{\f14}\left(\int_0^{\sigma(t)} {t'}^{\frac{p-6}{2p}}\mathrm{d}t'\right)^{\f12}\notag\\
&\quad+\left(\int_{\sigma(t)}^t\|\sqrt\rho\dot{\bf u}(t')\|_{L^2}^2\mathrm{d}t'\right)^{\f14}\left(\int_{\sigma(t)}^t\sigma\|\nabla\dot{\bf u}(t')\|_{L^2}^2\mathrm{d}t'\right)^{\f14}\left(\int_{\sigma(t)}^t 1\mathrm{d}t'\right)^{\f12}\notag\\
&\le CC_0^{\frac{1}{12}}(1+\sqrt{t}).
\end{align}
Since
\begin{align}\label{3.88}
&\|\rho\theta-1\|_{L^p_{\mathcal{X}}}\notag\\&=\frac{1}{I(\mathcal{X})}\left(\|\rho\theta-1\|_{L^{\infty}}\|\mathcal{X}\|_{L^{\infty,p}}+\sup_{1\le v\le m}\|\divv\big((\rho\theta-1){\bf X}_v\big)\|_{L^p}\right)\notag\\
&\le\frac{C(\bar\rho)}{I(\mathcal{X})}\left(\|\rho\theta-1\|_{L^{\infty}}\|\mathcal{X}\|_{L^{\infty,p}}+\sup_{1\le v\le m}\|\divv\big(\rho(\theta-1){\bf X}_v\big)\|_{L^p}+\|\divv(\rho{\bf X}_v)\|_{L^p}+\|\divv {\bf X}_v\|_{L^{p}}\right)\notag\\
&\le\frac{C(\bar\rho)}{I(\mathcal{X})}\big(\|\theta-1\|_{L^{\infty}}+\|\nabla\theta\|_{L^p}+1\big)\left(\|\mathcal{X}\|_{L^{\infty,p}}+\sup_{1\le v\le m}\|\divv\big(\rho{\bf X}_v\big)\|_{L^p}\right)\notag\\
&\le \frac{C}{I(\mathcal{X})}\left(\|\theta-1\|_{L^{\infty}}+\|\nabla\theta\|_{L^p}+1\right)A_4(t)\notag\\
&\le  C\frac{A_4(t)}{I(\mathcal{X}_0)}\left(\|\theta-1\|_{L^{\infty}}+\|\nabla\theta\|_{L^p}+1\right)\exp\left\{C\int_0^t\|\nabla{\bf u}(t')\|_{L^{\infty}}\mathrm{d}t'\right\}\notag\\
&\le \frac{CA_4(0)}{I(\mathcal{X}_0)}\left(\|\theta-1\|_{L^{\infty}}+\|\nabla\theta\|_{L^p}+1\right)\exp\Big\{C\int_0^t(\|\nabla{\bf u}(t')\|_{L^{\infty}}\mathrm{d}t'+C(1+\sqrt{t})\Big\},
\end{align}
one infers from \eqref{3.18}, \eqref{3.66}, \eqref{3.69}, and \eqref{3.88} that, for all $0\le t\le T$,
\begin{align*}
(\rho\theta-1)\in L^2\cap L^\infty\cap\mathbb{L}^p_{\mathcal{X}}.
\end{align*}
Hence, we employ Lemma \ref{log} to bound $\nabla{\bf u}_{\theta}=\frac{1}{2\mu+\lambda}\mathcal{R}^i\mathcal{R}^j(\rho\theta-1)$ as follows:
\begin{align}\label{3.89}
\|\nabla{\bf u}_{\theta}\|_{L^{\infty}}\le \frac{C}{2\mu+\lambda}\|\rho\theta-1\|_{L^2}+\frac{C}{2\mu+\lambda}\|\rho\theta-1\|_{L^\infty}\left(1+\log\left(e+\frac{\|\rho\theta-1\|_{L^p_{\mathcal{X}}}}{\|\rho\theta-1\|_{L^{\infty}}}\right)\right).
\end{align}
Substituting \eqref{3.88} into \eqref{3.89}, we obtain that
\begin{align}\label{3.90}
\|\nabla{\bf u}_{\theta}\|_{L^{\infty}}&\le C\Big(C_0^{\f18}+1+\|\theta-1\|_{L^{\infty}}\Big)
+\frac{CA_4(0)}{I(\mathcal{X}_0)}(1+\|\nabla\theta\|_{L^p}
+\|\theta-1\|_{L^{\infty}})\notag\\&\quad+C\|\rho\theta-1\|_{L^{\infty}}
\left(\int_0^t\|\nabla{\bf u}(t')\|_{L^{\infty}}\mathrm{d}t'+1+\sqrt{t}\right),
\end{align}
due to the elementary inequality
\begin{align*}
\log(e+Ae^B)\le \log(e+A)+B,\ \ A, B\geq 0.
\end{align*}
Integrating \eqref{3.90} over $(0, t)$ and using \eqref{u1} yields
\begin{align*}
&\int_0^t\|\nabla{\bf u}(t')\|_{L^{\infty}}\mathrm{d}t'\notag\\&\le\int_0^t\|\nabla\tilde{\bf u}(t')\|_{L^{\infty}}\mathrm{d}t'+\int_0^t\|\nabla{\bf u}_{\theta}(t')\|_{L^{\infty}}\mathrm{d}t'\notag\\
&\le C\left(1+\frac{A_4(0)}{I(\mathcal{X}_0)}\right)(\sqrt{t}+1)+C(t+1)
+C\int_0^t(\|\theta(t')-1\|_{L^{\infty}}+1)\int_0^{t'}\|\nabla{\bf u}(s)\|_{L^{\infty}}\mathrm{d}s\mathrm{d}t',
\end{align*}
which together with Gr\"onwall's inequality leads to
\begin{align*}
\int_0^t\|\nabla{\bf u}(t')\|_{L^{\infty}}\mathrm{d}t'\le C\left(t+(1+\frac{A_4(0)}{I(\mathcal{X}_0)})(\sqrt{t}+1)\right)
\exp\{C\sqrt{t}\}.\tag*{\qedhere}
\end{align*}
\end{proof}

\section{Proof of Theorem \ref{1mainth}}\label{sec5}
With the a {\it priori } estimates established in Section \ref{sec3}, we are now in a position to prove Theorem \ref{1mainth}.

{\bf Step 1. Construction of smooth approximate solutions}. Let $(\rho_0, {\bf u}_0, \theta_0)$ be initial data satisfying \eqref{1.9}--\eqref{DD} as described in the theorem. Assume that $C_0$ satisfies \eqref{1.15} with $\varepsilon=\varepsilon_0/2$, where $\varepsilon_0$ is the constant provided in Proposition \ref{Proposition3.1}. For sufficiently small $\delta, \eta\in (0, \bar\rho-\sup\rho_0({\bf x}))$, let ${j}_{\delta}({\bf x})$ be the standard Friedrichs mollifier. We then define
\begin{align}
\rho_0^{\delta,\eta}\triangleq\frac{{j}_{\delta}*\rho_0+\eta}{1+\eta},\ \  {\bf u}_0^{\delta,\eta}\triangleq j_{\delta}*{\bf u}_0,\ \ (\rho_0\theta_0)^{\delta,\eta}\triangleq\frac{j_\delta*(\rho_0\theta_0)+\eta}{1+\eta}, \ \ \theta_0^{\delta, \eta}\triangleq\frac{(\rho_0\theta_0)^{\delta,\eta}}{\rho_0^{\delta,\eta}}.
\end{align}
Then, by the same reasoning as in \cite{HL}, it follows that
\begin{align}\label{4.2}
\begin{cases}
(\rho_0^{\delta,\eta}-1, {\bf u}_0^{\delta,\eta}, \theta_0^{\delta,\eta}-1)\in H^{\infty},\\
\frac{\eta}{\eta+1}\le \rho_0^{\delta,\eta}\le \frac{\bar\rho+\eta}{1+\eta}<\bar\rho,\ \ \frac{\eta}{\bar\rho+\eta}\le \theta_0^{\delta,\eta}\le \bar\theta,\ \ \mu^{\f12}\|\nabla{\bf u}_0^{\delta,\eta}\|_{L^2}+(\mu+\lambda)^{\f12}\|\divv{\bf u}_0^{\delta,\eta}\|_{L^2}\le M,\\
\underset{\delta\rightarrow 0}{\lim}\ \underset{\eta\rightarrow 0}{\lim}\left(\|\rho_0^{\delta,\eta}-\rho_0\|_{L^2}+\|{\bf u}_0^{\delta,\eta}-{\bf u}_0\|_{H^1}+\|\rho_0^{\delta,\eta}\theta_0^{\delta,\eta}-\rho_0\theta_0\|_{L^2}\right)=0,\\
\underset{\delta\rightarrow 0}{\lim}\ \underset{\eta\rightarrow 0}{\lim}C_0^{\delta,\eta}\le C_0,
\end{cases}
\end{align}
where the initial norm $C_0^{\delta,\eta}$ is defined by taking the norm in \eqref{1.6} with $(\rho_0, {\bf u}_0, \theta_0)$ being replaced by $(\rho_0^{\delta,\eta}, {\bf u}_0^{\delta,\eta}, \theta_0^{\delta,\eta})$.
From $\eqref{4.2}_4$ together with $C_0\le \varepsilon=\varepsilon_0/2$, we conclude that there exists $\eta_0>0$ such that for any $\eta\in (0,\eta_0)$, one can find $\delta_0(\eta)$ such that
\begin{align}
C_0^{\delta,\eta}\le C_0+{\varepsilon_0}/2\le \varepsilon_0,
\end{align}
provided that
\begin{align}\label{4.4}
0<\eta\leq\eta_0,\ \ 0<\delta\leq \delta_0(\eta).
\end{align}
Next, for any $T>0$, we get that
\begin{align*}
\|\rho_0^{\delta,\eta}\|_{\mathbb{L}_{\mathcal{X}}^p}&\le \frac{1}{I(\mathcal{X}_0)}\left(\|\rho_0^{\delta,\eta}\|_{L^\infty}\|\mathcal{X}_0\|_{\mathbb{L}^{\infty,p}}+\sup\limits_{1\le v\le m}\|\partial_{{\bf X}_{v,0}}\rho_{0}^{\delta,\eta}\|_{L^p}\right)\notag\\
&\le \frac{C}{I(\mathcal{X}_0)}\left(\|\mathcal{X}_0\|_{\mathbb{L}^{\infty,p}}+\sup\limits_{1\le v\le m}\|\divv(\rho_0^{\delta, \eta}{\bf X}_{v,0})\|_{L^p}\right)\notag\\
&\le C(\bar\rho)\left(1+\|\divv(\rho_0{\bf X}_{v,0})\|_{L^p}+\|\nabla{\bf X}_{v,0}\|_{L^p}\right)\le C,
\end{align*}
where we have used
\begin{align*}
\divv((j_\delta*\rho_0){\bf X}_{0,v})&={\bf X}_{0,v}\cdot\nabla(j_\delta*\rho_0)+(j_\delta*\rho_0)\divv{\bf X}_{v,0}\notag\\
&=j_{\delta}*\divv(\rho_0{\bf X}_{v,0})+\int\nabla_{\bf x} j_\delta({\bf x}-{\bf y})\cdot({\bf X}_{v,0}({\bf x})-{\bf X}_{v,0}({\bf y}))\rho_0({\bf y})\mathrm{d}{\bf y}.
\end{align*}

We now verify the compatibility conditions for $(\rho_0^{\delta,\eta}, {\bf u}_0^{\delta, \eta}, \theta_0^{\delta,\eta})$. First, we prove that $\mu\Delta{\bf u}_0^{\delta,\eta}+(\mu+\lambda)\nabla\divv{\bf u}_0^{\delta, \eta}\in L^2$. For every component ${\bf u}_0^k$ and every $1\le i,j,k\le 3$
\begin{align}\label{4.5}
({\bf u}_0^{\delta,\eta})_{ij}^k=(j_{\delta})_i*({\bf u}_0)_j^k.
\end{align}
By Lemma \ref{2.99}, we derive that
\begin{align}\label{4.6}
\|({\bf u}_0^{\delta,\eta})_{ij}^k\|_{L^2}\le \|(j_{\delta})_i\|_{L^1}\|({\bf u}_0)_j^k\|_{L^2}.
\end{align}
Since $\|(j_{\delta})_i\|_{L^1}=\frac{1}{\delta}\|j_i\|_{L^1}$, we obtain that
\begin{align}\label{4.77}
\|\Delta{\bf u}_0^{\delta,\eta}\|_{L^2}+\|\nabla\divv{\bf u}_0^{\delta,\eta}\|_{L^2}\le \frac{C}{\delta}\|\nabla{\bf u}_0\|_{L^2}< \infty.
\end{align}

Next, we consider the pressure term. From the definition of $\rho_0^{\delta, \eta}$, we deduce that
\begin{align}\label{4.7}
\nabla\rho_0^{\delta, \eta}=\frac{1}{1+\eta}\nabla j_{\delta}*(\rho_0-1).
\end{align}
Since $\rho_0-1\in L^2$, it follows that
\begin{align}\label{4.8}
\nabla\rho_0^{\delta,\eta}\in L^2.
\end{align}
Similarly,
\begin{align}\label{4.9}
\nabla(\rho_0\theta_0)^{\delta, \eta}=\frac{1}{1+\eta}\nabla j_{\delta}*(\rho_0\theta_0-1)\in L^2.
\end{align}
For fixed $\delta>0$, we have
\begin{align}\label{4.10}
\rho_0^{\delta, \eta}\theta_0^{\delta, \eta}\in L^\infty,\ \  \frac{1}{\rho_0^{\delta, \eta}}\in L^\infty.
\end{align}
Therefore,
\begin{align*}
\nabla\theta_0^{\delta, \eta}=\frac{\nabla(\rho_0\theta_0)^{\delta, \eta}-\theta_0^{\delta, \eta}\nabla\rho_0^{\delta, \eta}}{\rho_0^{\delta, \eta}}\in L^2.
\end{align*}
This along with \eqref{4.77} and \eqref{4.8} implies that
\begin{align*}
\mu\Delta{\bf u}_0^{\delta, \eta}+(\mu+\lambda)\nabla\divv{\bf u}^{\delta, \eta}_0-\nabla P(\rho_0^{\delta, \eta}, \theta_0^{\delta, \eta})\in L^2.
\end{align*}

It remains to check the compatibility condition associated with the temperature equation. Using the same method as in \eqref{4.5}--\eqref{4.77}, \eqref{4.7}--\eqref{4.8}, and Lemma \ref{2.99}, we obtain that
\begin{align}\label{4.13}
\Delta(\rho_0\theta_0)^{\delta, \eta}\in L^2,\ \ \nabla\rho_0^{\delta, \eta}\in L^\infty\cap L^2.
\end{align}
From \eqref{4.10} and \eqref{4.13}, we deduce that
\begin{align}\label{4.14}
\Delta\theta_0^{\delta, \eta}=\frac{\Delta(\rho_0\theta_0)^{\delta, \eta}}{\rho_0^{\delta, \eta}}-\frac{2\nabla(\rho_0\theta_0)^{\delta, \eta}\cdot\nabla\rho_0^{\delta, \eta}}{(\rho_0^{\delta, \eta})^2}-\frac{(\rho_0\theta_0)^{\delta, \eta}\Delta\rho_0^{\delta, \eta}}{(\rho_0^{\delta, \eta})^2}+\frac{2(\rho_0\theta_0)^{\delta, \eta}|\nabla\rho_0^{\delta, \eta}|^2}{(\rho_0^{\delta, \eta})^3}\in L^2.
\end{align}
Moreover, since $\nabla{\bf u}_0\in L^2$, Lemma \ref{2.99} implies that, for fixed $\delta>0$,
\begin{align*}
\nabla{\bf u}_0^{\delta, \eta}=j_\delta*\nabla{\bf u}_0\in L^4.
\end{align*}
Then, we can obtain that
\begin{align}\label{4.15}
2\mu|\mathfrak{D}({\bf u}_0^{\delta, \eta})|^2+\lambda(\divv{\bf u}_0^{\delta, \eta})^2\in L^2.
\end{align}
Combining \eqref{4.14} and \eqref{4.15} yields
\begin{align*}
\kappa\Delta\theta^{\delta, \eta}_0+2\mu|\mathfrak{D}({\bf u}^{\delta, \eta}_0)|^2+\lambda(\divv{\bf u}^{\delta, \eta}_0)^2\in L^2.
\end{align*}
Then, it follows from the standard local existence results (see Lemma \ref{lemm2.1}) that there are a small time $T^*$ and a unique smooth solution $(\rho^{\delta,\eta}, {\bf u}^{\delta,\eta}, \theta^{\delta,\eta})$ to the Cauchy problem \eqref{1.1}--\eqref{far} with mollified initial data $(\rho_0^{\delta,\eta}, {\bf u}_0^{\delta, \eta}, \theta_0^{\delta, \eta})$ on $\mathbb{R}^3\times[0,T]$. The solution enjoys the regularity outlined in Lemma \ref{lemm2.1}.

{\bf Step 2. Global existence of approximate solutions.} Let $\delta, \eta$ satisfy \eqref{4.4}, and let $A_i(T)$ be as in \eqref{3.1}--\eqref{3.3} with $(\rho, \mathbf{u}, \theta)$ replaced by $(\rho^{\delta,\eta}, \mathbf{u}^{\delta,\eta}, \theta^{\delta,\eta})$. Since \eqref{3.5} holds at $t=0$, a continuity argument yields a positive time $T^* \in (0, T]$ such that \eqref{3.5} holds on $[0, T^*]$. Let
\begin{align}\label{4.17}
T^{**}\triangleq\sup\{T|\eqref{3.5}\ \text{holds}\}.
\end{align}
Obviously, $T^{**}\geq T^* > 0$. In fact, we ultimately obtain that
\begin{align}\label{4.18}
T^{**}=\infty.
\end{align}
Otherwise, $T^{**}<\infty$. Then, Proposition \ref{Proposition3.1} implies that \eqref{3.6} holds for all $0<T<T^{**}$. With the help of \eqref{3.5}, \eqref{3.7}, \eqref{111}, \eqref{3.77}, \eqref{3.777}, and \eqref{3.88}, one can proceed to show that for any $0<T<T^{**}$,
\begin{align}\label{4.19}
\|\rho^{\delta,\eta}-1\|_{L^2}^2+\mu\|\nabla{\bf u}^{\delta,\eta}\|_{L^2}^2+(2\mu+\lambda)\|\divv{\bf u}^{\delta,\eta}\|_{L^2}^2\le C,\ \ \inf\limits_{{\bf x}\in\mathbb{R}^3}\rho^{\delta, \eta}>0,\ \ \rho^{\delta, \eta}\in \mathbb{L}^p_{\mathcal{X}}.
\end{align}
Combining \eqref{4.19} with the local existence result (Lemma \ref{lemm2.1}), a continuity argument applied to the a priori estimate \eqref{3.6} yields some $T^{***} > T^{**}$ such that \eqref{3.5} holds at $T = T^{***}$. This directly contradicts \eqref{4.17}. As a result, \eqref{4.18} holds, and $(\rho^{\delta,\eta}, {\bf u}^{\delta,\eta},\theta^{\delta,\eta})$ is indeed a global smooth solution of \eqref{2.2.1}--\eqref{2.2.3} with mollified initial data $(\rho_0^{\delta,\eta}, {\bf u}^{\delta, \eta}_0, \theta_0^{\delta,\eta})$ on $\mathbb{R}^3\times[0,T]$ for all $T>0$.

{\bf Step 3. Compactness arguments and passage to the limit $(\delta,\eta\rightarrow 0)$.} As in the compactness arguments of \cite{HL}, we note that for any $T>0$, the approximate solutions $(\rho^{\delta, \eta}, {\bf u}^{\delta, \eta}, \theta^{\delta, \eta})$ satisfy $\delta, \eta$-independent estimates \eqref{3.6} and \eqref{3.7} on $[0,T]$, we can get the strong convergence of a subsequence of $(\rho^{\delta, \eta}, {\bf u}^{\delta, \eta}, \theta^{\delta, \eta})$ to $(\rho, {\bf u}, \theta)$ via the Aubin--Lions lemma and the regularity of the {\it effective flux}. Compactness arguments yield that the limit $(\rho, {\bf u}, \theta)$ is a solution to \eqref{1.1}--\eqref{far} satisfying \eqref{1.16}--\eqref{1.20}.
The weighted \(L^\infty\) estimate for the velocity gradient retains the spatial pressure estimate from your original argument. Its justification must come from your earlier density regularity results.

{\bf Step 4. Global uniqueness of limit solutions.} From \eqref{3.777}, it follows that for any $k_0>0$, there exists a positive time $T_0$ such that
\begin{align}\label{4.20}
\int_0^{T_0}\|\nabla{\bf u}(t)\|_{L^\infty}\mathrm{d}t\le k_0.
\end{align}
Define the flow map $\mathbf{X}$ associated with $\mathbf{u}$ by
\begin{align}\label{X}
\mathbf{X}(t, \mathbf{y}) = \mathbf{y} + \int_0^t \mathbf{u}(s, \mathbf{X}(s, \mathbf{y})) \, \mathrm{d}s,
\end{align}
which tracks the position at time $t$ of the particle initially at $\mathbf{y}$. Using this map, any $f(t, \mathbf{x})$ is rewritten in Lagrangian coordinates as
\begin{align*}
\bar{f}(t, \mathbf{y})= f(t, \mathbf{X}(t, \mathbf{y})).
\end{align*}
In what follows, we set $J\triangleq\text{det}(D{\bf X})$ and $A\triangleq (D{\bf X})^{-1}$. Then, by the chain rule, we obtain that
\begin{align*}
D_{x}f=D_{y}\bar{f}\cdot A.
\end{align*}
Second, we notice that, in Lagrangian coordinates, operator $\mathcal{L}$ reads
\begin{align*}
 \bar{\mathcal{L}}\bar{\bf u}\triangleq\divv\left(adj(D{\bf X})\left\{\mu((D\bar{\bf u})A+A^{\top}(D{\bar{\bf u}})^{\top})+\lambda\divv_A\bar{\bf u}\mathbb{I}\right\}\right),
\end{align*}
where we define $\divv_{A}\bar{\bf u}=\operatorname{tr}(D\bar{\bf u}A)$.
 We then recast the system in Lagrangian coordinates
\begin{align}\label{2.2.2.2}
\begin{cases}
J\bar\rho=\rho_0,\\
\rho_0\partial_t\bar{\bf u}=\bar{\mathcal{L}}\bar{\bf u}-\divv\left(adj(D{\bf X})P(\bar\rho,\bar\theta)\right),\\
\frac{R}{\gamma-1}\rho_0\bar\theta_t+R\rho_0\bar\theta\divv_A{\bar{\bf u}}=\divv\left(adj(D{\bf X})\kappa\nabla\bar\theta\cdot A\right)+J\big(\frac{\mu}{2}|D\bar{\bf u}A+A^{\top}(D{\bar{\bf u}})^{\top}|^2+\lambda(\divv_A{\bar{\bf u}})^2\big).
\end{cases}
\end{align}
Specifically, let $(\rho_0^i, \mathbf{u}_0^i, \theta_0^i)$ ($i=1,2$) be initial data satisfying the hypotheses of Theorem \ref{1mainth}. To simplify the subsequent analysis, we assume $\rho_0^1 = \rho_0^2 = \rho_0$, where the initial density satisfies $\rho_0 \in \mathbb{L}^p_{\mathcal{X}}$.

Let $(\rho^i, \mathbf{u}^i, \theta^i)$ ($i=1,2$) be solutions to \eqref{1.1}--\eqref{far} on $[0,T]$, satisfying Theorem \ref{1mainth} with initial data $(\rho_0, \mathbf{u}_0^i, \theta_0^i)$. Thus, for any $k_0>0$, there exists $T_0>0$ such that
\begin{align}
\int_0^{T_0}\|\nabla{\bf u}^1(t)\|_{L^\infty}\mathrm{d}t\le k_0,\ \  \int_0^{T_0}\|\nabla{\bf u}^2(t)\|_{L^\infty}\mathrm{d}t\le k_0.
\end{align}
For $i=1,2$, let $\mathbf{X}^i$ denote the flow map associated with the velocity field $\mathbf{u}^i$. Define $J_i \triangleq \det(D_y \mathbf{X}^i)$ and $A_i \triangleq (D_y \mathbf{X}^i)^{-1}$. Let $\delta \bar{\mathbf{u}} = \bar{\mathbf{u}}^1 - \bar{\mathbf{u}}^2$, with analogous notation adopted for all other corresponding quantities. Subtracting the equations satisfied by $\bar{\mathbf{u}}^1$ and $\bar{\mathbf{u}}^2$, we find that $\delta \bar{\mathbf{u}}$ satisfies
\begin{align}\label{5.5.1}
\rho_0\partial_t\delta\bar{\bf u}+\mathcal{L}\delta\bar{\bf u}&=(\mathcal{L}-\bar{\mathcal{L}^1})\delta\bar{\bf u}+(\mathcal{L}^1-\mathcal{L}^2)\bar{\bf u}^2-\divv(\delta \text{adj}P({J_1}^{-1}\rho_0,\bar\theta^1))\notag\\
&\quad-\divv\left(\text{adj}D_y{\bf X}^2(P({J_1}^{-1}\rho_0,\bar\theta^1)-P({J_2}^{-1}\rho_0,\bar\theta^2))\right),
\end{align}
where we have set $\delta\text{adj}\triangleq \text{adj}D{\bf X}^1-\text{adj}D{\bf X}^2$.

Multiplying \eqref{5.5.1} by $\delta\bar{\bf u}$ and integrating the resulting equality over $\mathbb{R}^3$, one gets that
\begin{align*}
&\f12\frac{\mathrm{d}}{\mathrm{d}t}\int \rho_0|\delta\bar{\bf u}|^2\mathrm{d}{\bf x}+\mu\int|\nabla\delta\bar{\bf u}|^2\mathrm{d}{\bf x}+(\mu+\lambda)\int(\divv\delta(\bar{\bf u}))^2\mathrm{d}{\bf x}\notag\\&=\int(\mathcal{L}-\bar{\mathcal{L}^1})\delta\bar{\bf u}\cdot\delta\bar{\bf u}\mathrm{d}{\bf x}+\int(\mathcal{L}^1-\mathcal{L}^2)\bar{\bf u}^2\cdot\delta\bar{\bf u}\mathrm{d}{\bf x}-\int\divv(\delta \text{adj}P({J_1}^{-1}\rho_0,\bar\theta^1))\cdot\delta\bar{\bf u}\mathrm{d}{\bf x}\notag\\
&\quad-\int\divv(\text{adj}D_y{\bf X}^2(P({J_1}^{-1}\rho_0,\bar\theta^1)-P({J_2}^{-1}\rho_0,\bar\theta^2))\cdot\delta\bar{\bf u}\mathrm{d}{\bf x}\notag\\
&\le Ck_0\|\nabla\delta\bar{\bf u}\|_{L^2}^2+C\|\text{adj}D_y{\bf X}^1-\text{adj}D_y{\bf X}^2\|_{L^2}\|\nabla\bar{\bf u}^2\|_{L^\infty}\|\nabla\delta\bar{\bf u}\|_{L^2}+C\|\rho_0\delta\bar\theta\|_{L^2}\|\nabla\delta\bar{\bf u}\|_{L^2}\notag\\
&\quad+C\|\text{adj}D_y{\bf X}^1-\text{adj}D_y{\bf X}^2\|_{L^2}\|\nabla\delta\bar{\bf u}\|_{L^2}\|\bar\theta^1\|_{L^\infty}+C\|\frac{1}{J_1}-\frac{1}{J_2}\|_{L^2}\|\bar\theta^1\|_{L^\infty}\|\nabla\delta\bar{\bf u}\|_{L^2}\notag\\
&\le Ck_0\|\nabla\delta\bar{\bf u}\|_{L^2}^2+Ct(\|\nabla\bar{\bf u}^2\|_{L^\infty}^2+\|\bar\theta^1\|_{L^{\infty}}^2)\int_0^t\|\nabla\delta\bar{\bf u}(t')\|_{L^2}^2\mathrm{d}t'+C\|\rho_0\delta\bar\theta\|_{L^2}^2.
\end{align*}
By choosing $k_0$ sufficiently small, we obtain that
\begin{align}\label{444}
&\frac{\mathrm{d}}{\mathrm{d}t}\int \rho_0|\delta\bar{\bf u}|^2\mathrm{d}{\bf x}+\mu\int|\nabla\delta\bar{\bf u}|^2\mathrm{d}{\bf x}\notag\\&\le  Ct(\|\nabla\bar{\bf u}^2\|_{L^\infty}^2+\|\bar\theta^1\|_{L^{\infty}}^2
)\int_0^t\|\nabla\delta\bar{\bf u}(t')\|_{L^2}^2\mathrm{d}t'+C\|\rho_0\delta\bar\theta\|_{L^2}^2.
\end{align}
To prove the uniqueness, it suffices to show
\begin{align*}
\int_0^{T_0}t(\|\nabla\bar{\bf u}^2\|^2_{L^{\infty}}+\|\bar\theta^1\|^2_{L^{\infty}})\mathrm{d}t<\infty.
\end{align*}
Recall that
\begin{align*}
(\nabla{\bf u}^2)^{ij}&=-\frac{1}{2\mu+\lambda}\mathcal{R}^i\mathcal{R}^j(-\Delta)^{-1}\divv(\rho^2\dot{\bf u}^2)+\frac{1}{\mu}\varepsilon_{jkl}\mathcal{R}^i\mathcal{R}^k\left((-\Delta)^{-1}\curl(\rho^2\dot{\bf u}^2)\right)^l+\frac{R}{2\mu+\lambda}\mathcal{R}^i\mathcal{R}^j(\rho^2\theta^2-1)\notag\\
&=\tilde{\bf u}^2+{\bf u}^2_{\theta}.
\end{align*}
In view of \eqref{1.25}, \eqref{2.1}, \eqref{u1}, \eqref{3.90}, and \eqref{3.777}, one sees that
\begin{align}\label{4.23}
&\int_0^{T_0}t\|\nabla{\bf u}^2\|^2_{L^{\infty}}\mathrm{d}t\notag\\&\le C\int_0^{T_0}t\|\sqrt{\rho^2}\dot{\bf u}^2\|_{L^2}\|\nabla\dot{\bf u}^2\|_{L^2}\mathrm{d}t+C\int_0^{T_0}t\|\nabla\theta^2\|_{L^2}\|\nabla^2\theta^2\|_{L^2}\mathrm{d}t+C\notag\\
&\le C\int_0^{T_0}t\|\sqrt{\rho^2}\dot{\bf u}^2\|_{L^2}^2\mathrm{d}t+C\int_0^{T_0}\|\nabla\dot{\bf u}^2\|_{L^2}^2\mathrm{d}t+C\int_0^{T_0}t\|\nabla\theta^2\|_{L^2}^2\mathrm{d}t+C\int_0^{T_0}\|\nabla^2\theta^2\|_{L^2}^2\mathrm{d}t+C\notag\\
&\le C\int_0^{\sigma(T_0)}\sigma\|\sqrt{\rho^2}\dot{\bf u}^2\|_{L^2}^2\mathrm{d}t+C\int^{T_0}_{\sigma(T_0)}t\sigma\|\sqrt{\rho^2}\dot{\bf u}^2\|_{L^2}^2\mathrm{d}t+C\int_0^{\sigma(T_0)}\sigma\|\nabla\dot{\bf u}^2\|_{L^2}^2\mathrm{d}t+C\int^{T_0}_{\sigma(T_0)}t\sigma\|\nabla\dot{\bf u}^2\|_{L^2}^2\mathrm{d}t\notag\\
&\quad +C\int_0^{\sigma(T_0)}\sigma\|\nabla\theta^2\|_{L^2}^2\mathrm{d}t+C\int^{T_0}_{\sigma(T_0)}t\sigma\|\nabla\theta^2\|_{L^2}^2\mathrm{d}t+C\left(\sup_{0\le t\le \sigma(T_0)}(\sigma\|\sqrt{\rho^2}\dot{\bf u}^2\|_{L^2}^2)\right)^{\f12}\int_0^{\sigma(T_0)}\|\sqrt{\rho^2}\dot{\bf u}^2\|_{L^2}^2\mathrm{d}t\notag\\
&\quad +C\left(\sup_{\sigma(T_0)\le t\le T_0}(\sigma\|\sqrt{\rho^2}\dot{\bf u}^2\|_{L^2}^2)\right)^{\f12}\int^{T_0}_{\sigma(T_0)}\|\sqrt{\rho^2}\dot{\bf u}^2\|_{L^2}^2\mathrm{d}t+C\left(\sup_{0\le t\le \sigma(T_0)}(\sigma\|\nabla\theta^2\|_{L^2}^2)\right)^{\f12}\int_0^{\sigma(T_0)}\|\nabla\theta^2\|_{L^2}^2\mathrm{d}t\notag\\
&\quad+C\left(\sup_{\sigma(T_0)\le t\le T_0}(\sigma\|\nabla\theta^2\|_{L^2}^2)\right)^{\f12}\int_0^{\sigma(T_0)}
\|\nabla\theta^2\|_{L^2}^2\mathrm{d}t+\frac{C}{2\mu+\lambda}
\int_0^{\sigma(T_0)}\sigma\|\rho^2-1\|_{L^4}^4\mathrm{d}t\notag\\
&\quad+\frac{C}{2\mu+\lambda}\int^{T_0}_{\sigma(T_0)}t\sigma\|\rho^2-1
\|_{L^4}^4\mathrm{d}t+C\int_0^{T_0}C_0^{\f16}t\mathrm{d}t+C
\le C(T_0,C_0) <\infty.
\end{align}
Similarly, we can get that
\begin{align}\label{wendu}
\int_0^{T_0}t(\|\bar\theta^1\|_{L^{\infty}}^2+\|\bar\theta^2\|_{L^{\infty}}^2)\mathrm{d}t< \infty.
\end{align}
To absorb the temperature term in \eqref{444}, we employ a carefully chosen test function that enables us to control $\|\sqrt\rho_0\delta\bar\theta\|_{L^2}$ through the heat-conduction term.

Let $\phi\in H^1(\mathbb R^3)$ solve
\begin{align}
\rho_0\phi-\operatorname{div}
\left(J_1A_1A_1^\top\nabla\phi\right)
=\rho_0\delta\bar\theta,
\label{un}
\end{align}
where we have used $J_iA_iA_i^\top
=\operatorname{adj}(D_y\mathbf X^i)A_i^\top$.
Multiplying \eqref{un} by $\phi$ gives
\begin{align}\label{ja1}
\int\left(\rho_0\phi^2
+J_1|A_1^\top\nabla\phi|^2\right)\mathrm{d}{\bf y}
\le \|\sqrt{\rho_0}\delta\bar\theta\|_2^2.
\end{align}
By Lemma \ref{lem4.1} and choosing $k_0$ enough small, one sees that
\begin{align}\label{jaa}
\|J_1A_1A_1^\top-\mathbb I\|_{L^\infty}&=\|(J_1-1)A_1A_1^\top+(A_1-\mathbb{I})A_1^\top+(A_1^\top-\mathbb{I})\|_{L^\infty}\notag\\
&\le \|J_1-\mathbb{I}\|_{L^\infty}\|A_1\|_{L^\infty}^2+(\|A_1\|_{L^\infty}+1)\|A_1-\mathbb{I}\|_{L^\infty}\notag\\
&\le Ck_0\le \f12,
\end{align}
which implies
\begin{align*}
J_1|A_1^\top\nabla\phi|^2
&=\nabla\phi\cdot(J_1A_1A_1^\top)\nabla\phi\\
&=|\nabla\phi|^2
+\nabla\phi\cdot(J_1A_1A_1^\top-\mathbb I)\nabla\phi\\
&\ge
\left(1-\|J_1A_1A_1^\top-\mathbb I\|_{L^\infty}\right)
|\nabla\phi|^2
\ge\frac12|\nabla\phi|^2.
\end{align*}
Hence, we have
\begin{align}\label{wdw}
\|\phi\|_{L^6}\le C\|\nabla\phi\|_{L^2}
\le C\left(\int
J_1|A_1^\top\nabla\phi|^2\mathrm{d}{\bf y}\right)^\f12\le C\left(
\int\left(\rho_0\phi^2
+J_1|A_1^\top\nabla\phi|^2\right)\mathrm{d}{\bf y}
\right)^{1/2}.
\end{align}
Next, rewriting \eqref{un} as
\begin{align}\label{phi66}
-\Delta\phi
=\rho_0(\delta\bar\theta-\phi)
+\operatorname{div}\left(
(J_1A_1A_1^\top-\mathbb I)\nabla\phi
\right),
\end{align}
the elliptic estimate for the Laplacian, \eqref{ja1}, and \eqref{jaa} give
\begin{align*}
\|\nabla\phi\|_6
&\le C\|\rho_0(\delta\bar\theta-\phi)\|_2
+\f12\|\nabla\phi\|_6\\
&\le C\left(
\|\sqrt{\rho_0}\delta\bar\theta\|_2
+\|\sqrt{\rho_0}\phi\|_2
\right)+\f12\|\nabla\phi\|_6\\
&\le C\|\sqrt{\rho_0}\delta\bar\theta\|_2
+\f12\|\nabla\phi\|_6.
\end{align*}
Thus, we obtain that
\begin{align}\label{phi6}
\|\nabla\phi\|_6
\le C\|\sqrt{\rho_0}\delta\bar\theta\|_2.
\end{align}

Subtracting the equations satisfied by $\bar{\theta}^1$
and $\bar{\theta}^2$, testing the resulting equation
with $\phi$, and using \eqref{un}, we have
\begin{align}
&\frac{R}{2(\gamma-1)}\frac{\mathrm d}{\mathrm dt}
\int\left(
\rho_0\phi^2+J_1|A_1^\top\nabla\phi|^2
\right)\mathrm d{\bf y}
+\kappa\|\sqrt{\rho_0}\delta\bar\theta\|_2^2
\notag\\
&=\frac{R}{\gamma-1}
\int\rho_0\partial_t\delta\bar\theta\,\phi\,
\mathrm d{\bf y}
+\kappa\int J_1A_1A_1^\top
\nabla\delta\bar\theta\cdot\nabla\phi\,
\mathrm d{\bf y}
\notag\\
&\quad
-\frac{R}{2(\gamma-1)}
\int\partial_t(J_1A_1A_1^\top)
\nabla\phi\cdot\nabla\phi\,\mathrm d{\bf y}
+\kappa\int\rho_0\delta\bar\theta\,\phi\,
\mathrm d{\bf y}
\notag\\
&=-\kappa\int
\left(J_1A_1A_1^\top-J_2A_2A_2^\top\right)
\nabla\bar\theta^2\cdot\nabla\phi\,
\mathrm d{\bf y}
-R\int\rho_0\delta\bar\theta\,
\operatorname{div}_{A_1}\bar{\mathbf u}^{\,1}
\,\phi\,\mathrm d{\bf y}
\notag\\&\quad-R\int\rho_0\bar\theta^2
\operatorname{div}_{A_1}\delta\bar{\mathbf u}
\,\phi\,\mathrm d{\bf y}
-R\int\rho_0\bar\theta^2
\operatorname{tr}\left(
D\bar{\mathbf u}^{\,2}\delta A
\right)\phi\,\mathrm d{\bf y}
\notag\\
&\quad
+\frac{\mu}{2}\int\left[
J_1\left|
D\bar{\mathbf u}^{\,1}A_1
+A_1^\top(D\bar{\mathbf u}^{\,1})^\top
\right|^2
-J_2\left|
D\bar{\mathbf u}^{\,2}A_2
+A_2^\top(D\bar{\mathbf u}^{\,2})^\top
\right|^2
\right]\phi\,\mathrm d{\bf y}
\notag\\
&\quad
+\lambda\int\left[
J_1\left(
\operatorname{div}_{A_1}\bar{\mathbf u}^{\,1}
\right)^2
-J_2\left(
\operatorname{div}_{A_2}\bar{\mathbf u}^{\,2}
\right)^2
\right]\phi\,\mathrm d{\bf y}
\notag\\
&\quad
-\frac{R}{2(\gamma-1)}
\int\partial_t(J_1A_1A_1^\top)
\nabla\phi\cdot\nabla\phi\,\mathrm d{\bf y}
+\kappa\int\rho_0\delta\bar\theta\,\phi\,
\mathrm d{\bf y}\triangleq \sum_{i=1}^8\mathcal{F}_i.
\end{align}

By \eqref{3.6}, \eqref{3.8}, \eqref{phi6}, \eqref{un}, Sobolev's inequality, and Young's inequality, we derive that
\begin{align*}
|\mathcal{F}_1|&\le \kappa\left|\int
\left(J_1A_1A_1^\top-J_2A_2A_2^\top\right)
\nabla\bar\theta^2\cdot\nabla\phi\mathrm{d}{\bf y}\right|\notag\\
&\le C(\|J_1-J_2\|_{L^2}+\|A_1-A_2\|_{L^2})\|\nabla\bar\theta^2\|_{L^3}\|\nabla\phi\|_{L^6}
\notag\\
&\le
\frac{\kappa}{6}\|\sqrt{\rho_0}\delta\bar\theta\|_2^2
+Ct\|\nabla\bar\theta^2\|_3^2
\int_0^t\|\nabla \delta\bar{\mathbf u}(s)\|_2^2\mathrm{d}s,\notag\\
|\mathcal{F}_2|&\le C\|\rho_0\delta\bar\theta\|_{L^2}\|\nabla\bar{\bf u}^1\|_{L^3}\|\phi\|_{L^6}\notag\\
&\le\frac{\kappa}{6}\|\sqrt\rho_0\delta\bar\theta\|_{L^2}^2+C\|\nabla\bar{\bf u}^1\|_{L^3}^2\|\phi\|_{L^6}^2\notag\\
&\le \frac{\kappa}{6}\|\sqrt\rho_0\delta\bar\theta\|_{L^2}^2+C(1+\|\nabla\bar{\bf u}^1\|_{L^6}^2)\|\phi\|_{L^6}^2,\notag\\
|\mathcal{F}_3|&=\left|R\int\delta{\bf u}\cdot\nabla\phi\mathrm{d}{\bf y}-R\int \operatorname{tr}(D\delta\bar{\bf u}(\rho_0A_1-\mathbb{I}))\phi\mathrm{d}{\bf y}-R\int\rho_0(\bar\theta^2-1)\divv_{A_1}\delta\bar{\bf u}\phi\mathrm{d}{\bf y}\right|\notag\\
&\le C\|\delta\bar{\bf u}\|_{L^2}\|\nabla\phi\|_{L^2}+C\|\nabla\delta\bar{\bf u}\|_{L^2}(1+\|\bar\theta^2-1\|_{L^3})\|\phi\|_{L^6}\notag\\
&\le \frac{\mu}{4}\|\nabla\delta\bar{\bf u}\|_{L^2}^2+C\|\sqrt\rho_0\delta\bar{\bf u}\|_{L^2}^2+C(1+\|\nabla\bar\theta^2\|_{L^2}^2)\|\nabla\phi\|_{L^2}^2,\notag\\
|\mathcal{F}_4|&\le C\|\delta A\|_{L^2}\|\nabla\bar{\bf u}^2\|_{L^3}\|\phi\|_{L^6}+C\|\delta A\|_{L^2}\|\nabla\bar\theta^2\|_{L^2}\|\nabla\bar{\bf u}^2\|_{L^3}\|\phi\|_{L^\infty}\notag\\
&\le \frac{\kappa}{6}\|\sqrt\rho_0\delta\bar\theta\|_{L^2}^2+C(1+\|\nabla\bar\theta^2\|_{L^2}^2+\|\nabla\bar{\bf u}^2\|_{L^6}^2)\left(\|\phi\|_{L^6}^2+\int_0^t\|\nabla\delta\bar{\bf u}(s)\|_{L^2}^2\mathrm{d}s\right),\notag\\
|\mathcal{F}_5|+|\mathcal{F}_6|&\le C \int(|\nabla\bar{\bf u}^1|+|\nabla\bar{\bf u}^2|)(|\nabla\delta\bar{\bf u}|+|\nabla\bar{\bf u}^2||\delta A|)|\phi|\mathrm{d}{\bf y}\notag\\
&\le C\left(\|\nabla\delta\bar{\bf u}\|_{L^2}+(\|\delta A\|_{L^2}+\|\delta J\|_{L^2})(\|\nabla\bar{\bf u}^1\|_{L^4}^2+\|\nabla\bar{\bf u}^2\|_{L^4}^2)\right)\|\phi\|_{L^\infty}\notag\\
&\le  C\left(\|\nabla\delta\bar{\bf u}\|_{L^2}+\left(\int_0^t\|\nabla\delta\bar{\bf u}(s)\|_{L^2}\mathrm{d}s\right)(1+\|\nabla\bar{\bf u}^1\|_{L^6}^2+\|\nabla\bar{\bf u}^2\|_{L^6}^2)\right)\|\phi\|_{L^\infty},\notag\\
|\mathcal{F}_7|&\le C\|\nabla\bar{\bf u}^1\|_{L^\infty}\|\nabla\phi\|_{L^2}^2,\notag\\
|\mathcal{F}_8|&=\kappa\left|\int (\rho_0\phi^2+J_1|A_1^\top\nabla\phi|^2)\mathrm{d}{\bf y}\right|,
\end{align*}
where we have used the following identities
\begin{gather*}
 \rho_0\divv_{A_1}\delta\bar{\bf u}=\operatorname{tr}(D\delta\bar{\bf u}\rho_0A_1)=\operatorname{tr}(D\delta\bar{\bf u}(\mathbb{I}+(\rho_0A_1-\mathbb{I})))=\divv\delta\bar{\bf u}+\operatorname{tr}(D\delta\bar{\bf u}(\rho_0A_1-\mathbb{I})),\notag\\
\bar\theta^2=1+(\bar\theta^2-1),\\
\partial_t A_1=-A_1 D\bar{\bf u}^1 A_1,\ \ \partial_t J_1=J_1\divv_{A_1}\bar{\bf u}^1.
\end{gather*}
Combining \eqref{wdw} and \eqref{phi6}, we have
\begin{align}\label{LLL}
&\frac{R}{2(\gamma-1)}\frac{\mathrm{d}}{\mathrm{d}t}
\int\left(\rho_0\phi^2
+J_1|A_1^\top\nabla_y\phi|^2\right)\mathrm{d}{\bf y}
+\frac{\kappa}{2}
\|\sqrt{\rho_0}\delta\bar\theta\|_2^2
\notag\\
&\le
\frac{\mu}{4}\|\nabla\delta\bar{\mathbf u}\|_2^2
+C\left(
1+\|\nabla\bar{\mathbf u}^{\,1}\|_\infty
+\|\nabla\bar{\mathbf u}^{1}\|_6^2+\|\nabla\bar{\mathbf u}^{2}\|_6^2
+\|\nabla\bar\theta^2\|_2^2
+t\|\nabla\bar\theta^2\|_3^2
\right)
\notag\\
&\quad\times\left(
\|\sqrt{\rho_0}\delta\bar{\mathbf u}\|_2^2
+\int\left(\rho_0\phi^2
+J_1|A_1^\top\nabla_y\phi|^2\right)\mathrm{d}{\bf y}
+\int_0^t\|D\delta\bar{\mathbf u}(s)\|_2^2\mathrm{d}{s}
\right).
\end{align}

Due to \eqref{3.6}, we get
\begin{align*}
\int_0^{T_0}t\|\nabla\theta^2\|_3^2\mathrm{d}t
&\le C
\left(\int_0^{T_0}\|\nabla\theta^2\|_2^2\mathrm{d}t\right)^{1/2}
\left(\int_0^{T_0}t^2
\|\nabla^2\theta^2\|_2^2\mathrm{d}t\right)^{1/2}
<\infty,
\end{align*}
which implies
\begin{align*}
\int_0^{T_0}t\|\nabla\bar\theta^2\|_3^2\mathrm{d}t<\infty.
\end{align*}

Define
\begin{align*}
E_1(t)
&=\|\sqrt{\rho_0}\delta\bar{\mathbf u}\|_2^2
+\frac{LR}{2(\gamma-1)}
\int\left(
\rho_0\phi^2+J_1|A_1^\top\nabla_y\phi|^2
\right)\mathrm{d}{\bf y}+\frac{\mu}{4L}
\int_0^t\|\nabla\delta\bar{\mathbf u}(s)\|_2^2\mathrm{d}s.
\end{align*}
Multiplying \eqref{LLL} by a sufficiently large constant $L$ and adding it to \eqref{444}, we obtain
\begin{align*}
&E_1'(t)
+\frac{\mu}{2}\|\nabla\delta\bar{\mathbf u}\|_2^2
+\frac{L\kappa}{4}
\|\sqrt{\rho_0}\delta\bar\theta\|_2^2
\notag\\
&\quad\le C\Big(
1+\|\nabla\bar{\mathbf u}^{\,1}\|_\infty
+\|\nabla\bar{\mathbf u}^{1}\|_6^2+\|\nabla\bar{\mathbf u}^{2}\|_6^2
+\|\nabla\bar\theta^2\|_2^2
+t\|\nabla\bar\theta^2\|_3^2
+t\left(
\|\nabla\bar{\mathbf u}^{\,2}\|_\infty^2
+\|\bar\theta^1\|_\infty^2
\right)\Big)E_1(t).
\end{align*}
By \eqref{2.5}, \eqref{3.6}, \eqref{4.23}, \eqref{wendu}, and Gronwall's inequality, one has that
\begin{align}\label{e11}
E_1(t)\le E_1(0)\exp\left\{C\right\}=0,
\qquad 0\le t\le T_0.
\end{align}
Since $E_1(0)=0$, we have uniqueness for the velocity on $[0, T_0]$. We then get $J_1=J_2$, $A_1=A_2$, and $X_1=X_2$ for all $t\in [0, T_0]$,  which together with $\eqref{2.2.2.2}_1$ implies $\rho^1=\rho^2$ on $[0, T_0]$.
Finally, for simplicity, we return to Eulerian coordinates to prove the uniqueness of temperature. Let ${\bf u}={\bf u}_1={\bf u}_2$ and $\rho=\rho_1=\rho_2$. Then it follows from $\eqref{2.2.1}_3$ that
\begin{align}\label{5.17}
\frac{R}{\gamma-1}\big(\rho\partial_t(\delta\theta)+\rho{\bf u}\cdot\nabla(\delta\theta)\big)-\kappa\Delta(\delta\theta)=-R\rho(\delta\theta)\divv{\bf u}.
\end{align}
Next, multiplying \eqref{5.17} by $\delta\theta$ and integrating the resulting equality over $\mathbb{R}^3$ leads to
\begin{align*}
\frac{\mathrm{d}}{\mathrm{d}t}\|\sqrt\rho(\delta\theta)\|_{L^2}^2+\kappa\|\nabla(\delta\theta)\|_{L^2}^2\le C\|\sqrt\rho(\delta\theta)\|_{L^2}^2\|\nabla{\bf u}\|_{L^\infty}.
\end{align*}
We then define
\begin{align*}
E_2(t)=\|\sqrt\rho(\delta\theta)\|_{L^2}^2+\int_0^{t}\|\nabla(\delta\theta)(s)\|_{L^2}^2\mathrm{d}s,
\end{align*}
and proceeding exactly as \eqref{e11}, we arrive at
\begin{align*}
E_2(t)\le E_2(0)\exp\left\{C\int_0^{T_0}\|\nabla{\bf u}\|_{L^\infty}\mathrm{d}t\right\}=0.
\end{align*}
Therefore, $\theta_1({\bf x},t)=\theta_2({\bf x}, t)$ for all $t\in [0, T_0]$. A standard continuation argument then yields uniqueness on $[0,T]$ for any finite $T>0$. \hfill $\square$

The following lemma is proven in \cite[Lemma A.3]{Dan}, which is a fundamental result in the theory of Lagrangian flows.
\begin{Lemma}\label{lem4.1}
Let the velocity field $u$ satisfy $\nabla{\bf u}\in L^1([0, T_0]; L^\infty)$, and let ${\bf X}(t,\cdot)$ denote the associated Lagrangian flow map defined by \eqref{X}. Assume that the condition \eqref{4.20} holds with $k_0<1$. Then there exists a constant $C>0$ depending only on $k_0$ such that the following estimates hold for all $t\in[0,T_0]$:
\begin{align*}
\|\mathrm{Id}-\mathrm{adj}D{\bf X}(t)\|_{L^\infty}\le C\int_0^{T_0}\|D\bar{\bf u}\|_{L^\infty}\mathrm{d}t,\notag\\
\|\mathrm{Id}-A(t)\|_{L^\infty}\le C\int_0^{T_0}\|D\bar{\bf u}\|_{L^\infty}\mathrm{d}t,\notag\\
\|J^{\pm 1}(t)-1\|_{L^\infty}\le C\int_0^{T_0}\|D\bar{\bf u}\|_{L^\infty}\mathrm{d}t.
\end{align*}
\end{Lemma}

For the uniqueness argument, we need difference estimates for the flow maps induced by two velocity fields. These are provided by the next lemma, which is adapted from \cite[Lemma 4.4]{DFP}.
\begin{Lemma}
Let the velocity field u satisfy $\nabla{\bf u}\in L^1([0, T_0]; L^\infty)$, and let ${\bf X}(t,\cdot)$ denote the associated Lagrangian flow map defined by \eqref{X}. Assume that condition \eqref{4.20} holds with $k_0<1$. Then there exists a constant $C>0$, depending only on $k_0$,  such that the following estimates hold for all $t\in[0,T_0]$:
\begin{gather*}
\|\mathrm{adj} D{\bf X}_1(t)-\mathrm{adj} D{\bf X}_2(t)\|_{L^p}\le C\int_0^t\|\nabla(\delta\bar{\bf u}(\tau))\|_{L^p}\mathrm{d}\tau,\notag\\
\|A_1(t)-A_2(t)\|_{L^p}\le C\int_0^t\|\nabla(\delta\bar{\bf u}(\tau))\|_{L^p}\mathrm{d}\tau,\notag\\
\|J_1^{\pm 1}(t)-J_2^{\pm 1}(t)\|_{L^p}\le C\int_0^t\|\nabla(\delta\bar{\bf u}(\tau))\|_{L^p}\mathrm{d}\tau.
\end{gather*}
\end{Lemma}

\section{Proof of Theorem \ref{2mainth}}\label{sec6}
This section focuses on proving the incompressible limit of \eqref{1.1}--\eqref{far} as the bulk viscosity tends to infinity. For this purpose, let $(\rho^{\lambda}, {\bf u}^{\lambda}, \theta^{\lambda})$ be the solution family to the following system
\begin{align}\label{5.1}
\begin{cases}
\partial_t\rho^{\lambda}+\divv(\rho^{\lambda}{\bf u}^{\lambda})=0,\\
\rho^{\lambda}(\partial_t{\bf u}^{\lambda}+{\bf u}^{\lambda}\cdot\nabla{\bf u}^{\lambda})-\nabla G^{\lambda}-\mu\Delta{\bf u}^{\lambda}=-\frac{\mu}{2\mu+\lambda}\nabla G^{\lambda}-\frac{\mu}{2\mu+\lambda}\nabla P(\rho^{\lambda},\theta^{\lambda}),\\
(\rho^\lambda E^\lambda)_t+\divv(\rho^\lambda E^\lambda{\bf u}^\lambda)-\Delta\left(\kappa\theta^\lambda+\f12\mu|{\bf u}^\lambda|^2\right)-\divv(\mu{\bf u}^\lambda\cdot\nabla{\bf u}^\lambda)-\frac{\lambda}{2\mu+\lambda}\nabla G^\lambda\cdot{\bf u}^\lambda\\
 \ \ \ \ \ \ \ \ \ \ \ =-\frac{2\mu}{2\mu+\lambda}\divv(P(\rho^\lambda,\theta^\lambda){\bf u}^\lambda)-\frac{\lambda R}{2\mu+\lambda}\divv{\bf u}^\lambda+\frac{\lambda}{2\mu+\lambda}G^\lambda\divv{\bf u}^\lambda,
\end{cases}
\end{align}
with $(\rho_0,{\bf u}_0,\theta_0)$ satisfying \eqref{1.9}, \eqref{1.14}, and $\divv{\bf u}_0=0$. Applying \eqref{3.6} and \eqref{3.7} and employing Aubin-Lions lemma, we see that there is a subsequence ${(\rho^{\lambda_k},{\bf u}^{\lambda_k},\theta^{\lambda_k})}$ such that
\begin{equation*}
{\bf u}^{\lambda_k}\rightarrow{\bf v},\  \theta^{\lambda_k}\rightarrow\vartheta \ {\text {strongly in}} \ L^2_{\loc}((0, \infty)\times\mathbb{R}^3),
\end{equation*}
\begin{equation*}
\rho^{\lambda_k}-\tilde\rho\rightarrow \varrho-\tilde\rho\ \text{weakly in}\ L_{\loc}^2((0, \infty)\times\mathbb{R}^3),
\end{equation*}
\begin{equation*}
\rho^{\lambda_k}\rightarrow\varrho\ \text{weakly$^*$ in}\ L^\infty((0, \infty)\times\mathbb{R}^3),
\end{equation*}
\begin{equation*}
\nabla{\bf u}^{\lambda_k}\rightarrow\nabla{\bf v},\  \nabla{\theta}^{\lambda_k}\rightarrow \nabla{\theta} \ \text{weakly in}\ L^2((0, \infty)\times\mathbb{R}^3),
\end{equation*}
\begin{equation*}
\divv{\bf u}^{\lambda_k}\rightarrow0\ \text{strongly in}\ L^2((0, \infty)\times\mathbb{R}^3).
\end{equation*}
Due to \eqref{2.2} and \eqref{3.6}, we can deduce that
\begin{equation*}
\int_0^{\infty}\|\nabla G^{\lambda_k}\|_{L^2}^2\mathrm{d}t\le C(\bar\rho)\int_0^{\infty}\|\sqrt{\rho^{\lambda_k}}\dot{\bf u}^{\lambda_k}\|_{L^2}^2\mathrm{d}t\le C,
\end{equation*}
which further indicates
\begin{equation*}
\nabla G^{\lambda_k}\rightarrow\nabla\varPi \ \text{weakly in}\ L^2((0, \infty)\times\mathbb{R}^3).
\end{equation*}

For any $t_2>t_1>0$ and any $C^1$ functions $(\phi, \psi)$ with uniformly bounded support in {\bf x} for $t\in[t_1,t_2]$, one has that
\begin{align*}
\frac{\mu}{2\mu+\lambda_k}\int\nabla (G^{\lambda_k}+R\rho^{\lambda_k}\theta^{\lambda_k})\cdot\phi\mathrm{d}{\bf x}\le \frac{C}{2\mu+\lambda_k}(\|G^{\lambda_k}\|_{L^2}+\|\rho^{\lambda_k}\theta^{\lambda_k}-1\|_{L^2})\le \frac{C}{\sqrt{2\mu+\lambda_k}},
\end{align*}
which yields
\begin{align*}
\frac{\mu}{2\mu+\lambda_k}\left(\nabla G^{\lambda_k}+\nabla P(\rho^{\lambda_k},\theta^{\lambda_k})\right)\rightarrow0\ \text{strongly in} \ L^\infty((0,\infty);\dot H^{-1}).
\end{align*}
Similarly, we derive that
\begin{align*}
-\frac{2\mu}{2\mu+\lambda_k}\int\divv(P(\rho^{\lambda_k},\theta^{\lambda_k}){\bf u}^{\lambda_k})\psi\mathrm{d}{\bf x}
\le \frac{C}{2\mu+\lambda_k}\|\rho^{\lambda_k}{\bf u}^{\lambda_k}\|_{L^2}\|\nabla\theta^{\lambda_k}\|_{L^2}
\le \frac{C}{\sqrt{2\mu+\lambda_k}},
\end{align*}
which implies
\begin{align*}
-\frac{2\mu}{2\mu+\lambda_k}\divv(P(\rho^{\lambda_k},\theta^{\lambda_k}){\bf u}^{\lambda_k})\rightarrow 0\ \ \text{strongly in} \ \ L^\infty((0,\infty);\dot{H}^{-1}).
\end{align*}
With these convergences, we can pass to the limit in \eqref{5.1} and verify that $(\varrho,{\bf v}, \vartheta)$ solves the incompressible model \eqref{1.4}.
\hfill $\square$

\section*{Conflict of Interest}
The authors declare that they have no conflict of interest.

\section*{Data Availability}
No data was used for the research described in the article.

\section*{AI Declaration}

The authors used ChatGPT (OpenAI) to check the mathematical arguments and improve the clarity of the exposition. Its contribution to the development of the proofs was confined to the choice of the test function $\phi$ in \eqref{un}. The authors take full responsibility for the content of the manuscript.

\end{document}